\documentclass[11pt,reqno]{amsart}
\usepackage[a4paper,hmargin=25mm,vmargin=24mm]{geometry}
\usepackage{amsmath,amssymb,amsthm,booktabs,float}
\usepackage[bookmarksnumbered,hidelinks]{hyperref}
\newtheorem{theorem}{Theorem}[section]
\newtheorem{lemma}[theorem]{Lemma}
\newtheorem{proposition}[theorem]{Proposition}
\newtheorem{corollary}[theorem]{Corollary}

\newcommand{\GDD}{\operatorname{GDD}}
\newcommand{\FDH}{\operatorname{FDH}}
\newcommand{\OLKF}{\operatorname{OLKF}}
\newcommand{\KF}{\operatorname{KF}}
\newcommand{\PG}{\operatorname{PG}}
\newcommand{\PGL}{\operatorname{PGL}}
\newcommand{\PSL}{\operatorname{PSL}}
\newcommand{\F}{\mathbb F}
\newcommand{\Z}{\mathbb Z}
\newcommand{\RGDD}{\operatorname{RGDD}}
\newcommand{\TD}{\operatorname{TD}}
\newcommand{\RTD}{\operatorname{RTD}}
\newcommand{\LGDD}{\operatorname{LGDD}}
\newcommand{\RPCS}{\operatorname{RPCS}}
\newcommand{\I}{I}
\newcommand{\Tr}{\operatorname{Tr}}
\newcommand{\cB}{\mathcal B}
\newcommand{\cG}{\mathcal G}
\newcommand{\cP}{\mathcal P}
\newcommand{\cA}{\mathcal A}
\newcommand{\cD}{\mathcal D}
\newcommand{\cC}{\mathcal C}
\newcommand{\cE}{\mathcal E}
\newcommand{\cF}{\mathcal F}
\newcommand{\cH}{\mathcal H}
\newcommand{\cN}{\mathcal N}
\newcommand{\cQ}{\mathcal Q}
\newcommand{\cR}{\mathcal R}
\newcommand{\cU}{\mathcal U}
\newcommand{\cV}{\mathcal V}
\newcommand{\cW}{\mathcal W}
\newcommand{\du}{\mathbin{\uplus}}
\newcommand{\dunion}{\biguplus}
\hypersetup{pdftitle={Overlarge sets of Kirkman frames with groups of size six}}
\title[Overlarge sets of Kirkman frames]{Overlarge sets of Kirkman frames\\with groups of size six}
\author[Lidong Wang]{Lidong Wang\textsuperscript{1}}
\author[Junling Zhou]{Junling Zhou\textsuperscript{2}}
\author[Yanxun Chang]{Yanxun Chang\textsuperscript{2}}
\hypersetup{pdfauthor={Lidong Wang, Junling Zhou, Yanxun Chang}}
\makeatletter
\g@addto@macro\@setauthors{%
  \begingroup
  \centering\footnotesize
  \textsuperscript{1}School of Intelligence Policing, China People's Police University, Langfang, 065000, China\par
  \textsuperscript{2}School of Mathematics and Statistics, Beijing Jiaotong University, Beijing 100044, China\par
  \endgroup
}
\newcommand{\AppendixK}[1]{%
  \ifx\protect\@typeset@protect $k=#1$\else k = #1\fi}
\makeatother
\date{}
\begin{document}
\raggedbottom
\setcounter{tocdepth}{3}
\hypersetup{bookmarksdepth=3}
\setlength{\emergencystretch}{1.5em}
\begin{abstract}
An overlarge set of Kirkman frames of type $6^v$, denoted by
$\OLKF(6^v)$, partitions all transversal triples on $v$ groups of
size six into $6v$ Kirkman frames of type $6^{v-1}$, six omitting
each group. We prove that, for $v\ge3$, an $\OLKF(6^v)$ exists if
and only if $v\ge5$. A known recursion based on $3$-wise balanced
designs reduces sufficiency to $31$ group counts. We supply the
$23$ inputs not covered by the known constructions, using derived
designs, weighting and filling of frames, and development of holey
parallel classes. This settles the OLKF requirements in a
finite-input approach to large sets of Kirkman triple systems (LKTS).
Together with the resolvable partitionable candelabra systems
constructed in the companion paper, this gives an LKTS of
every admissible order.
\end{abstract}
\maketitle
\tableofcontents
\enlargethispage{2pt}
\section{Introduction}\label{sec:introduction}
A large set of Kirkman triple systems of order $v\ge3$, denoted by
$\operatorname{LKTS}(v)$, is a partition of all triples of a
$v$-set into $v-2$ resolvable Steiner triple systems.
Necessarily $v\equiv3\pmod6$. Its existence
problem motivated the introduction of overlarge sets of Kirkman
frames (OLKFs) by Lei~\cite{LeiF}. Using $3$-wise balanced designs,
Lei~\cite{Lei} reduced the problem to finitely many auxiliary designs.
Put
\begin{align}\label{K0}
 K_0=\{5,6,\ldots,40\}\setminus\{17,21,22,25,26\}.
\end{align}
Chang and Zhou~\cite[Theorem 3.9]{CZ} showed that the existence of
both an $\OLKF(6^k)$ and a $0$-resolvable partitionable candelabra
system $0$-$\RPCS(6^{k-1}:3)$ for every
$k\in K_0\setminus\{5,14\}$ implies the existence of an
$\operatorname{LKTS}(v)$ for every $v\ge3$ with $v\equiv3\pmod6$.
We abbreviate $0$-$\RPCS$ to $\RPCS$, as in the companion
paper~\cite{RPCScomp}.

Using frame-derived $H$-designs, Chang, Zheng and Zhou~\cite{CZZ}
supplied both auxiliary designs for $k\in\{8,20,23,29,32\}$.
Xu and Ji~\cite{XuJi2021} supplied both for $k=6$ and identified the
remaining $23$ pairs as a problem for further study.
Complementary developments include constructions based on
LR-designs and overlarge sets~\cite{XuJi2022}, and on Steiner
quadruple systems with resolvable derived designs~\cite{LiuLei2023}.

We construct the OLKF member of each of the $23$ unresolved pairs and thereby
determine the existence spectrum of OLKFs with groups of size six.
The companion paper~\cite[Theorem~1.2]{RPCScomp} independently
completes the RPCS inputs for all $5\le k\le40$. We use no
result from that paper in the proof of our OLKF existence
theorem; the combination of the two results is described in
Section~\ref{sec:conclusion}.

\subsection{Definitions and main result}
Write $\binom Xt$ for the $t$-subsets of $X$, $I_m=\{0,1,\ldots,m-1\}$,
$\Z_m=\Z/m\Z$ and $\F_q$ for the field of order $q$.
For a family $\cH$ of pairwise disjoint sets, let
\[
 \Tr_t(\cH)=\{T\in\tbinom{\bigcup_{H\in\cH}H}{t}:
                    |T\cap H|\le1\text{ for all }H\in\cH\}
\] denote the set of all transversal $t$-subsets with respect to $\cH$.
Write $\biguplus$ for disjoint union (multiset union when specified).
For a point map $f$, write $f(B)=\{f(x):x\in B\}$ and
$f(\cB)=\{f(B):B\in\cB\}$.

Let $t,v$ be positive integers and $K\subseteq\mathbb Z_{\ge t}$.
A $t$-wise balanced design $S(t,K,v)$ is a pair $(X,\cB)$ with
$|X|=v$, $\cB\subseteq\bigcup_{k\in K}\binom Xk$, and
$|\{B\in\cB:T\subseteq B\}|=1$ for every $T\in\binom Xt$. The parameters $t$ and $v$ are referred to as strength and order respectively.
If $K=\{k\}$, write $S(t,k,v)$. In particular, $S(2,K,v)$ is a
pairwise balanced design, $S(2,3,v)$ is a Steiner triple system
$\operatorname{STS}(v)$ and $S(3,4,v)$ is a Steiner quadruple system
$\operatorname{SQS}(v)$.

For $t\ge2$, a group divisible design $\GDD(t,K,v)$ is a triple
$(X,\cG,\cB)$, where $|X|=v$, $\cG$ partitions $X$ into nonempty
groups, and
\[
 \cB\subseteq\bigcup_{k\in K}\Tr_k(\cG),\qquad
 |\{B\in\cB:T\subseteq B\}|=1\ \text{for every } T\in\Tr_t(\cG).
\]
If there are $u_i$ groups of size $g_i$ ($1\le i\le s$), the type is
$g_1^{u_1}\cdots g_s^{u_s}$. For $K=\{k\}$ write $\GDD(t,k,v)$.
A $\GDD(t,k,gv)$ of type $g^v$ is denoted by $H(v,g,k,t)$;
in particular, $H(v,g,4,3)$ is a $\GDD(3,4,gv)$ of type $g^v$.

A parallel class of a block set $\cB$ on $X$ is a subset $\cP\subseteq\cB$ such that $X=\dunion_{B\in\cP} B$. A design is resolvable if its block set admits a partition into parallel classes. A resolvable GDD is denoted by $\RGDD$. A resolvable Steiner triple system is well-known as a Kirkman triple system.

A {holey parallel class with hole $H$}, where $H\in\cG$, is a subset $\cP\subseteq\cB$ such that
 $\dunion_{B\in\cP}B=X\setminus H$. In this paper a resolution of a design means a family of holey parallel classes, partitioning the whole block set.

A Kirkman frame of type $g_1^{u_1}\cdots g_s^{u_s}$, denoted by $\KF(g_1^{u_1}\cdots g_s^{u_s})$, is a $\GDD(2,3,\sum_{i=1}^su_ig_i)$ $(X,\cG,\cB)$ of that type for which there exists a resolution
\[
 \cB=\dunion_{H\in\cG}\dunion_{j\in J_H}\cP(H,j),
 \qquad
 \dunion_{B\in\cP(H,j)}B=X\setminus H.
\]
Here $J_H$ is the index set of the holey parallel classes with hole $H$. By Lemma~\ref{lem:frame-counts} below, $|J_H|=|H|/2$ whenever the frame has at least four groups. For simplicity, a frame means a Kirkman frame and a class means a (holey) parallel class, unless stated otherwise.

Let $g,v$ be positive integers with $v\ge3$, and put
\[
X=Y\times\I_g,\qquad |Y|=v,\qquad
G_y=\{y\}\times\I_g,\qquad \cG=\{G_y:y\in Y\}.
\]
A generalized frame $F(3,3,v\{g\})$ is a family
$
\big\{(X\setminus G_x,\cG\setminus\{G_x\},\cB_{x,a}):x\in Y,\ a\in I_g\big\}
$
of $\GDD(2,3,g(v-1))$s satisfying
$
\Tr_3(\cG)=\dunion_{x\in Y}\dunion_{a\in\I_g}\cB_{x,a}.
$
If every constituent GDD is a Kirkman frame of type $g^{v-1}$, then the generalized frame is called an overlarge set of Kirkman frames of type $g^v$, denoted by $\OLKF(g^v)$ \cite{LeiF,Lei}.

For an $\OLKF(6^v)$ the resolution of each $\cB_{x,a}$ has the form
\begin{align}
	\cB_{x,a}
	&=\dunion_{y\in Y\setminus\{x\}}\dunion_{j=1}^3
	\cP_{x,a}(y,j), \label{eq:olkfres}\\
	\dunion_{B\in\cP_{x,a}(y,j)}B
	&=X\setminus(G_x\cup G_y). \label{eq:olkfclass}
\end{align}
Thus each class contains $2(v-2)$ blocks. The index $x$ identifies the group omitted by the frame, $a$ identifies one of the six frames omitting $G_x$, and $(y,j)$ identifies a class of that frame.

If an $\OLKF(6^v)$ exists with $v\ge3$, each constituent frame has $v-1\geq2$ groups and, by Lemma~\ref{lem:frame-counts}, three classes with each hole. Such a class partitions the nonempty set of points in the $v-2$ remaining groups. Its blocks are transversal, so $v-2\geq3$. The main result of this paper shows that this necessary condition is sufficient.

\begin{theorem}\label{thm:orders}
For an integer $v\geq3$, an $\OLKF(6^v)$ exists if and only if $v\geq5$.
\end{theorem}

\subsection{The finite cases}
For every $v\ge5$ there exists an $S(3,K_0,v)$
\cite[Lemma 2.1(5)]{Lei} (see also \cite[Lemma 1.2(4)]{CZ}), where $K_0$ is defined in \eqref{K0}.
Lei's recursion (Theorem 4.2 of \cite{Lei}, restated as
Lemma~\ref{lem:3bd} below) thus reduces Theorem~\ref{thm:orders}
to the $31$ members of $K_0$. Put $K_{\rm known}=\{5,6,8,14,20,23,29,32\}$.
These eight inputs are known (Table~\ref{tab:inputs});
the other $23$ members of $K_0$ are constructed here.
This is the same set $K_{\rm known}$ used in the companion
paper, where two additional RPCS inputs, at $k=11,38$, are
available independently of the new OLKF existence theorem.

The main difficulty in weighting and combining group divisible
designs is to obtain resolutions into holey parallel classes.
Section~\ref{sec:lemmas} gives the recursive constructions;
Sections~\ref{sec:derived}--\ref{sec:direct} supply the required
frames through derived designs, compatible extensions, filling
groups and direct development. Section~\ref{sec:proof-main}
assembles the inputs, and Appendix~\ref{app:tables} records the
initial construction data.

\section{Auxiliary designs and recursive constructions}\label{sec:lemmas}
We use the following notation for weighting a point set. For a positive integer weight function $w:Y\longrightarrow\mathbb Z_{>0}$ and $y\in Y$, let
\[
 X_y=\{y\}\times\I_{w(y)},\qquad
 X_A=\bigcup_{y\in A}X_y\quad(A\subseteq Y).
\]
In particular, $X_Y$ is the weighted point set. For $T\subseteq X_Y$, denote $\operatorname{supp}(T)=\{y\in Y:T\cap X_y\ne\varnothing\}$, which indexes the set $T$.  We write $x_b$ for $(x,b)$ and $x_{bu}$ for $(x,b,u)$.

We identify $\PG(1,q)$ with $\F_q\cup\{\infty\}$.
The groups $\PGL(2,q)$ and $\PSL(2,q)$ act by fractional linear
transformations represented by invertible and determinant-one matrices,
respectively.
For a GDD $(X,\cG,\cB)$ of strength $t\ge2$ and a point $x\in G_x\in\cG$, the derived design at $x$ is
\[
 (X\setminus G_x,\ \cG\setminus\{G_x\},\ \cB_x),\qquad
 \cB_x=\{B\setminus\{x\}:B\in\cB,\ x\in B\}.
\]
For $t\ge3$ it is a GDD of strength $t-1$; for $t=2$ its
blocks partition $X\setminus G_x$. If the original block sizes
belong to $K$, the derived sizes belong to $\{k-1:k\in K\}$. For an $S(t,K,v)$, derivation at $x$ simply deletes $x$ from the blocks containing it. A frame-derived $H$-design, denoted by $\FDH(v,g,4,3)$, is an $H(v,g,4,3)$ whose derived design at every point is a Kirkman frame  $\KF(g^{v-1})$ \cite{CZZ}.

\subsection{Known constructions}\label{sec:fdh}

\begin{lemma}[\cite{Lei}, Theorem 4.2]\label{lem:3bd}
Let $g$ be a positive even integer, $v\ge5$, and $K\subseteq\mathbb Z_{\ge5}$. If an $S(3,K,v)$ exists and an $\OLKF(g^k)$ exists for every $k\in K$, then an $\OLKF(g^v)$ exists.
\end{lemma}
\begin{proof}
Let $(Y,\cA)$ be the given $S(3,K,v)$, and put $X=Y\times\I_g$, $G_x=\{x\}\times\I_g$. On each $A\in\cA$ take an $\OLKF(g^{|A|})$ with block sets $\cB^A_{x,a}$ and classes $\cP^A_{x,a}(y,j)$, where $x,y\in A$, $x\ne y$, $a\in\I_g$ and $1\le j\le g/2$. Define
\[
 \cB_{x,a}=\bigcup_{x\in A,A\in\cA}\cB^A_{x,a},\qquad
 \cP_{x,a}(y,j)=\bigcup_{\{x,y\}\subseteq A,A\in\cA}\cP^A_{x,a}(y,j).
\]
A pair from distinct groups $G_y,G_z$ outside $G_x$ is covered exactly once, in the local frame on the unique block $A$ containing $\{x,y,z\}$. For fixed $x,y$, the sets $A\setminus\{x,y\}$ over $A\supseteq\{x,y\}$, $A\in\cA$ partition $Y\setminus\{x,y\}$. Thus $\cP_{x,a}(y,j)$ partitions $X\setminus(G_x\cup G_y)$, and these classes partition $\cB_{x,a}$ by the local resolutions. Finally each transversal triple has its support in a unique $A$, and occurs in precisely one local frame on $A$. Hence the $gv$ global frames partition all transversal triples.
\end{proof}

\begin{corollary}\label{lem:lei-closure}
If an $\OLKF(6^k)$ exists for every $k\in K_0$, then an $\OLKF(6^v)$ exists for every integer $v\geq5$.
\end{corollary}
\begin{proof}
By \cite[Lemma 2.1(5)]{Lei}, an $S(3,K_0,v)$ exists for every $v\ge5$. Apply Lemma~\ref{lem:3bd} with $g=6$ and $K=K_0$.
\end{proof}

\begin{lemma}[\cite{Lei}, Theorem 4.1]\label{lem:inflate}
Let $m$ be a positive integer with $m\notin\{2,6\}$. If an $\OLKF(g^v)$ exists, then an $\OLKF((gm)^v)$ exists.
\end{lemma}
\begin{proof}
For $m\notin\{2,6\}$ an $\RTD(2,3,m)$ exists (as used in \cite[Theorem 4.1]{Lei}; $m=1$ is trivial). If $\cD$ is its block set on groups $\{i\}\times I_m$, $i=1,2,3$, let
$\phi_s(3,u)=(3,u+s\bmod m)$ and let $\phi_s$ fix the other groups.
Then $\{\phi_s(\cD):s\in I_m\}$ partitions the transversal triples:
for each fixed pair in the first two groups the third points run through the third group. Each image inherits a resolution.

Write the original OLKF with groups $G_x$, frames $\cB_{x,a}$ and classes $\cP_{x,a}(y,j)$, $1\le j\le g/2$. On $X'=X\times\I_m$ put $G'_x=G_x\times\I_m$. On every transversal triple $B$ of $X$, take the above partition of the triples on $B\times\I_m$ into RTDs $\cD_B(s)$, $s\in\I_m$, each with parallel classes $\cD_B(s,\ell)$, $\ell\in\I_m$. Define
\[
 \cB'_{x,a,s}=\bigcup_{B\in\cB_{x,a}}\cD_B(s),\qquad
 \cP'_{x,a,s}(y,j,\ell)=
 \bigcup_{B\in\cP_{x,a}(y,j)}\cD_B(s,\ell).
\]
A transversal pair outside $G'_x$ projects to a pair in a unique $B\in\cB_{x,a}$ and is covered there exactly once. Each displayed class partitions $X'\setminus(G'_x\cup G'_y)$, and these classes partition the corresponding frame. Finally, each transversal triple projects to a unique triple $B$ in a unique original frame, and lies in exactly one $\cD_B(s)$. This gives $gm$ disjoint frames omitting each $G'_x$ and partitions all transversal triples.
\end{proof}

\begin{lemma}[\cite{CZZ}, Lemma 2.3]\label{lem:fdh6}
Let $k\ge5$. If an $\FDH(k,2,4,3)$ exists, then an $\OLKF(6^k)$ exists.
\end{lemma}
\begin{proof}
Let $(X,\cG,\cQ)$ be the FDH, with $X=Y\times\I_2$ and groups $G_x=\{x\}\times\I_2$. Its derived frame at $(x,a)$ has block set
\[
 \cB_{x,a}=\{Q\setminus\{(x,a)\}:Q\in\cQ,\ (x,a)\in Q\}.
\]
Every transversal triple $T$ lies in exactly one $Q\in\cQ$; the unique point of $Q\setminus T$ determines the derived frame containing $T$. These $2k$ frames therefore form an $\OLKF(2^k)$. Apply Lemma~\ref{lem:inflate} with $m=3$.
\end{proof}

\begin{table}[ht]
\caption{Known overlarge sets $\OLKF(6^v)$.}\label{tab:inputs}
\centering
\begin{tabular}{@{}ll@{}}
\toprule
$v$ & Source\\ \midrule
$5$ & \cite[Lemma 3.2]{Lei}\\
$6$ & \cite[Lemma 3.2]{XuJi2021}\\
$8,20,23,29,32$ & \cite[Lemma 2.3 and Theorem 4.1]{CZZ}\\
$14$ & \cite[Lemma 3.2 and Theorem 4.1]{Lei}\\
\bottomrule
\end{tabular}
\end{table}
For $v=8,20,23,29,32$, the FDHs supplied by \cite[Theorem 4.1]{CZZ} yield the stated OLKFs by Lemma~\ref{lem:fdh6}. The $\OLKF(6^{14})$ is obtained from the $\OLKF(2^{14})$ of \cite[Lemma 3.2]{Lei} by Lemma~\ref{lem:inflate} with $m=3$.

\subsection{Weighting and frame resolutions}\label{sec:replacement}
\begin{lemma}[{Wilson's fundamental construction \cite{Wilson}}]\label{lem:replacement}
Let $(Y,\cG,\cA)$ be a GDD of strength two, and let $w:Y\to\mathbb Z_{>0}$. If for every $A\in\cA$ there exists a GDD of strength two and block size three whose groups have sizes $w(y)$, $y\in A$, then there exists a GDD of strength two and block size three with group sizes $\sum_{y\in G}w(y)$, $G\in\cG$.
\end{lemma}
\begin{proof}
For $y\in Y$ put $X_y=\{y\}\times\I_{w(y)}$. The point set and group set of the new design are
\[
 X=\bigcup_{y\in Y}X_y,\qquad
 \cG'=\{X_G:G\in\cG\}.
\]
For each $A\in\cA$, construct a local GDD $(X_A,\{X_y:y\in A\},\cD_A)$ as in the hypothesis, and let
 $\cD=\bigcup_{A\in\cA}\cD_A$.

Each block of $\cD$ is transversal with respect to $\cG'$, because its support is contained in a transversal block of $\cA$. Consider a pair $\{u,v\}$ from distinct groups of $\cG'$, say $u\in X_y$ and $v\in X_z$. The input GDD contains a unique block $A$ containing $y,z$. The local GDD on $X_A$ contains exactly one block containing $u,v$. Hence $\{u,v\}$ is covered exactly once by $\cD$. The resulting design has the required type.
\end{proof}

A transversal design $\TD(t,k,m)$ is a $\GDD(t,k,km)$ of type $m^k$. If it is resolvable, we write $\RTD(t,k,m)$. We write $\LGDD(m^3)$ for a partition of all transversal triples on three groups of size $m$ into $m$ disjoint $\TD(2,3,m)$s. Such a partition,  a large set of TDs, always exists, for example by using the $m$ possible sums of the three coordinates in $\Z_m$. 

\begin{lemma}[\cite{XuJi2022}, Lemma 3.2]\label{lem:ternary}
The blocks of a $\TD(3,3,3)$ can be partitioned into three disjoint $\RTD(2,3,3)$s.
\end{lemma}
\begin{proof}
Let $A=\{x,y,z\}$, $X_A=A\times\F_3$ and $\cG_A=\{\{x\}\times\F_3,\{y\}\times\F_3,\{z\}\times\F_3\}$. For $\tau,d\in\F_3$, define
\begin{align*}
 \cD_A(\tau)&=
  \{\{(x,u),(y,v),(z,\tau-u-v)\}:u,v\in\F_3\},\\
 \cP_A(\tau,d)&=
  \{\{(x,u),(y,u+d),(z,\tau-2u-d)\}:u\in\F_3\}.
\end{align*}
Fix $\tau\in\F_3$. Any two coordinates determine the third uniquely. Hence the local design $(X_A,\cG_A,\cD_A(\tau))$ is a $\TD(2,3,3)$. For fixed $\tau,d$, all three coordinate maps $u\mapsto u$, $u\mapsto u+d$, and $u\mapsto\tau-2u-d$ are permutations of $\F_3$. Thus $\cP_A(\tau,d)$ partitions $X_A$. Every triple of $\cD_A(\tau)$ belongs to the unique class with $d=v-u$. Finally, every transversal triple belongs to the design whose $\tau$ is its coordinate sum. Consequently,
\begin{align*}
 \Tr_3(\cG_A)&=\dunion_{\tau\in\F_3}\cD_A(\tau),\\
 \cD_A(\tau)&=\dunion_{d\in\F_3}\cP_A(\tau,d).
\end{align*}
This is the required partition into three resolvable transversal designs.
\end{proof}

For clarity, the tripling construction for a Kirkman frame (cf.\ \cite[Theorem 2.3]{Stinson}) can be expressed as follows. If $(Y,\cG,\cA)$ is a frame with resolution $\{\cP(H,j)\}$, set $X=Y\times\F_3$ and $\cG'=\{H\times\F_3:H\in\cG\}$. Choose $\tau_A\in\F_3$ for each $A\in\cA$. On each $A\times\F_3$, use $\cD_A(\tau_A)$ from Lemma~\ref{lem:ternary}, ordering the three points of $A$ in advance. The block set and resolution of the weighted frame are
\[
 \cD=\bigcup_{A\in\cA}\cD_A(\tau_A),\qquad
 \cP'(H,j,d)=\bigcup_{A\in\cP(H,j)}\cP_A(\tau_A,d),
 \quad d\in\F_3.
\]
Lemma~\ref{lem:replacement} gives the underlying GDD; each $\cP'(H,j,d)$ partitions $X\setminus(H\times\F_3)$, and these classes partition $\cD$.

\begin{lemma}[\cite{RS}, Section 2]\label{lem:frame-counts}
A Kirkman frame $(X,\cG,\cB)$ with at least four groups has $|G|/2$ holey parallel classes with hole $G$ for each $G\in\cG$, and $|X|/2$ holey parallel classes in all.
\end{lemma}
\begin{proof}
Let $N=|X|$, $u=|\cG|$, and let $r_G$ denote the number of classes with hole $G$. Let $R=\sum_{G\in\cG}r_G$. A point $x\in G$ belongs to $(N-|G|)/2$ blocks because each block containing $x$ accounts for two distinct partners outside $G$. On the other hand, $x$ belongs to exactly one block of every parallel class whose hole is not $G$. Therefore
 $R-r_G=\frac{N-|G|}{2}$.

Summing over $G\in\cG$ and using $\sum_{G\in\cG}|G|=N$, we obtain $(u-1)R=(u-1)N/2$. Hence $R=N/2$ and $r_G=|G|/2$.
\end{proof}

We shall frequently use the converse counting argument. Suppose that for every $G\in\cG$ there are exactly $|G|/2$ proposed holey parallel classes with hole $G$, each consisting of transversal triples. If no transversal pair occurs more than once in all the classes, then these classes form a Kirkman frame: the number of partners of a point in $G$ is $2\sum_{H\ne G}|H|/2=N-|G|$, so every possible partner occurs exactly once.

The following form of the weighting construction
generalizes the matching argument used in \cite[Lemma 3.3]{XuJi2022}.

\begin{lemma}\label{lem:assign}
Let $(Y,\cG,\cA)$ be a GDD of strength two, and let
$w:Y\to\mathbb Z_{>0}$. Put $X_y=\{y\}\times I_{w(y)}$,
$X_A=\bigcup_{y\in A}X_y$, $X=X_Y$ and
$\cG'=\{X_G:G\in\cG\}$.
For every $A\in\cA$, suppose that
$(X_A,\{X_y:y\in A\},\cD_A)$ is a resolvable GDD of strength two
and block size three. For each $A\in\cA$, write 
\[
 \cD_A=\dunion_{\ell\in J_A}\cR_{A,\ell},
 \qquad
 \dunion_{T\in\cR_{A,\ell}}T=X_A,
\] where every $\cR_{A,\ell}$ is a parallel class of $X_A$.
Choose a subset $S_A\subseteq J_A$ (as reserved class indices). Suppose the following two conditions hold.
\begin{enumerate}
\item The blocks of all reserved classes,
      $\dunion_{A\in\cA}\dunion_{\ell\in S_A}\cR_{A,\ell}$,
      can be partitioned into holey parallel classes with respect to $\cG'$.
\item There is a list $(\cP_i:i\in I)$ of subfamilies of $\cA$, where each $\cP_i$ partitions $Y\setminus H_i$ for some $H_i\in\cG$. Each $A\in\cA$ occurs in exactly $|J_A\setminus S_A|$ members of the list (counting multiplicities).
\end{enumerate}
Then $(X,\cG',\bigcup_{A\in\cA}\cD_A)$ is a Kirkman frame.
\end{lemma}
\begin{proof}
By Lemma~\ref{lem:replacement}, the stated point set, group set and block set form a GDD of strength two and block size three. It remains to give a resolution.

For $A\in\cA$, let $I_A=\{i\in I:A\in\cP_i\}$. By condition (2), choose a bijection
 $f_A:I_A\longrightarrow J_A\setminus S_A$.
For each $i\in I$, define the new class
\[
 \widehat{\cP}_i=\bigcup_{A\in\cP_i}\cR_{A,f_A(i)}.
\]
Every class $\cR_{A,f_A(i)}$ covers precisely $X_A$. Since $\cP_i$ partitions $Y\setminus H_i$, the sets $X_A$, $A\in\cP_i$, partition $X\setminus X_{H_i}$. Thus $\widehat{\cP}_i$ is a holey parallel class with hole $X_{H_i}\in\cG'$.

For each block $A\in\cA$, the bijection $f_A$ uses every unreserved local class exactly once. Blocks from distinct local designs cannot coincide, since the support of a transversal triple in the weighted design determines its unique input block through any pair of its support. Consequently,
\[
 \dunion_{i\in I}\widehat{\cP}_i
 =\dunion_{A\in\cA}\dunion_{\ell\in J_A\setminus S_A}\cR_{A,\ell}.
\]
Together with the classes in condition (1), the classes $\widehat{\cP}_i$ partition the entire block set $\bigcup_{A\in\cA}\cD_A$, as required.
\end{proof}
\begin{lemma}\label{lem:checks}
Let $v\geq5$,  $|Y|=v$. Put
$X=Y\times I_2\times I_3$,
$G_x=\{x\}\times I_2\times I_3$, and $\cG=\{G_x:x\in Y\}$.
Identify $I_6$ with $I_2\times I_3$ via $(b,u)\mapsto3b+u$.
For every $x\in Y$, $a\in I_2\times I_3$, $y\in Y\setminus\{x\}$
and $1\leq j\leq3$, suppose that
$\cP_{x,a}(y,j)\subseteq\Tr_3(\cG)$ satisfies
\[
 \dunion_{T\in\cP_{x,a}(y,j)}T=X\setminus(G_x\cup G_y).
\]
Set $\cB_{x,a}=\bigcup_{y\in Y\setminus\{x\}}\bigcup_{j=1}^3\cP_{x,a}(y,j)$.
Then $\{\cB_{x,a}:a\in I_2\times I_3,\ x\in Y\}$ forms an $\OLKF(6^v)$
if and only if both conditions hold:
\begin{enumerate}
\item[(i)] For every $(x,a)$ and $D\in\Tr_2(\cG\setminus\{G_x\})$, 
$
 \sum_{y\in Y\setminus\{x\}}\sum_{j=1}^3
 |\{T\in\cP_{x,a}(y,j):D\subseteq T\}|\le1.
$
\item[(ii)] For every $T\in\Tr_3(\cG)$, 
$
 \sum_{{x\in Y}\atop{a\in I_2\times I_3}}
 \sum_{{y\in Y\setminus\{x\}}\atop{j=1,2,3}}
 \mathbf 1_{\{T\in\cP_{x,a}(y,j)\}}\le1.
$
\end{enumerate}
Here $\mathbf 1$ denotes the indicator; both tests count
occurrences by class indices, not just distinct blocks.
\end{lemma}
\begin{proof}
The necessity of both conditions follows from the definition of an OLKF. For sufficiency, fix $(x,a)$. There are $3(v-1)$ classes, each containing $6(v-2)/3=2(v-2)$ triples. Thus the number of pair occurrences in the proposed frame is
\[
 3\cdot3(v-1)\cdot2(v-2)=18(v-1)(v-2)
      =6^2\binom{v-1}{2}.
\]
This is exactly the number of transversal pairs of $X\setminus G_x$. By condition (i), each of these pairs occurs exactly once; in particular the block sets of the proposed classes are disjoint. The classes therefore form a $\KF(6^{v-1})$ on $X\setminus G_x$.

Over all $6v$ frames the number of blocks is
\[
 6v\cdot3(v-1)\cdot2(v-2)=6^3\binom{v}{3}
       =|\Tr_3(\cG)|.
\]
Condition (ii) now implies that the frames partition $\Tr_3(\cG)$. There are exactly six constituent frames for each omitted group, so they form an $\OLKF(6^v)$.
\end{proof}

\subsection{Transitive Steiner quadruple systems and derived constructions}
Here we utilize a Steiner quadruple system admitting a transitive automorphism group. Then the construction needs only to be carried out for a derived design.
\begin{lemma}\label{lem:sqs}
Let $(Y,\cQ)$ be an $S(3,4,k)$, $k\ge5$, admitting a
point-transitive group $\Gamma\le\operatorname{Aut}(Y,\cQ)$.
 Put $X=Y\times I_6$, $G_y=\{y\}\times I_6$,
$\cG=\{G_y:y\in Y\}$. Fix $r\in Y$. Define
\[
 \mathcal L_r=\{Q\setminus\{r\}:Q\in\cQ,\ r\in Q\},\qquad
 \mathcal T_r=\dunion_{A\in\mathcal L_r}\Tr_3(\{G_y:y\in A\}).
\]
Suppose there exist six Kirkman frames
$(X\setminus G_r,\cG\setminus\{G_r\},\cB_{r,a})$,
$a\in I_6$, satisfying
$
  \mathcal T_r=\dunion_{a\in\I_6}\cB_{r,a}.
$
Then an $\OLKF(6^k)$ exists.
\end{lemma}
\begin{proof}
For every $x\in Y$ choose $\gamma_x\in\Gamma$ with
$\gamma_x(r)=x$; choose $\gamma_r=1$. Define its action on the weighted set $X$ by
 $\widehat\gamma_x(y,b)=(\gamma_x(y),b)$.

For $x\in Y$ and $a\in\I_6$, let
 $\cB_{x,a}=\{\widehat\gamma_x(T):T\in\cB_{r,a}\}$.

Let $\cP_{r,a}(y,j)$ ($ 1\leq j\leq3$) be a class with hole $G_y$ in the given frame with block set $\cB_{r,a}$. Define, for $z\ne x$,
\[
 \cP_{x,a}(z,j)=
 \{\widehat\gamma_x(T):
      T\in\cP_{r,a}(\gamma_x^{-1}(z),j)\},
 \qquad 1\leq j\leq3.
\]
The permutation $\widehat\gamma_x$ maps $X\setminus G_r$ bijectively to $X\setminus G_x$ and maps each group to a group. Hence $\cP_{x,a}(z,j)$ partitions $X\setminus(G_x\cup G_z)$, and these classes partition $\cB_{x,a}$. Each design $(X\setminus G_x,\cG\setminus\{G_x\},\cB_{x,a})$ is a $\KF(6^{k-1})$.

Let $T=\{(y_i,b_i):1\leq i\leq3\}$ be a transversal triple with respect to $\cG$. Its indices $y_1,y_2,y_3$ are distinct. Since $(Y,\cQ)$ is an $S(3,4,k)$, there exists a unique $x\in Y\setminus\{y_1,y_2,y_3\}$ satisfying $\{x,y_1,y_2,y_3\}\in\cQ$. Equivalently, $\{y_1,y_2,y_3\}\in\mathcal L_x$. This is the only derived design whose support can contain $T$. Since $\gamma_x(\mathcal L_r)=\mathcal L_x$, the six transported frames $\cB_{x,a}$ partition all transversal triples supported on $\mathcal L_x$. In particular, $T$ belongs to exactly one of these frames. Thus the family $\{\cB_{x,a}:x\in Y,\ a\in\I_6\}$ is the required OLKF.
\end{proof}

\subsection{Filling holes of Kirkman frames}\label{sec:recursive-constructions}
The classical filling-in-hole construction applies to OLKF when we are given a family of nonuniform Kirkman frames, each with one distinguished large group as a hole. We state it in the following lemma.

\begin{lemma}[Filling holes]\label{lem:fill}
Let $Y=Y_1\du\cdots\du Y_r$, where $|Y_i|=t_i\geq5$ and $r\geq2$. Put
\[
 k=\sum_{i=1}^r t_i,\qquad
 X=Y\times\I_6,\qquad
 G_y=\{y\}\times\I_6,\qquad \cG=\{G_y:y\in Y\}.
\]
Write $X_i=Y_i\times\I_6$ and $\cG_i=\{G_y:y\in Y_i\}$. For $p=(x,a)\in X_i$, define
\[
 L_p=X_i\setminus G_x,\qquad
 \cH_p=\{L_p\}\cup\{G_y:y\in Y\setminus Y_i\}.
\]
Suppose that for each $p=(x,a)\in X_i$, $1\le i\le r$,
there exists a Kirkman frame
$(X\setminus G_x,\cH_p,\cE_p)$ of type $[6(t_i-1)]^1 6^{k-t_i}$.
Assume that their block sets satisfy
\begin{equation}\label{eq:external}
 \Tr_3(\cG)\setminus
       \bigcup_{i=1}^r\Tr_3(\cG_i)
          =\dunion_{p\in X}\cE_p.
\end{equation}
If an $\OLKF(6^{t_i})$ exists for each $1\le i\le r$, then there exists an $\OLKF(6^k)$.
\end{lemma}
\begin{proof} For the required OLKF, take the point set $X$ and group set $\cG$ defined above. For each $1\le i\le r$, construct an $\OLKF(6^{t_i})$ on $X_i$ with group set $\cG_i$. If $p=(x,a)\in X_i$, denote by $\cF_p$ the block set of its frame  with point set $L_p$ and group set $\cG_i\setminus\{G_x\}$. Thus
	\begin{align*}
		\Tr_3(\cG_i)=\dunion_{p\in X_i}\cF_p,\qquad
		\cF_p=\dunion_{y\in Y_i\setminus\{x\}}\dunion_{j=1}^3
		\cW_p(y,j),\quad
		\dunion_{T\in\cW_p(y,j)}T=X_i\setminus(G_x\cup G_y).
	\end{align*}
	For each $p=(x,a)\in X$, define
	$\cB_p=\cE_p\cup\cF_p$. It is not difficult to  show that  $(X\setminus G_x,\cG\setminus\{G_x\},\cB_p)$ is a GDD of strength two.

%
	
	 Write the given resolution of $\cE_p$ as
	\begin{equation}\label{eq:externalresolution}
		\cE_p=\left(\dunion_{\ell=1}^{3(t_i-1)}\cU_p(\ell)\right)
		\ \du\
		\left(\dunion_{y\notin Y_i}\dunion_{j=1}^{3}\cV_p(y,j)\right),
	\end{equation}
	where
	\begin{align*}
		\dunion_{T\in\cU_p(\ell)}T=X\setminus X_i,\qquad
		\dunion_{T\in\cV_p(y,j)}T=X\setminus(G_x\cup G_y).
	\end{align*}

Choose a bijection
$
 \phi_p:(Y_i\setminus\{x\})\times\{1,2,3\}
       \longrightarrow \{1,\ldots,3(t_i-1)\}.
$
For $y\in Y\setminus\{x\}$ and $1\leq j\leq3$ set
\[
 \cP_p(y,j)=
 \begin{cases}
  \cU_p(\phi_p(y,j))\cup\cW_p(y,j),
                  & y\in Y_i\setminus\{x\},\\
  \cV_p(y,j), & y\in Y\setminus Y_i.
 \end{cases}
\]
In the first case, the two constituent classes partition the disjoint sets $X\setminus X_i$ and $X_i\setminus(G_x\cup G_y)$, respectively. Their union therefore partitions $X\setminus(G_x\cup G_y)$. In the second case this holds by \eqref{eq:externalresolution}. The bijectivity of $\phi_p$ and the given resolutions of $\cE_p,\cF_p$ show that
\[
 \cB_p=\dunion_{y\in Y\setminus\{x\}}\dunion_{j=1}^3\cP_p(y,j).
\]
Hence $\cB_p$ is the block set of a $\KF(6^{k-1})$ omitting $G_x$.

Finally, the triples of $\Tr_3(\cG)$ are of two disjoint kinds: those contained in some $X_i$ and those meeting at least two parts. The former are partitioned by the $\cF_p$s and the latter by the $\cE_p$s, by \eqref{eq:external}. Therefore $\Tr_3(\cG)=\dunion_{p\in X}\cB_p$. There are six points $p$ in each group $G_x$, and hence six frames omitting each group. This proves the assertion.
\end{proof}

In particular, if $t_1=\cdots=t_r=t$, the required (external) frame for each $p$ must have type $[6(t-1)]^1 6^{(r-1)t}$ and the resulting OLKF has $rt$ groups of size six. The families constructed in Section~5 have $r=3,4,7$, respectively.

\subsection{1-Fan construction and a generalization}\label{sec:split}
Take a Steiner system with strength three and give a weight $2g$ to every point. We first construct a Kirkman frame from a derived design. Next we apply this to a construction for OLKF first from a 1-fan  design and then from an S$(3,5,v)$ with a parallel class in every derived design.
\begin{lemma}\label{lem:split}
Let $g$ be a positive even integer and $(Y,\cB)$ an $S(3,K,v)$,
where $K\subseteq\mathbb Z_{\ge3}$. Put
$X=Y\times\Z_2\times I_g$, $G_{y,d}=\{(y,d)\}\times I_g$,
$\cG=\{G_{y,d}:y\in Y,d\in\Z_2\}$ and
$E_y=G_{y,0}\cup G_{y,1}$. Fix $x\in Y$. Suppose $\cP_x\subseteq\{B\in\cB:x\in B\}$
satisfies
$
 Y\setminus\{x\}=\dunion_{B\in\cP_x}(B\setminus\{x\}),
$
and every block through $x$ outside $\cP_x$ has size at least five. Fix $e\in\Z_2$. Suppose the following designs exist.
\begin{itemize}
	\item For each $B\in\cP_x$, there exists a $\KF(g^{2|B|-1})$ on
	$
	\left(\bigcup_{y\in B}E_y\right)\setminus G_{x,e}$
	with groups $
	\{G_{y,d}:y\in B,\ d\in\Z_2\}\setminus\{G_{x,e}\}.
	$
	 \item For each $B\in\cB$ with $x\in B$ and $B\notin\cP_x$, there exists a $\KF((2g)^{|B|-1})$ on
	 $
	 \bigcup_{y\in B\setminus\{x\}}E_y
	 $ with groups $
	 \{E_y:y\in B\setminus\{x\}\}.
	 $
\end{itemize}
Then the union of the block sets of these local frames forms a $\KF(g^{2v-1})$ on $X\setminus G_{x,e}$ with group set $\cG\setminus\{G_{x,e}\}$.
\end{lemma}
\begin{proof}
Put $\cQ_x=\{B\in\cB:x\in B\}\setminus\cP_x$. For each $B\in\cP_x$, denote the block set of the local frame $\KF(g^{2|B|-1})$ by $\cA_B$ and its holey parallel classes by
\[
 \cA_B(y,d,j),\qquad
 G_{y,d}\subseteq \left(\bigcup_{z\in B}E_z\right)\setminus G_{x,e},
 \quad 1\leq j\leq g/2.
\]
Here the class  $\cA_B(y,d,j)$ partitions the local point set with $G_{y,d}$ removed. For each $B\in\cQ_x$, write $\cC_B$ for the local block set of the $\KF((2g)^{|B|-1})$ and write its holey parallel classes as
\[
 \cC_B(y,d,j),\qquad
 y\in B\setminus\{x\},\quad d\in\Z_2,\quad 1\leq j\leq g/2.
\]
The double index $(d,j)$ labels the $g$ classes with hole $E_y$. 
 Each such class partitions $\bigcup_{z\in B\setminus\{x,y\}}E_z$.

Define the block set of the required frame as
\begin{equation}\label{eq:joined}
 \cD_{x,e}=
     \left(\bigcup_{B\in\cP_x}\cA_B\right)
        \cup
     \left(\bigcup_{B\in\cQ_x}\cC_B\right).
\end{equation}
All these blocks are transversal with respect to the final group set $\cG$. It is not difficult to check that all possible transversal pairs in $X\setminus G_{x,e}$ are contained in exactly one block of $\cD_{x,e}$. Therefore it is the block set of a GDD of strength two.
%
%
%
%

We now construct its resolution.
For $1\leq j\leq g/2$, let
\[
 \cD_{x,e}(x,1-e,j)=
         \bigcup_{B\in\cP_x}\cA_B(x,1-e,j).
\]
The class on the right for a given $B$ partitions $\bigcup_{z\in B\setminus\{x\}}E_z$. Since the sets $B\setminus\{x\}$, $B\in\cP_x$, partition $Y\setminus\{x\}$, we obtain
\[
 \dunion_{T\in\cD_{x,e}(x,1-e,j)}T
       =X\setminus(G_{x,e}\cup G_{x,1-e}).
\]

For $y\in Y\setminus\{x\}$, $d\in\Z_2$, and $1\leq j\leq g/2$, define
\[
 \cD_{x,e}(y,d,j)=\cA_{B_y}(y,d,j)
           \cup\bigcup_{\substack{B\in\cQ_x,y\in B}}\cC_B(y,d,j),
\] where $y\in B_y\in \cP_x$.
Indeed, the selected class $\cA_{B_y}(y,d,j)$ covers exactly
\[
 G_{x,1-e}\ \du\ G_{y,1-d}\
      \du\ \bigcup_{z\in B_y\setminus\{x,y\}}E_z.
\]
Every class $\cC_B(y,d,j)$ covers exactly $\bigcup_{z\in B\setminus\{x,y\}}E_z$. By the three-design property of  $(Y,\cB)$, for any given $z\in Y\setminus\{x,y\}$ there is exactly one $B\in\cB$ with $x,y,z\in B$. Consequently
\[
 Y\setminus\{x,y\}
  =(B_y\setminus\{x,y\})
       \ \du\
       \dunion_{\substack{B\in\cQ_x,y\in B}}(B\setminus\{x,y\}).
\]
The point sets covered by the local classes in $\cD_{x,e}(y,d,j)$ are therefore disjoint, and their union is $X\setminus(G_{x,e}\cup G_{y,d})$.

Finally, every local class of every selected block is used exactly once, either in a class with hole $G_{x,1-e}$ or in a class with hole $G_{y,d}$. Every class of an unselected block is also used exactly once, since for each of its holes $E_y$ the $g$ labels $(d,j)$ exhaust its local classes. Hence the new classes partition $\cD_{x,e}$ and give $g/2$ classes for every remaining group. The result is a $\KF(g^{2v-1})$.
\end{proof}

\medskip
\noindent\textit{A construction from a $1$-fan design.}
Let $(Y,\cB_1,\mathcal T)$ be a
$1$-fan S$(3,(K_1,K_T),v)$, meaning that $(Y,\cB_1)$ is an $S(2,K_1,v)$, $(Y,\cB_1\cup\mathcal T)$ is an $S(3,K_1\cup K_T,v)$, and $\cB_1\cap\mathcal T=\varnothing$. For each $x\in Y$, let
 $\cP_x=\{A\in\cB_1:x\in A\}$.

For every $y\ne x$ there is exactly one $A\in\cP_x$ containing $y$, because $\cB_1$ is a 2-design. Thus $\{A\setminus\{x\}:A\in\cP_x\}$ is a parallel class in the design derived at $x$ from $\cB_1\cup\mathcal T$. Its unselected blocks through $x$ are precisely the members of $\mathcal T$ containing $x$.

\begin{lemma}\label{lem:fan-double}
Let $(Y,\cB_1,\mathcal T)$ be a $1$-fan S$(3,(K_1,K_T),v)$ and let $g$ be a positive even integer. Assume $|A|\geq3$ for every $A\in\cB_1$ and $|B|\geq5$ for every $B\in\mathcal T$. If an $\OLKF(g^{2|A|})$ exists for each $A\in\cB_1$ and an $\OLKF((2g)^{|B|})$ exists for each $B\in\mathcal T$, then an $\OLKF(g^{2v})$ exists.
\end{lemma}
\begin{proof}
Take $X=Y\times\Z_2\times\I_g$, $G_{y,d}=\{y\}\times\{d\}\times\I_g$, $E_y=G_{y,0}\cup G_{y,1}$, and $\cG=\{G_{y,d}:y\in Y,d\in\Z_2\}$.

For each $A\in\cB_1$, construct an $\OLKF(g^{2|A|})$ on $X_A=\bigcup_{y\in A}E_y$ with groups $\{G_{y,d}:y\in A,d\in\Z_2\}$. Index its $2g|A|$ frames by the points $p=(x,e,a)\in X_A$; denote by $\cA_{A,p}$ the block set of the frame omitting $G_{x,e}$. Thus
\[
 \Tr_3(\{G_{y,d}:y\in A,d\in\Z_2\})
    =\dunion_{p\in X_A}\cA_{A,p}.
\]

For each $B\in\mathcal T$, construct an $\OLKF((2g)^{|B|})$ on $X_B=\bigcup_{y\in B}E_y$ with the (coarser) group set $\{E_y:y\in B\}$. Its frames are again indexed by the points $p=(x,e,a)\in X_B$, but the frame with this index omits  $E_x=G_{x,0}\cup G_{x,1}$. Write its block set as $\cC_{B,p}$. We have
\[
 \Tr_3(\{E_y:y\in B\})=\dunion_{p\in X_B}\cC_{B,p}.
\]

For each $p=(x,e,a)\in X$ define
\[
 \cD_p=
 \left(\bigcup_{\substack{A\in\cB_1,x\in A}}\cA_{A,p}\right)
 \cup
 \left(\bigcup_{\substack{B\in\mathcal T,x\in B}}\cC_{B,p}\right).
\]
The two kinds of constituent frames satisfy the hypotheses of Lemma~\ref{lem:split} for $x,e$ and the selected collection $\cP_x$. Thus $(X\setminus G_{x,e},\cG\setminus\{G_{x,e}\},\cD_p)$ is a $\KF(g^{2v-1})$. The resolution is obtained by the class combinations in that lemma, with each chosen local frame carrying the fixed index $p$.

Finally we establish 
 $\Tr_3(\cG)=\dunion_{p\in X}\cD_p$.
Let $T$ be any transversal triple of $X$ and let $\operatorname{supp}(T)=\{y:T\cap E_y\ne\varnothing\}$. Since each coarse group consists of only two final fine groups, $|\operatorname{supp}(T)|$ is either two or three.

\emph{Case 1: $|\operatorname{supp}(T)|=3$.} Write $\operatorname{supp}(T)=\{x,y,z\}$. By the  property of $S(3,K_1\cup K_T,v)$, there is a unique block $D\in\cB_1\cup\mathcal T$ containing these indices. If $D\in\cB_1$, the local OLKF on the finer groups contains $T$ in exactly one of the $\cA_{D,p}$s. If $D\in\mathcal T$, $T$ is transversal also with respect to the coarser groups, so the local OLKF contains it in exactly one of the $\cC_{D,p}$s. In either case $T$ occurs in the corresponding global $\cD_p$ and cannot occur via any other local block.

\emph{Case 2: $|\operatorname{supp}(T)|=2$.} Without loss of generality, $T=\{u,v,w\}$ with $u\in E_x$, $v\in G_{y,0}$, and $w\in G_{y,1}$, for distinct $x,y$. Since $\cB_1$ is an $S(2,K_1,v)$, a unique $A\in\cB_1$ contains $x,y$. The triple is transversal with respect to the groups of the local OLKF on $X_A$ and thus belongs to exactly one local frame $\cA_{A,p}$. It cannot occur in any $\cC_{B,p}$, since two of its points are in the same coarse group $E_y$. It cannot occur in another $\cA_{A',p'}$, by the uniqueness of $A$. Hence $T$ again occurs exactly once in the global family.

The $2gv$ resulting frames partition all transversal triples of $X$, and there are $g$ frames omitting each group, indexed by its $g$ points.
This proves the lemma.
\end{proof}

\medskip
\noindent\textit{A construction from an $S(3,5,v)$ with a parallel class in every derived design.}
The next construction requires a modification of the local OLKF on five coarse groups. Unlike the 1-fan construction, the choice of a parallel class through $x$ can depend on $x$, and there is no requirement that all chosen classes come from a common 2-design.

\begin{lemma}\label{prop:34}
Let $(Y,\cB)$ be an $S(3,5,v)$ such that for every $x\in Y$
there is a subfamily $\cP_x\subseteq\{B\in\cB:x\in B\}$ 
with $\biguplus_{B\in\cP_x}(B\setminus\{x\})=Y\setminus\{x\}$.
Assume the following local construction exists. On the index set $\I_5$ take
\[
 Z=\I_5\times\Z_2\times\I_6,\quad
 G_{i,d}=\{i\}\times\{d\}\times\I_6,\quad E_i=G_{i,0}\cup G_{i,1}.
\]
Suppose an $\OLKF(12^5)$ is given on $Z$ with groups $\{E_i:i\in\I_5\}$. For every $p=(c,d,a)\in Z$, denote the block set of its frame omitting $E_c$ by $\cF_p$.
For every such $p$, suppose there is a $\KF(6^9)$ with block set $\widehat{\cF}_p$ on $Z\setminus G_{c,d}$, with groups $\{G_{i,e}:i\in\I_5,e\in\Z_2\}\setminus\{G_{c,d}\}$, satisfying the following compatibility conditions.

\begin{enumerate}
\item  $\cF_p\subseteq\widehat{\cF}_p$ and $\cN_p:=\widehat{\cF}_p\setminus\cF_p$ has a partition
\[
 \cN_p=\dunion_{i\in\I_5\setminus\{c\}}\cN_p(i),\quad
 \cN_p(i)\subseteq \Tr_3(\{G_{c,1-d},G_{i,0},G_{i,1}\}).
\]
\item For every fixed $c,d,i$ with $i\ne c$, the six sets $\cN_{(c,d,a)}(i)$, $a\in\I_6$, satisfy
\begin{equation}\label{eq:extensionpartition}
 \dunion_{a\in\I_6}\cN_{(c,d,a)}(i)
 =\{\{u,v,w\}:u\in G_{c,1-d},\
                      v\in G_{i,0},\ w\in G_{i,1}\}.
\end{equation}
\end{enumerate}
Then there exists an $\OLKF(6^{2v})$.
\end{lemma}
\begin{proof}
For fixed $p$ and
$i\ne c$, the pairs between the three groups supporting $\cN_p(i)$
can occur only in $\cN_p(i)$, not in $\cF_p$ or the other new block sets.
Thus $\cN_p(i)$ is a $\TD(2,3,6)$ of 36 blocks.
Condition~\eqref{eq:extensionpartition} imposes disjointness in addition to these pair properties.

Let $(Y,\cB)$ be the given $S(3,5,v)$. For each $x\in Y$, fix a collection $\cP_x\subseteq\{B\in\cB:x\in B\}$ such that the sets $B\setminus\{x\}$, $B\in\cP_x$, partition $Y\setminus\{x\}$. 

Take the final point set and group set to be
\[
 X=Y\times\Z_2\times\I_6,\qquad
 \cG=\{G_{y,d}:y\in Y,d\in\Z_2\},
\]
where $G_{y,d}=\{y\}\times\{d\}\times\I_6$ and $E_y=G_{y,0}\cup G_{y,1}$.
For each $B\in\cB$, let $\lambda_B:\I_5\to B$ be a fixed bijection. Transfer the entire local construction on $Z$, including the OLKF and all its extensions, to $X_B=B\times\Z_2\times\I_6$ by the map $(i,d,a)\mapsto(\lambda_B(i),d,a)$.

For $p=(x,e,a)\in X_B$, denote the transferred original and extended block sets by $\cF_{B,p}$ and $\widehat{\cF}_{B,p}$, respectively. These are block sets of a $\KF(12^4)$ on $X_B\setminus E_x$ with the coarse groups, and a $\KF(6^9)$ on $X_B\setminus G_{x,e}$ with the fine groups, respectively. Let $\cN_{B,p}(y)$ denote the transferred new TD on $G_{x,1-e},G_{y,0},G_{y,1}$, for $y\in B\setminus\{x\}$.

For each $p=(x,e,a)\in X$, define the required block set
\[
 \cD_p=
   \left(\bigcup_{B\in\cP_x}\widehat{\cF}_{B,p}\right)
     \cup
   \left(\bigcup_{\substack{B\in\cB\\x\in B, B\notin\cP_x}}
                               \cF_{B,p}\right).
\]
By Lemma~\ref{lem:split} with $g=6$, this is a $\KF(6^{2v-1})$ on $X\setminus G_{x,e}$ with group set $\cG\setminus\{G_{x,e}\}$. In particular, its classes are the unions specified in that lemma; the extended frame is used exactly for a selected block of $\cP_x$.

We establish the triple partition by separating the triples according to their support.

\emph{Case 1: three distinct indices.}
The triple has support $\{y,z,w\}$ with distinct indices. There is a unique $B\in\cB$ containing these three indices. In the transferred $\OLKF(12^5)$ on $X_B$ the triple occurs exactly once, in some $\cF_{B,p}$, with $p=(x,e,a)$. Whether or not $B\in\cP_x$, the triple occurs in $\cD_p$: the extended frame contains the entire original block set and has no new block on three distinct indices. Conversely it cannot occur in any other local frame on $B$, or on any other block of $\cB$. Hence these triples retain precisely their original multiplicity one.

\emph{Case 2: exactly two indices.}
Write the triple as $T=\{u,v,w\}$ with $u\in G_{x,1-e}$, $v\in G_{y,0}$ and $w\in G_{y,1}$, where $x\ne y$ and $e\in\Z_2$. No original coarse-group frame contains $T$. By condition (1) on new blocks, $T$ can occur only in a new TD of an extended frame indexed by a point $p=(x,e,a)$: its singleton fibre must be the fibre of the index of that frame. Among the selected blocks in $\cP_x$ there is exactly one $B_y$ containing $y$. This is the only local block on which an extension with the required index can be used and can contain $T$. By the transferred version of \eqref{eq:extensionpartition},
\[
 \dunion_{a\in\I_6}\cN_{B_y,(x,e,a)}(y)
  =\{\{u',v',w'\}:u'\in G_{x,1-e},\
                       v'\in G_{y,0},\ w'\in G_{y,1}\}.
\]
Thus $T$ belongs to the new blocks of exactly one $\widehat{\cF}_{B_y,(x,e,a)}$, and hence to exactly one $\cD_{(x,e,a)}$.

A transversal triple cannot be wholly contained in a single fibre, since that fibre contains only two fine groups. The two cases therefore exhaust $\Tr_3(\cG)$ and establish its partition into the $12v$ frames $\cD_p$, with six omitting each fine group. This proves the result.
\end{proof}

\section{Kirkman frames from derived designs}\label{sec:derived}
\subsection{Weight six on the blocks of a Steiner triple system}
\begin{lemma}[Projective subline designs; \cite{Lei}, Lemmas 2.1(1) and 5.3]\label{lem:sublines}
For a prime power $q$ and $m\geq1$, the sublines of $\operatorname{PG}(1,q^m)$ over $\F_q$ form a point-transitive $S(3,q+1,q^m+1)$. The design derived at $\infty$ is the affine line design on $\F_q^m$.
\end{lemma}
\begin{proof}
Let $F=\F_{q^m}$ and let $F_0=\F_q$ be its subfield. Take
 $Y=F\cup\{\infty\}$ and $L_0=F_0\cup\{\infty\}$.

The group $\Gamma=\operatorname{PGL}(2,F)$ acts on $Y$ by the fractional linear transformations $z\mapsto(\alpha z+\beta)/(\gamma z+\delta)$, where $\alpha,\beta,\gamma,\delta\in F$, $\alpha\delta-\beta\gamma\ne0$, and the usual conventions at poles and at $\infty$ are understood. Define the block set
 $\mathcal L=\{\sigma(L_0):\sigma\in\Gamma\}$.

Every block has $q+1$ points. The action of $\Gamma$ on $Y$ is sharply 3-transitive; the action of $\operatorname{PGL}(2,F_0)$ on $L_0$ is likewise sharply 3-transitive. Consequently, given three ordered distinct points $u,v,w\in Y$, there is a unique $\sigma\in\Gamma$ sending $(\infty,0,1)$ to $(u,v,w)$. In particular, $\sigma(L_0)$ contains these three points.

If another block $\rho(L_0)$ contains $u,v,w$, then $\rho^{-1}(u),\rho^{-1}(v),\rho^{-1}(w)$ are three distinct points of $L_0$. Choose $\eta\in\operatorname{PGL}(2,F_0)$ mapping $(\infty,0,1)$ to this ordered triple. By sharp 3-transitivity, $\rho\eta=\sigma$. Since $\eta(L_0)=L_0$, it follows that $\rho(L_0)=\sigma(L_0)$. Hence $(Y,\mathcal L)$ is an $S(3,q+1,q^m+1)$, and $\Gamma$ acts transitively on its points.

Now consider the blocks containing $\infty$. If $\infty\in\sigma(L_0)$, choose $\eta\in\operatorname{PGL}(2,F_0)$ with $\eta(\infty)=\sigma^{-1}(\infty)$. The transformation $\sigma\eta$ fixes $\infty$ and therefore has the form $z\mapsto a+bz$, with $a\in F$ and $b\in F^\times$. Since $\eta$ stabilizes $L_0$, we obtain
\[
 \{L\in\mathcal L:\infty\in L\}
   =\{\{\infty\}\cup(a+bF_0):a\in F,\ b\in F^\times\}.
\]
Deleting $\infty$ gives point set $F$ and block set
$\{a+bF_0:a\in F,b\in F^\times\}$, with repeated descriptions of the same affine line identified. Upon identifying $F$ with the $m$-dimensional vector space over $F_0$, these blocks are exactly its affine lines. For any fixed one-dimensional $F_0$-subspace $bF_0$, its distinct cosets constitute a parallel class. This also describes an explicit parallel class in the derived design.
\end{proof}
We use three point-transitive quadruple systems. Their derived
systems determine the triples of group indices on which we place
the frames required in Lemma~\ref{lem:sqs}.
\begin{center}\small
\begin{tabular}{@{}rll@{}}\toprule
$k$ & $\mathrm{SQS}(k)$ & Derived $\mathrm{STS}(k-1)$\\\midrule
16 & Planes of $\mathrm{AG}(4,2)$ & Lines of $\PG(3,2)$\\
28 & Sublines of $\PG(1,27)$ & Lines of $\mathrm{AG}(3,3)$\\
40 & Doubling of an $\mathrm{SQS}(20)$ & Doubled Netto system on 39 points\\
\bottomrule\end{tabular}
\end{center}
For a derived STS $(Y,\mathcal L)$, replace each index
$x\in Y$ by $G_x=\{x\}\times\Z_2\times\F_3$ and write
$x_{bu}=(x,b,u)$. For a function $\tau$ on its lines, use on
each $L=\{x,y,z\}\in\mathcal L$ the triples $\{x_{bu},y_{cv},z_{fw}\}$ satisfying
\begin{equation}
 b+c+f=0\quad\text{in }\Z_2,\qquad u+v+w=\tau(L)\quad\text{in }\F_3.
 \label{eq:lineframes}
\end{equation}
On each line this is a $\mathrm{TD}(2,3,6)$. Taking both sums
in $\Z_2$ and all three sums in $\F_3$ gives an
$\mathrm{LGDD}(6^3)$. For each of the six choices we require
a frame resolution on the weighted STS. For $k=16,28$ one initial resolution suffices. For $k=40$ we use
two. The following lemma gives the required isomorphisms.

\begin{lemma}
	\label{lem:transport}
Let $(Y,\mathcal L)$ be an $\mathrm{STS}$. Put
$X=Y\times\Z_2\times\F_3$ and
$\mathcal G=\{G_x:x\in Y\}$, where
$G_x=\{x\}\times\Z_2\times\F_3$. W, and write $x_{bu}=(x,b,u)$.
For $j=0,1,2$, let $\tau_j\colon\mathcal L\to\F_3$ be a function.
Suppose that the block set
\[
 \mathcal B_j=
 \bigcup_{L=\{x,y,z\}\in\mathcal L}
 \bigl\{\{x_{bu},y_{cv},z_{ft}\}:
 b+c+f=0,\ u+v+t=\tau_j(L)\bigr\}
\]
admits a partition into holey parallel classes, so that
$(X,\mathcal G,\mathcal B_j)$ is a Kirkman frame,
where the binary and ternary subscripts range over $\Z_2$ and
$\F_3$, respectively, and their sums are taken in $\Z_2$ and $\F_3$, respectively. Repeated choices of these frames are allowed.

For each $j=0,1,2$, let $g_j\in\operatorname{Aut}(Y,\mathcal L)$
and $w_j\colon Y\to\F_3$. Suppose that, for every $L\in\mathcal L$,
the three values
\[
 \lambda_j(L):=\tau_j(g_jL)+\sum_{x\in L}w_j(x),
 \qquad j=0,1,2,
\]
are pairwise distinct, where $g_jL=\{g_j(x):x\in L\}$.
Then all transversal triples on $X$ whose group indices form a line
of $\mathcal L$ can be partitioned into six Kirkman frames of type
$6^{|Y|}$ with the common group set $\mathcal G$.
\end{lemma}

\begin{proof}
For each line $L\in\mathcal L$ and each
$(\varepsilon,\lambda)\in\Z_2\times\F_3$, let
\[
 \mathcal D_{\varepsilon,\lambda}(L)=
 \bigl\{\{x_{bu},y_{cv},z_{ft}\}:L=\{x,y,z\},
 b+c+f=\varepsilon,\ u+v+t=\lambda\bigr\},
\]
where the subscripts range over the same fields as in the statement.
For any pair of points from two distinct groups indexed by $L$,
the two sum equations uniquely determine the subscripts of the
point in the third group. Thus
$\mathcal D_{\varepsilon,\lambda}(L)$ is a
$\mathrm{TD}(2,3,6)$ on the three groups indexed by $L$.
Moreover, the six such block sets partition all transversal triples
on these three groups, since every triple has a unique binary sum
and a unique ternary sum. Since each pair of distinct indices lies
on exactly one line of the STS, each $(X,\mathcal G,\mathcal B_j)$
is indeed a $\GDD(2,3,6|Y|)$ of type $6^{|Y|}$.

For $j=0,1,2$, define a permutation $\phi_j$ on $X$ by
\[
 \phi_j((g_j(x),b,u))=(x,b,u+w_j(x)).
\]
Then $\phi_j(G_{g_j(x)})=G_x$ for each $x\in Y$.
In particular, if a holey parallel class of $\mathcal B_j$
partitions $X\setminus G_{g_j(x)}$, its image under $\phi_j$
partitions $X\setminus G_x$. As $\phi_j$ is a bijection
that permutes the groups, it also preserves the
pair property of the underlying GDD and maps the original
partition of the block set into a partition of the image block set.
Consequently, $(X,\mathcal G,\mathcal B'_j)$, where
$\mathcal B'_j=\{\phi_j(B):B\in\mathcal B_j\}$,
is a Kirkman frame isomorphic to the original one.

Fix a line $L=\{x,y,z\}\in\mathcal L$.
Since $g_j$ is an automorphism, $g_jL\in\mathcal L$.
A block of $\mathcal B_j$ supported on $g_jL$ has binary sum zero
and ternary sum $\tau_j(g_jL)$. Its image under $\phi_j$ is
supported on $L$, has binary sum zero, and has ternary sum
\[
 \tau_j(g_jL)+w_j(x)+w_j(y)+w_j(z)=\lambda_j(L).
\]
Conversely, every triple in $\mathcal D_{0,\lambda_j(L)}(L)$
has, under $\phi_j^{-1}$, binary sum zero and ternary sum
$\tau_j(g_jL)$ on $g_jL$, and hence its preimage belongs to
$\mathcal B_j$. It follows that
\[
 \mathcal B'_j=
 \bigcup_{L\in\mathcal L}\mathcal D_{0,\lambda_j(L)}(L).
\]
By hypothesis, $\{\lambda_0(L),\lambda_1(L),\lambda_2(L)\}=\F_3$
for every $L\in\mathcal L$. Hence the three block sets
$\mathcal B'_0,\mathcal B'_1,\mathcal B'_2$ are pairwise disjoint
and together contain exactly the transversal triples supported
on the lines of $\mathcal L$ with binary sum zero.

Finally, define $\psi((x,b,u))=(x,b+1,u)$, where the addition
is in $\Z_2$. This permutation fixes every group setwise and
changes the binary sum of a triple by $3\equiv1\pmod2$,
without changing its ternary sum or its group indices.
Thus, for each $j$, the image of the frame with block set
$\mathcal B'_j$ under $\psi$ is again a Kirkman frame, with block set
\[
 \mathcal B''_j=
 \bigcup_{L\in\mathcal L}\mathcal D_{1,\lambda_j(L)}(L).
\]
These three block sets are pairwise disjoint and cover exactly
the transversal triples supported on the lines of $\mathcal L$
with binary sum one. They are also disjoint from the three
block sets with binary sum zero.
The six Kirkman frames therefore partition the required set
of transversal triples.
\end{proof}

\begin{proposition}\label{prop:weighted}
For each $k\in\{16,28,40\}$ there exists a point-transitive
$S(3,4,k)$ whose derived STS $(Y,\mathcal L)$ at a distinguished
point admits six Kirkman frames of type $6^{k-1}$. With
$X=Y\times\Z_2\times\F_3$, $G_x=\{x\}\times\Z_2\times\F_3$,
$\cG=\{G_x:x\in Y\}$, their block sets $\cB_a$, $a\in I_6$,
satisfy
\[
 \dunion_{a\in I_6}\cB_a
 =\dunion_{L\in\mathcal L}\Tr_3(\{G_x:x\in L\}).
\]
The three master systems are those specified in the preceding table.
\end{proposition}
\begin{proof}
Use the initial resolutions and point permutations in the following
three constructions. For $k=16,28$ one initial frame is used
three times, and for $k=40$ two initial frames suffice.
The distinct ternary sums verified there satisfy
Lemma~\ref{lem:transport}, yielding six frames on the $k-1$
groups of the derived STS, of types $6^{15}$, $6^{27}$ and $6^{39}$,
respectively. Their block sets partition all triples supported on the lines of the STS.
\end{proof}

\subsubsection{Initial resolutions and their orbit codes}\label{app:sts}
We now describe the initial frame data and verify the orbit codes
used in the three weighted constructions.
For any initial frame, let $\tau:\mathcal L\to\Z_3$
denote its ternary sum function.
For $k=16,28$, the same initial frame is used for
all three inputs, so $\tau_0=\tau_1=\tau_2=\tau$.
For $k=40$, two distinct initial frames are used,
and the following encoding applies to each of them separately.

For an ordered line \((x,y,z)\), the code
\begin{equation}
    (b,c,v-u)
    \label{eq:linecode}
\end{equation}
identifies a block orbit under simultaneous ternary shifts.
Indeed, for a block $\{x_{bu},y_{cv},z_{fw}\}$ with
$b+c+f=0$ and $u+v+w=\tau(L)$, translating all ternary
coordinates by $-u$ gives its unique representative with first
ternary coordinate zero. If $d=v-u$, its labels are then
$(b,0)$, $(c,d)$ and $(b+c,\tau(L)-d)$.
Conversely, each $(b,c,d)\in\Z_2^2\times\Z_3$ produces one
such representative. The common shift acts freely, so the
$36$ blocks on the ordered line form exactly twelve orbits.

If cyclic rotation of the line is allowed, the code transforms as
$(b,c,d)\mapsto(c,b+c,d+\tau(L))$, since
$w-v=\tau(L)-2d=\tau(L)+d$ after normalization.
When $\tau(L)\ne0$, the three all-zero binary codes form a
single orbit, and every binary word of weight two has a unique
rotation with its zero first. Thus the four orbit representatives
are $(0,0,0)$ and $(0,1,d)$, $d\in\Z_3$.

\subsubsection{Sixteen groups}\label{sec:16}
Represent \(\F_{16}=\F_2[t]/(t^4+t+1)\), and label
\(x=\sum_{i=0}^3x_it^i\) by the integer \(\sum_{i=0}^3x_i2^i\).
On $\F_{16}$ the affine planes are precisely the four-subsets
with sum zero; each three distinct points have the unique fourth
point given by their sum. Translations act transitively.
The design derived at zero has the fifteen nonzero indices and
lines $\{x,y,x+y\}$, as required.
The subgroup \(H=\langle t^3\rangle\) of \(\F_{16}^\times\) has order five.
It acts freely on the nonzero indices and on the lines. The seven line
orbits have representatives and assigned values \(\tau\) as follows.
\[
\setlength{\arraycolsep}{3pt}
\begin{array}{c|ccccccc}
L&\{1,2,3\}&\{1,4,5\}&\{1,6,7\}&\{1,8,9\}&
\{1,10,11\}&\{2,4,6\}&\{2,5,7\}\\
\hline
\tau &0&0&0&1&1&1&0
\end{array}
\]
Extend $\tau$ by $H$-invariance. In Table~\ref{tab:16:G0}
develop the three columns by
$(x,b,u)\mapsto(hx,b,u+r)$, $h\in H$, $r\in\F_3$.
Each undeveloped column covers every point outside its indicated hole once.
The holes $1,2,4$ represent the three cosets of $H$ and
each group is missed three times. To check the blocks, take
each line to its displayed representative by the unique
multiplier in $H$ and order the image by increasing index.
The twelve codes~\eqref{eq:linecode} obtained from the
initial blocks occur once on each of the seven representatives.
Thus every block orbit is represented exactly once, giving the
required $35\cdot36$ blocks after development.
In particular, the three initial classes contain 28 blocks each,
and each has $15$ images, giving $45$ holey parallel classes.
The $84$ initial blocks account for all block orbits, so these
classes resolve the weighted GDD with sum function $\tau$.
Denote the resulting frame by $\mathcal F_0$.

Let $g(x)=(t^2+t)x$ (multiplier labelled $6$) and let $w$ be the indicator of $4H$.
Apply the permutation
\[
 (gx,b,u)\longmapsto(x,b,u+w(x))
\]
twice in succession. On a line $L$ the first change of sum is
$\Delta(L)=\tau(gL)-\tau(L)+\sum_{x\in L}w(x)$.
In the order displayed above the differences are
$1,2,1,1,2,1,2$. $g$ has order three and
cycles the three cosets. Thus
$\Delta(L)+\Delta(gL)+\Delta(g^2L)=0$ since the three shifts
at each point sum to one. The function $\Delta$ is $H$-invariant because $g$ commutes
with $H$ and $\tau,w$ are $H$-invariant. Hence the seven checked
values imply $\Delta(L),\Delta(gL),\Delta(g^2L)\ne0$ for every
line $L$. Three nonzero elements of $\F_3$ with sum zero are equal. The successive sums on $L$ are therefore
$\tau(L)+j\Delta(L)$ for $j=0,1,2$, as required.
Here the second iterate of the point permutation is
$(g^2x,b,u)\mapsto(x,b,u+w(x)+w(gx))$.
Thus the input frame is used three times with automorphisms
$(1,g,g^2)$ and shifts $(0,w,w+w\circ g)$ in
Lemma~\ref{lem:transport}. Its three output sums are pairwise
distinct, and the binary complements supply the other three frames.

\subsubsection{Twenty-eight groups}\label{sec:28}
In $\mathrm{AG}(3,3)$ write $x=(x_0,x_1,x_2)$ and
let $[y]$ be the multiple of $y\ne0$ whose first nonzero entry
is one. On a line of direction $d=[d]$ take $\tau(L)=-\alpha(d)$,
with $\alpha$ as in~\eqref{eq:directions}.
We construct one frame resolution below and use it for all three inputs, so $\tau_0=\tau_1=\tau_2=\tau$
in Lemma~\ref{lem:transport}, and seek two images with different
sums in every direction. A linear shift has sum zero on each line. For a homogeneous quadratic form $w$ the identity is
\[
  \sum_{t\in\F_3}w(x+td)=-w(d),
\]
since $\sum t=0$ and $\sum t^2=-1$ in $\F_3$.
Use the identity and the zero shift for $j=0$. For $j=1,2$
take the following invertible linear maps and quadratic forms.
\[
\begin{array}{ll}
 g_1x=(-x_2,x_1+x_2,x_0), & w_1(x)=x_0x_1-x_1^2,\\
 g_2x=(x_2,x_0,x_1+x_2),  & w_2(x)=x_0(x_1+x_2).
\end{array}
\]
The transformed sum is $-\alpha_j(d)$, where
$\alpha_j(d)=\alpha([g_jd])+w_j(d)$. Take
\begin{equation}\label{eq:directions}
\setlength{\arraycolsep}{2.25pt}
\begin{array}{c|rrrrrrrrrrrrr}
 d &001&010&011&012&100&101&102&110&111&112&120&121&122\\\hline
 \alpha &2&1&1&1&0&0&0&0&0&2&1&2&2\\
 \end{array}
\end{equation}
Here $\alpha_0=\alpha$; the distinctness check for the three
direction functions is given below.

For the initial resolution in Proposition~\ref{prop:weighted},
use~\eqref{eq:lineframes} with ternary sum $-\alpha(d)$ from
\eqref{eq:directions} on every line of direction $d$ in $\F_3^3$.
Put $H=\{x:x_0=0\}$. The group
$H\times\F_3$ acts by $(x,b,u)\mapsto(x+h,b,u+r)$.
The action is free on points, so a nonidentity element
stabilizing a block cycles its three points. Thus $h\ne0$,
$d_0=0$, and the ternary labels are $u,u+r,u+2r$, with sum zero,
contrary to $\alpha(d)\ne0$ for $d_0=0$.
Thus the $117\cdot36$ blocks form $156$ orbits of length $27$.

The columns of Table~\ref{tab:28:F0} are classes missing the
groups at $(\lambda,0,0)$ for $\lambda=0,1,2$. Each covers all
six labels at every other point. For $d_0\ne0$ write the line
as $(x,x+d,x+2d)$ with $x_0=0$. The twelve codes
\eqref{eq:linecode} occur once for each such direction.
For $d_0=0$ the common first coordinate is invariant. The four
cyclic codes described above occur once for each direction and
each common first coordinate. This accounts for
$9\cdot12+4\cdot3\cdot4=156$ orbits. Development gives $81$
classes, three missing each group. Each initial class contains
52 blocks and the three columns account for all 156 block orbits.
Their developments therefore resolve all $117\cdot36=4212$ blocks
of the GDD with sum function $\tau(L)=-\alpha(d)$.
Denote the resulting frame by $\mathcal F_0$.

Use this frame for all three inputs to Lemma~\ref{lem:transport}.
Use the above automorphisms and shifts $g_1,g_2,w_1,w_2$, with $g_0=1$ and $w_0=0$.
For a line of direction $d$, the output sums are
$-\alpha(d),-\alpha_1(d),-\alpha_2(d)$.
For clarity, in the direction order of~\eqref{eq:directions},
the two new direction functions are
\[
 \begin{array}{c|rrrrrrrrrrrrr}
 d&001&010&011&012&100&101&102&110&111&112&120&121&122\\\hline
 \alpha_1&1&0&2&2&2&2&2&1&2&0&2&1&1\\
 \alpha_2&0&2&0&0&1&1&1&2&1&1&0&0&0
 \end{array}
\]
Each column, together with $\alpha(d)$, contains $0,1,2$.
This verifies the distinct-sum condition on all 117 lines,
since the sums depend only on their direction.
The sublines of $\PG(1,27)$ through infinity induce this
affine triple system by Lemma~\ref{lem:sublines}.

\subsubsection{Forty groups}\label{sec:40}

Let $W=\F_{19}\cup\{\infty\}$. Use the Netto
$\mathrm{SQS}(20)$~\cite[Example~2]{Huber}, obtained by developing
$\{\infty,a,a+c,a+8c\}$, $a\in\F_{19}$ and
$c\in (\F_{19}^{\times})^2$, under $\PSL(2,19)$.
Equivalently, take these blocks and their images under
$z\mapsto d-1/z$ for $d\in\F_{19}$, identifying repeated blocks.
The finite checks are as follows: the resulting set has $285$
quadruples, the $4\cdot285$ constituent triples are distinct,
and the set is invariant under $z\mapsto z+1$ and $z\mapsto-1/z$,
which generate $\PSL(2,19)$. The blocks containing $\infty$ are
precisely the original $57$ blocks, so the derived STS is the
Netto system with the stated lines.

On $W\times\Z_2$ take the even binary lifts of every quadruple
of this SQS, together with $\{(x,0),(x,1),(y,0),(y,1)\}$
for each $\{x,y\}\in\binom W2$. This is the doubling construction
of~\cite[Construction~3.1]{HH}. A triple with three distinct
first coordinates has a unique completion by the SQS property
and the even-sum condition; one with two distinct first coordinates
has a unique completion in the second family. Hence it is an
$\mathrm{SQS}(40)$. The diagonal action of $\PSL(2,19)$ and
simultaneous interchange of both copies act transitively on its points.
At $(\infty,0)$ the derived STS has point set
$Y=(\F_{19}\times\Z_2)\cup\{\ast\}$, where $\ast=(\infty,1)$.
Its lines are $\{(x,0),(x,1),\ast\}$ and the even binary lifts of
$\{a,a+c,a+8c\}$ for the above $a,c$.
Write $p_{bu}=(p,b,u)$ in the weighted point set
$Y\times\Z_2\times\F_3$ and encode the index $p=(x,s)$ by
$\kappa(p)=2[x]_{19}+s$, with $\kappa(\ast)=38$. Here $[x]_{19}$
is the least nonnegative integer representative of $x$.

For $p\in Y$ define $\eta((x,s))=s$ and $\eta(\ast)=2$,
with values in $\F_3$.
Let \(T_a\) denote translation by \(a\) in the \(\F_{19}\) coordinate
and let \(M\) be multiplication by \(7\) in that coordinate. Both
maps fix \(\ast\). The element \(7\) has order three.
The translations and $M$ have seven line orbits. Using the
index codes $\kappa(p)$, the representatives are as follows:
\[
 (0,1,38),\ (0,2,16),\ (0,3,17),\ (0,4,10),\ (0,5,11),\ (0,8,26),\ (0,9,27)
\]
Assign $\tau_0$ the values $0,0,0,1,0,2,0$, respectively.
Extend by translation and by
$\tau_0(ML)=\tau_0(L)+\sum_{x\in L}\eta(x)$.
This is well defined since $M^3=1$ and the sum of $\eta$
vanishes on each line fixed up to translation: such a line
either contains $\ast$ and both binary labels at one finite index,
or its three indices are cyclically permuted by an affine map
with multiplier $7$, which forces all three binary labels equal.
Let $g$ multiply
the field coordinate by $4$, fixing $\ast$, and let $w$ be
one on the odd point codes and zero elsewhere. Put
\[
 \tau_1(L)=\tau_0(gL)+\sum_{x\in L}w(x).
\]
Put $\tau_2=-\tau_0-\tau_1$. Since $g$ commutes with $M$, normalizes translations, and
$w,\eta$ depend only on the copy label (or the point $\ast$),
$\tau_0,\tau_1$ are translation invariant and satisfy the same
increment rule. Since $-2=1$ in $\F_3$, $\tau_2$ does too:
all three satisfy
$\tau_j(ML)=\tau_j(L)+\sum_{x\in L}\eta(x)$.
On the seven representatives the differences $\tau_1-\tau_0$
are $1,2,2,2,2,2,1$, respectively. Hence the three sums are
distinct on every line. The first frame gives the second by
$(gx,b,u)\mapsto(x,b,u+w(x))$. It remains to resolve the
designs for $j=0,2$.

The following maps form a group $A$ of order $171$ and preserve
both designs. In fact $\eta(T_aM^kp)=\eta(p)$, so the composite
of two maps with parameters $(a,k,r)$ and $(a',k',r')$
has parameters $(a+7^ka',k+k',r+r')$.
\[
 g_{a,k,r}(p,b,u)=(T_aM^kp,b,u+k\eta(p)+r),
 \quad (a,k,r)\in\F_{19}\times\Z_3\times\Z_3.
\]
In each of Tables~\ref{tab:40:j0} and~\ref{tab:40:j2}, the integer
indices are decoded by $\kappa^{-1}$. Develop the column for
the hole with code $h$ under
\[
 K_h=\{g_{0,k,-hk}:k\in\Z_3\}\quad(h=0,1),\qquad
 K_{38}=\{g_{a,k,-2k}:a\in\F_{19},\ k\in\Z_3\}.
\]
The following checks apply to each table separately.
In each column one triple has stabilizer of order three in $A$,
contained in $K_h$. All the others have trivial stabilizer.
For the three columns these exceptional rows are respectively
$26,22,1$ in the first table and $3,3,1$ in the second.
Thus the three columns give $25\cdot3+1$, $25\cdot3+1$ and
$57+19$ blocks. In each column the $228$ points outside
the hole occur once.

To compare the $54$ orbits under $A$, for each finite point
$(p,b,u)$ of a triple with $p=(x,s)$, send its field coordinate
and ternary label to zero by taking
\[
 a=-7^k x,\qquad r=-u-k\eta(p).
\]
For $k=0,1,2$ and each finite point, encode each image
$(p,b,u)$ by $(\kappa(p),b,u)$, sort the three codes and
take the least resulting triple over these choices. The $54$ minima are distinct, accounting
for $51\cdot171+3\cdot57=8892$ blocks, the required number.
For $h=0,1$ take the images of the resulting class under
$g_{a,0,r}$, and for $h=38$ under $g_{0,0,r}$. These are
left coset representatives for $K_h$ in $A$. The three possible
values of $r$ for each finite $a$ give three classes with the
hole of code $2[a]_{19}+h$; the three values of $r$ for $h=38$
give three classes with hole $\ast$. Since each block
stabilizer lies in its column subgroup, every block occurs once.
The $57+57+3$ classes miss each group three times.
Thus Tables~\ref{tab:40:j0} and~\ref{tab:40:j2} supply the
resolutions of the two required frames $\mathcal F_0,\mathcal F_2$,
each with $8892$ blocks. In
Lemma~\ref{lem:transport}, take the first frame twice and the
second frame once, with input sums $(\tau_0,\tau_0,\tau_2)$.
Use $(g_0,g_1,g_2)=(1,g,1)$ and $(w_0,w_1,w_2)=(0,w,0)$.
The transformed sums are precisely $\tau_0,\tau_1,\tau_2$;
here $\tau_1$ denotes an output sum function, not the sum
function of a third input frame.
The distinct-sum check above now applies, giving the required
six frames without a separate resolution of the sum-$\tau_1$ design.

\subsection{A frame-derived \texorpdfstring{$H$}{H}-design}\label{sec:38}
Following the direct construction of frame-derived $H$-designs
by automorphisms~\cite[Section~3]{CZZ}, we give three initial
blocks and one initial holey parallel class. Since the group is
point-transitive, it suffices to resolve one derived design.
\begin{proposition}\label{prop:38}
There exists an $\FDH(38,2,4,3)$.
\end{proposition}
\begin{proof}
\label{app:fdh}
We use the orbit method of~\cite[Section~3]{CZZ}.
All field arithmetic in this proof is in $\F_{37}$.
Put
\[
 M=\{z^4:z\in\F_{37}^{\times}\}
   =\{1,7,9,10,12,16,26,33,34\},\qquad C=\{1,10,26\}.
\]
Two nonzero vectors in $\F_{37}^2$ represent the same point when one is
a square multiple of the other. Since $2$ is a nonsquare, the point set $X$ consists of the
$76$ classes represented by $x_b=[2^b(x,1)^{\mathsf T}]$ and
$\infty_b=[2^b(1,0)^{\mathsf T}]$, for $x\in\F_{37}$, $b\in\Z_2$.
The groups are $G_x=\{x_0,x_1\}$, indexed by $\PG(1,37)$.
The action of $\operatorname{SL}(2,37)$ on the vectors factors through
$A=\PSL(2,37)$, because $-1$ is a square.
It is point-transitive, since every nonzero vector extends to a
determinant-one basis. The stabilizer of $r=\infty_0$ acts on the finite
points as
\[
 K=\{x_b\mapsto(mx+a)_b:m\in M,\ a\in\F_{37}\}.
\]
In fact an upper triangular matrix with diagonal $t,t^{-1}$ fixes $r$
exactly when $t$ is a square, and then its multiplier is $t^2\in M$.
In particular $|K|=333$ and $|A|=76\cdot333=25308$.

Take the four triples
\[
\begin{array}{ll}
 R_1=\{1_0,10_0,26_0\}, & R_2=\{2_1,15_1,20_1\},\\
 R_3=\{34_1,35_0,6_1\}, & R_4=\{2_0,3_1,25_0\}.
\end{array}
\]
Define the quadruple block set
$\cQ=\{\gamma(\{r\}\cup R_i):\gamma\in A,\ 1\le i\le3\}$,
with duplicate descriptions identified. Every block is
transversal with respect to $\cG=\{G_x:x\in\PG(1,37)\}$.
We claim that the derived triples at $r$ are precisely
$\bigcup_{i=1}^4 KR_i$.

Indeed, for each point of an initial block take one map sending
it to $r$. Any two choices differ on the left by an element
of $K$. For $r$ take the identity, and for $x_b$ use
\[
 D(x,b)=
 \begin{pmatrix}0&-2^{-b}\\2^b&-2^bx\end{pmatrix}.
\]
This matrix has determinant one and sends $2^b(x,1)^{\mathsf T}$
to $(-1,0)^{\mathsf T}$. In each of $R_1,R_2$ multiplication
by $10$ cycles the points, so it suffices to use $D(1,0)$ and
$D(2,1)$, respectively. After deletion of $r$, the two images
are carried back to $R_1,R_2$ by $z\mapsto7z+10$ and
$z\mapsto z+20$, respectively. For $R_3$ use its three points
in the displayed order. Translating the derived images by
$34,2,3$ gives $R_3,R_4,R_4$, proving the claim.

The initial holey parallel class is
$\mathcal P=\bigcup_{i=1}^4 MR_i$, with distinct images taken
once. The first two triples have stabilizer $C$ in $M$,
and the last two have trivial stabilizer. Its $3+3+9+9=24$
triples cover all points outside $G_\infty\cup G_0$ once.
For example, for either subscript the nonzero coordinates
run through the four cosets of $M$ once each.

For pairs with common subscript $b$ use the difference up to
sign, and for $\{x_0,y_1\}$ use $y-x$. On the four triples,
take one pair from each orbit of its stabilizer in $M$.
For $b=0$ the two differences may be taken as $9,23$,
and for $b=1$ as $13,-28$. In each case they represent the
two cosets of $\pm M$. For mixed pairs the differences
$-1,8,1,15$ represent the four cosets of $M$. Consequently
the $37$ translates of $\mathcal P$ cover each transversal
pair of the finite groups once. They are precisely the
derived triples, with one class missing each $G_a$,
$a\in\F_{37}$.
By point transitivity of $A$, each derived design admits the
corresponding Kirkman frame resolution. For each $p\in X$, derivation at $p$ thus yields a
$\KF(2^{37})$ on $X\setminus G(p)$, where $G(p)$ is its group.
If $T\in\Tr_3(\cG)$ and $p\in T$, the number of quadruples of
$\cQ$ containing $T$ equals the number of derived blocks at $p$
containing $T\setminus\{p\}$, namely one. Hence $(X,\cG,\cQ)$
is an $H(38,2,4,3)$, and all its derived designs are frames.
\end{proof}

\section{Overlarge set on ten groups}\label{sec:strength-three} 
\subsection{A \texorpdfstring{$1$}{1}-fan design on fifteen points}\label{sec:30}
\begin{proposition}\label{prop:30}
There exists a $1$-fan S$(3,(3,5),15)$.
\end{proposition}
\begin{proof}
Take the Witt design $S(4,7,23)$~\cite{Witt}. Fix a block $H$
and a point $x\notin H$. Derive at $x$ and delete the seven
points of $H$ from the resulting blocks. Since $H$ is a block
and $x\notin H$, every block through $x$ meets $H$ in at most
three points.

The replication numbers for sets of sizes $1,2,3$ are $77,21,5$,
respectively. Of the $77$ blocks through $x$, exactly $\binom73=35$ meet $H$
in three points, one for each triple of $H$. These account for
all $5\binom72$ incidences with pairs of $H$. Each remaining
block meets $H$ in at most one point, and hence in exactly one
since $7\cdot21-3\cdot35=42$. Write $(V,\cQ)$ for the Witt design and $Y=V\setminus(H\cup\{x\})$.
Put $\cB_1=\{Q\cap Y:x\in Q\in\cQ,\ |Q\cap H|=3\}$ and
$\mathcal T=\{Q\cap Y:x\in Q\in\cQ,\ |Q\cap H|=1\}$.
Then $|Y|=15$, $|\cB_1|=35$ and $|\mathcal T|=42$.
The two block families together cover every triple exactly once: any triple on the remaining
points, together with $x$, is contained in exactly one block
of the Witt design.

For any two remaining points $y,z$, the five blocks through
$x,y,z$ partition $H$ by their intersections with it.
As $7=3+1+1+1+1$, exactly one gives a triple containing $y,z$.
Thus $(Y,\cB_1)$ is an $S(2,3,15)$, $(Y,\cB_1\cup\mathcal T)$
is an $S(3,\{3,5\},15)$, and $\cB_1\cap\mathcal T=\varnothing$.
These are the defining properties of the required $1$-fan design.
\end{proof}

\subsection{Extending frames on five groups}\label{sec:local-five}
For $v=17$ the subline design of Lemma~\ref{lem:sublines}
with $q=4$, $m=2$ is the classical inversive plane of order four.
Every derived design is an affine plane of order four. Thus the
only remaining ingredient of Lemma~\ref{prop:34} is the following
pair of families on the same point set.
\begin{lemma}\label{lem:34:local}
On $X=\Z_5\times\Z_2^2\times\Z_3$ take the fine groups
$E_{i,e}=\{(i,e)\}\times\Z_2\times\Z_3$ and coarse groups
$E_i=E_{i,0}\cup E_{i,1}$. There is an $\OLKF(12^5)$ on the coarse groups with block
sets $\cF_p$, $p=(c,d,b,u)\in X$, omitting $E_c$.
Each $\cF_p$ extends to the block set $\widehat{\cF}_p$ of
a $\KF(6^9)$ on $X\setminus E_{c,d}$ with the other fine groups.
The extensions satisfy conditions (1) and (2) of
Lemma~\ref{prop:34}, under the label identification
$(b,u)\mapsto3b+u\in I_6$. In particular, the extended frames
form an $\OLKF(6^{10})$.
\end{lemma}
\begin{proof}
\label{app:extend}
\noindent\emph{Binary triples.}
Consider points \((i,e,b)\in\Z_5\times\Z_2^2\). Let
\(\F_4=\F_2[\alpha]\) with \(\alpha^2+\alpha+1=0\), and identify
\((e,b)\) with \(\alpha e+b\). In all tables for this construction,
the digits \(0,1,2,3\) denote \(0,1,\alpha,\alpha^2\), respectively,
when used as elements of \(\F_4\).

For \(h\in\{1,2,3,4\}\), let \(i<k<l\) be the other three
nonzero indices. Each row of Table~\ref{tab:34:binary} defines a class
on these three groups by taking the labels
\((z,\lambda z+r,\mu z+s)\) at \((i,k,l)\) as \(z\) ranges over
\(\F_4\). The two nonzero slopes ensure that the class partitions its
three groups. Write \(\mathcal C\) for the union of the eight classes.
For each pair of groups \(i<k\), the four classes meeting both groups
give the four maps \(z\mapsto az+b\), \(b\in\F_4\), from the
labels at \(i\) to those at \(k\). Indeed, by Table~\ref{tab:34:binary},
the slopes for \(12,13,14,23,24,34\) are respectively
\(\alpha,\alpha,1,1,\alpha^2,\alpha^2\), and in each case the
intercepts are distinct. Thus
\(\mathcal C\) is the block set of a \(\KF(4^4)\).

Consider the permutations
\[
  \gamma_{c,d,a}(i,e,b)=\bigl((-1)^a i+c,e+d,b+a\bigr).
\]
They act as a group of order 20. To normalize a transversal triple
under this group, first translate its first coordinates to
\(\{0,1,2\}\) or \(\{0,1,3\}\), according as the two omitted
indices differ by \(\pm1\) or \(\pm2\). The stabilizer of this
support on the index set has order two. Its reflection fixes index
\(1\) in the first case and index \(3\) in the second. If the binary
coordinate \(b\) at the fixed index is 1, apply the reflection
together with \(b\mapsto b+1\). Now use \(d\) to make \(e=0\) there.
The normalization is unique. The two remaining labels, in index
order, determine the orbit within this normalized support. The
last two columns of Table~\ref{tab:34:binary} list these labels as
\(z\) runs through \(0,1,2,3\). Each support obtains the 16 ordered
pairs in \(\F_4^2\) exactly once. Hence the 20 images of
\(\mathcal C\) partition all transversal triples on the five groups.

Adjoin the two points \((0,1,0),(0,1,1)\) and the sixteen triples
\[
 \{(i,0,b),(i,1,b'),(0,1,b+b')\},\qquad
     i\in\{1,2,3,4\},\quad b,b'\in\Z_2.
\]
Write \(\widehat{\mathcal C}\) for the resulting 48 triples, now on
nine groups indexed by \((i,e)\). A pair with distinct nonzero first
coordinates is covered by \(\mathcal C\). The displayed triples cover
the pairs between \((i,0)\) and \((i,1)\), and the pairs meeting the
group indexed by \((0,1)\). In each case the completion is unique.

\smallskip\noindent\emph{Resolutions on groups of sizes six and twelve.}
For each \(T\in\widehat{\mathcal C}\) specify a sum \(\tau(T)\in\Z_3\)
by Table~\ref{tab:34:ternary}. Encode $(i,e,b)$ for $i\ne0$ by $p=4(i-1)+2e+b$,
and $(0,1,b)$ by $p=16+b$. Order the points of $T$ by these codes.
The full point with last coordinate $u$ has code $3p+u$,
group number $\lfloor p/2\rfloor$, and label $3(p\bmod2)+u$
within its group. Replace each point by three points
whose last coordinates belong to $\Z_3$, and use the sum-$\tau(T)$
design of Lemma~\ref{lem:ternary}. Lemma~\ref{lem:replacement}
gives a $\GDD(2,3,54)$ of type $6^9$.

For each $T\in\widehat{\mathcal C}$ and $t\in\Z_3$, the table
assigns a pair $(h,u)$. Put the triple with last coordinates
\begin{equation}\label{eq:34:coordinates}
  (u,u+t,\tau(T)-2u-t)
\end{equation}
in the base class with hole $h$. For $h=0,\ldots,8$, let
$\mathcal I_h$ be the set of pairs $(T,t)$ for which the entry
in column $t$ of row $T$ has first digit $h$.
The table gives $|\mathcal I_h|=16$ for every $h$.
If $\mathcal P_h$ is the set of the sixteen resulting triples,
the point check using~\eqref{eq:34:coordinates} gives
\[
  \biguplus_{B\in\mathcal P_h}B
       =\{0,\ldots,53\}\setminus\{6h,\ldots,6h+5\}.
\]
Thus the six labels occur once each in every group other than $h$.
For $r\in\Z_3$, add $r$ to all three last
coordinates in every block of this base class. The three resulting
classes still partition the same point set, so each hole has three
holey parallel classes.

For fixed $T$ and $t$, these three simultaneous translates are
exactly the three blocks of the local parallel class with parameter
$t$ in the sum-$\tau(T)$ design on $T$. As $t$ ranges over $\Z_3$,
all nine local blocks above $T$ are used exactly once. Hence the
$9\cdot3=27$ global classes partition all
$48\cdot9=432$ blocks and form a $\KF(6^9)$.

Above $\mathcal C$, the same local designs lift the eight
classes of the $\KF(4^4)$ to the classes of a $\KF(12^4)$,
by Lemma~\ref{lem:ternary}. The blocks above $\mathcal C$ are thus common to the two frames.
Their resolutions need not agree on these blocks.

\smallskip\noindent\emph{Partition of the transversal triples.}
Define \(f:\Z_5\to\Z_3\) by
\((f(0),\ldots,f(4))=(2,0,0,1,1)\). For
$T\in\widehat{\mathcal C}$ put
\[
 \Delta(T)=\sum_{(i,e,b)\in T}f(i)\in\Z_3.
\]
For each index point $p=(c,d,a,j)\in\Z_5\times\Z_2^2\times\Z_3$ apply \(u\mapsto u+jf(i)\) and then \(\gamma_{c,d,a}\) to the two
frames just constructed. The coarse frame omits $E_c$ and the
extended frame omits $E_{c,d}$, since the initial omitted groups
are $E_0$ and $E_{0,0}$, respectively. Their common blocks
are the images of those above $\mathcal C$. The sum of \(f\) on any triple of
\(\mathcal C\) is 1 or 2. On an added triple it is \(2+2f(i)\),
again nonzero. Thus the three choices of \(j\) produce all three
possible last-coordinate sums over each fixed original triple.
The orbit check establishes the coarse partition. For the added blocks, fix $c,d,i$ with $i\ne c$.
For each $a\in\Z_2$, the unique source fibre is indexed by
$(-1)^a(i-c)\ne0$. As $(b,b')\in\Z_2^2$ runs over the
two target binary labels at $i$, the additional binary supports
after applying $\gamma_{c,d,a}$ are
\[
 \{(c,1-d,b+b'+a),(i,0,b),(i,1,b')\}.
\]
These eight supports are distinct and exhaust the $2^3$ binary
supports on the three groups. For each fixed support, the three
choices of $j$ give the three distinct last-coordinate sums because
$\Delta(T)\ne0$. Each sum contributes nine blocks, and the three
sums partition all $3^3=27$ ternary assignments. Consequently
\[
  2\cdot4\cdot3\cdot9=216=6^3
\]
additional triples are covered exactly once on
$E_{c,1-d},E_{i,0},E_{i,1}$.

Thus the two extension conditions of Section~\ref{sec:split}
hold: the blocks on three distinct coarse groups are unchanged,
while those on two coarse groups have the unique development
just proved. More explicitly, a transversal triple on the ten
fine groups either meets three distinct coarse groups, in which
case it belongs to the unique coarse frame containing it, or
meets exactly two. In the latter case its repeated coarse group
contributes one point from each fine group and its singleton
in $E_{c,1-d}$ determines the index set $E_{c,d}$ for the
extension. The eight binary supports and three ternary sums
above give its unique occurrence. Therefore the extended frames
form an $\OLKF(6^{10})$.
\end{proof}

\section{Kirkman frames with one large group}\label{sec:outer}
The partition requirement in Lemma~\ref{lem:fill} couples the
frames for different omitted groups. For three parts we give one initial Kirkman frame and
use differences to check its development. For four and seven parts we use a one-factorization and
the Fano plane, respectively.
The following are the ingredients for Lemma~\ref{lem:fill}.
All parts have $t$ groups. For a point $p$, the frame omits
the six-point group containing $p$ and treats the rest of its
part as one group of size $6(t-1)$.
\begin{center}\small
\begin{tabular}{@{}clll@{}}\toprule
Parts & $t$ & Frame type & Construction\\\midrule
3 & $5,6,9,11,12,13$ & $[6(t-1)]^1 6^{2t}$ & Cyclic differences\\
4 & $6$ & $30^1 6^{18}$ & One-factorization and $\mathrm{TD}(2,3,36)$\\
7 & $5$ & $24^1 6^{30}$ & Lines and caps of $\PG(2,2)$\\
\bottomrule\end{tabular}
\end{center}
\subsection{Three parts}\label{sec:threepart-new}
\begin{lemma}\label{lem:threeparts}
Let $t\geq2$, $n=6t$, and take three disjoint copies $A,B,C$ of
$\Z_n$, partitioned into six-point groups by residues modulo $t$.
Write $A(g),B(g),C(g)$ for the groups of residue $g$.
For $u,v\in\Z_n$, let $d_n(u,v)$ be their least cyclic distance.
Put $D=\{1,\ldots,3t-1\}\setminus\{t,2t\}$, and let
$D=I\mathbin{\dot\cup}J$. For $S\subseteq D$ put
$E(S)=\{\{u,v\}\in\binom{\Z_n}{2}:d_n(u,v)\in S\}$.
Let $\mathcal E$ be the block set of a
$\KF((6(t-1))^1 6^{2t})$ on
\[
 V=(A\setminus A(0))\cup B\cup C,
 \qquad
 \mathcal H=\{A\setminus A(0)\}
   \cup\{B(g),C(g):g\in\Z_t\}.
\]
Assume that every block of $\mathcal E$ has one of the five forms
in the following table, and that for each form its code runs through
the indicated range exactly once:
\[
\begin{array}{c|c|c}
 \text{block}&\text{code}&\text{range}\\ \hline
 A_xB_yC_z&(x+y+z,y)&3\Z_n\times\Z_n\\
 A_xB_yB_z&\{y,z\}&E(I)\\
 A_xC_yC_z&\{x+y,x+z\}&E(I)\\
 B_xB_yC_z&\{x,y\}&E(J)\\
 B_xC_yC_z&(x,d_n(y,z))&\Z_n\times J
\end{array}
\]
Here subscripts are coordinates in $\Z_n$ and $A_xB_yC_z$
denotes the unordered triple $\{A_x,B_y,C_z\}$, with the
same convention for the other rows. The code maps in the table
are bijections between the blocks of the respective forms and
the indicated ranges.
For $s\in\{0,1,2\}$ and $h\in\Z_n$, let
\[
 \begin{aligned}
 \tau_{s,h}(A_x)&=(s,x+h),\\
 \tau_{s,h}(B_y)&=(s+1,y),\\
 \tau_{s,h}(C_z)&=(s+2,z+s-h),
 \end{aligned}
\]
where part indices are taken modulo three. Then the block sets
$\tau_{s,h}(\mathcal E)$ partition all transversal triples
on $\Z_3\times\Z_n$ meeting at least two parts.
\end{lemma}

\begin{proof}
The map $\tau_{s,h}$ preserves the six-point group partition
on the three copies. The omitted group of its image is the
residue-$[h]_t$ group in part $s$, while the retained points of
that part form the large group. Hence its images are frames of
the type required by Lemma~\ref{lem:fill}, indexed by $(s,h)$.

Let $T$ be a transversal triple meeting at least two parts.
We show that the pair consisting of its initial block
$B\in\mathcal E$ and its development parameters $(s,h)$
is uniquely determined.

\emph{Three distinct parts.}
Write the coordinate in part $i$ as $a_i$. A block
$A_xB_yC_z$ develops to a triple with coordinate sum
$x+y+z+s$, since the shifts sum to $s$.
The first code implies $x+y+z\equiv0\pmod3$. Thus
$s=[a_0+a_1+a_2]_3$ is uniquely determined.
Writing $(a,b,c)=(a_s,a_{s+1},a_{s+2})$, the code of the
initial block must be $(a+b+c-s,b)$. This is an element of
$3\Z_n\times\Z_n$, so it determines a unique $(x,y,z)$.
Then $h=a-x$, and
$b=y$, $c=z+s-h$ follow from the code.

\emph{Two distinct parts.}
Write $d$ for the least cyclic distance of the two points in
the repeated part. Transversality implies $d\in D$.
If $d\in I$, the omitted part $s$ must be the singleton part,
since only rows 2 and 3 have repeated-pair distance in $I$.
If $d\in J$, it must be the third (unoccupied) part, by
rows 4 and 5. In each case the positions of the occupied parts
determine which of the two rows applies. We treat the four
possibilities separately.

If $T=\{(s,a),(s+1,b),(s+1,c)\}$, its initial block has the
form $A_xB_yB_z$. Its code is $\{b,c\}\in E(I)$, which
determines the block uniquely; then $h=a-x$.

If $T=\{(s,a),(s+2,b),(s+2,c)\}$, its initial block has the
form $A_xC_yC_z$. We have
\[
 a=x+h,\qquad
 \{b,c\}=\{y+s-h,z+s-h\}.
\]
Consequently the code $\{x+y,x+z\}$ is
$\{a+b-s,a+c-s\}\in E(I)$, which determines the block
uniquely. Again $h=a-x$, and the pair in the last part is
then recovered.

If $T=\{(s+1,a),(s+1,b),(s+2,c)\}$, its initial block
has the form $B_xB_yC_z$. The code is $\{a,b\}\in E(J)$,
which determines the block uniquely. The remaining equation
$c=z+s-h$ gives $h=z+s-c$.

Finally, if $T=\{(s+1,a),(s+2,b),(s+2,c)\}$, the initial
block has the form $B_xC_yC_z$. Its code is
$(a,d_n(b,c))\in\Z_n\times J$, which uniquely determines
$x$ and the unordered pair $\{y,z\}$.
There is exactly one translation $w\in\Z_n$ satisfying
\[
 \{y+w,z+w\}=\{b,c\},
\]
since the unordered pairs have the same least cyclic distance,
and a nonidentity translation stabilizing a two-element set
would have to interchange its elements, giving distance $n/2$.
Here the distance belongs to $D$, so this is impossible.
Thus $w=s-h$ determines $h=s-w$ uniquely.

In all five cases the specified code lies in its prescribed
range, so the initial block exists as well as being unique.
The equations recover a unique $(s,h)$ producing $T$.
The three-part block sets therefore give the required
partition, with $n$ frames indexed by the points in each
part.
\end{proof}

\begin{proposition}\label{thm:threepart}
For $t\in\{5,6,9,11,12,13\}$ the frames required in
Lemma~\ref{lem:fill} exist on three parts of $t$ groups each.
\end{proposition}
\begin{proof}
Use the common development and verification method in
Section~\ref{sec:threepart-method}, with the initial data specified
separately in Sections~\ref{sec:threepart-15}--\ref{sec:threepart-39}.
Each construction supplies a $\KF((6(t-1))^1 6^{2t})$ with the
five code bijections of Lemma~\ref{lem:threeparts}. The latter
lemma gives the required frames.
\end{proof}

\subsubsection{Common development and verification}\label{sec:threepart-method}
Use the three copies $A,B,C$ of $\Z_n$, $n=6t$, and omit $A(0)$,
as in Lemma~\ref{lem:threeparts}. For the initial classes with
six-point holes, use the development
\[
  \rho_d(A_x)=A_x,\qquad \rho_d(B_x)=B_{x+d},\qquad
  \rho_d(C_x)=C_{x-d}.
\]
Write $m_t$ for the number of initial classes and put
$r_t=t/\gcd(t,d)$ and $R_t=n/\gcd(n,d)$.
For a column of partners, decode an integer $v$ as $B_v$ if
$0\le v<n$ and as $C_{v-n}$ if $n\le v<2n$. Split the entries
into two-digit integers for $t=5,6$ and three-digit integers
otherwise, retaining leading zeros. In row $a$, adjoin $A_a$
to the two decoded points. The two additional triples are given
by starred entries or separately specified parameters.
For each column, the multiset of points obtained in this way is
exactly $V\setminus H$, each with multiplicity one, where $H$
is its indicated six-point hole and $V$ is as in
Lemma~\ref{lem:threeparts}. Hence each initial class contains
$n-4$ disjoint triples.
The classes with the large hole $A\setminus A(0)$ are the
$3(t-1)$ partitions of $B\cup C$ specified for each case.

For use below, define
\[
\begin{aligned}
 U_{p,\alpha}(x)&=\{B_{x-p},B_{x+p},C_{\alpha-x}\},\\
 V_{p,\beta}(x)&=\{C_{x-p},C_{x+p},B_{\beta-x}\}.
\end{aligned}
\]
If $p\not\equiv0\pmod3$ and $\alpha\equiv\beta\pmod3$, then
for $r\in\Z_3$ the class
\[
 W(p,\alpha,\beta,r)=
 \{U_{p,\alpha}(x):x\equiv r\pmod3\}
 \cup\{V_{p,\beta}(x):x\equiv\alpha-r\pmod3\}
\]
partitions $B\cup C$. Indeed, the first set covers residue
classes $r\pm p$ in $B$ and $\alpha-r$ in $C$; the second
covers the complementary residue classes. All coordinates are
in $\Z_n$.

\emph{Verification of the resolutions.}
\label{app:threecheck}
The action of $\rho_d$ has group-hole orbits of length $r_t$.
For each listed initial class $C$, direct comparison of its set of
blocks with its nontrivial translates gives
\[
 \operatorname{Stab}_{\langle\rho_d\rangle}(C)=\{1\},
 \qquad |\operatorname{Orb}_{\langle\rho_d\rangle}(C)|=R_t.
\]
For each of the $2t/r_t$ group-hole orbits, the lists
below contain exactly $m_t r_t/(2t)$ initial classes: one for
$t=5,6,9,12$ and three for $t=11,13$.
In particular, each group is a hole in exactly
\[
 \frac{m_t r_t}{2t}\cdot\frac{R_t}{r_t}
   =\frac{m_tR_t}{2t}=3
\]
developed classes. Here $m_tR_t=6t$ in every case. The above partitions of $B\cup C$ give $3(t-1)$ further
class occurrences with the large hole. The total number of
proposed class occurrences is
\[
  6t+3(t-1)=9t-3=\frac{18t-6}{2},
\]
as required for this frame type.

Put $D=\{1,\ldots,3t-1\}\setminus\{t,2t\}$ and write $\mathcal E$ for the combined list of blocks, counting
occurrences in all proposed classes. Its length is
$6t(n-4)+3(t-1)(2n/3)=n^2/3+2n|D|$.
For each occurrence, check that the three points belong to
distinct groups of $\mathcal H$. Record each of its three unordered
pairs by the part and coordinate of both endpoints.
For each of the six constructions, the numbers of distinct
transversal pairs of the five types obtained from the data are
\[
\begin{array}{c|ccccc}
\text{type}&AB&AC&BC&BB&CC\\\hline
\text{number}&n(n-6)&n(n-6)&n^2&\frac{n(n-6)}2&\frac{n(n-6)}2.
\end{array}
\]
Their sum is
\[
  4n^2-18n
   =3\left(\frac{n^2}{3}+2n|D|\right)
   =3|\mathcal E|,
  \qquad |D|=3(t-1).
\]
These are also the total numbers of available pairs of the five types.
Since each block occurrence accounts for three pairs and their
distinct count equals their total count, no pair occurs twice.
In particular no block or class is repeated. Every transversal
pair occurs exactly once, so the proposed classes resolve
the GDD whose block set is the underlying set of $\mathcal E$ into a
$\KF((6(t-1))^1 6^{2t})$.

For the development between parts put $I=D\setminus J$, where
$J$ is specified in the individual constructions.
Enter each block occurrence in its unique row of
Lemma~\ref{lem:threeparts}, and let $K_i$ be the multiset of codes
in row $i$, $1\le i\le5$. The checks for every construction
below give the following equalities of multisets (with each
element of the right-hand side occurring once):
\[
 (K_1,K_2,K_3,K_4,K_5)=
 (3\Z_n\times\Z_n,E(I),E(I),E(J),\Z_n\times J).
\]
In particular the five code counts in the individual cases
are in this row order; their ranges have sizes
$n^2/3,n|I|,n|I|,n|J|,n|J|$. This establishes the five
bijections required by Lemma~\ref{lem:threeparts}.

\subsubsection{Construction on fifteen groups (\texorpdfstring{$t=5$}{t = 5})}\label{sec:threepart-15}
Put $n=30$ and $d=10$. The 10 initial classes with six-point
holes are given in Table~\ref{tab:15:classes} in Appendix~
ef{app:t5data}. Their holes are $B(g),C(g)\ (g\in\Z_5)$.
Here $r_t=1$ and $R_t=3$; develop each initial class by
all 3 powers of $\rho_{10}$, giving $10\cdot3=30$ classes.

For the large hole take the twelve classes
\[
 W(p,0,3,r),\qquad p\in\{2,4,8,14\},\quad r\in\Z_3.
\]
The pair and code checks of Section~\ref{sec:threepart-method}
use $J=\{2,4,8,12,14\}$. The resulting list has $1020$ blocks and
the distinct code counts are $(300,210,210,150,150)$.

\subsubsection{Construction on eighteen groups (\texorpdfstring{$t=6$}{t = 6})}\label{sec:threepart-18}
Put $n=36$ and $d=4$. The 4 initial classes with six-point
holes are given in Table~\ref{tab:even18} in Appendix~
ef{app:t6data}. Their holes are $B(0),B(1),C(0),C(1)$.
Here $r_t=3$ and $R_t=9$; develop each initial class by
all 9 powers of $\rho_{4}$, giving $4\cdot9=36$ classes.

For the large hole use the five rows for $t=6$ of
Table~\ref{tab:evencenter}. For each listed $(p,\alpha,\beta)$
take $W(p,\alpha,\beta,r)$, $r\in\Z_3$, giving fifteen classes.
The pair and code checks of Section~\ref{sec:threepart-method}
use $J=\{2,4,8,10,14,16\}$. The resulting list has $1512$ blocks and
the distinct code counts are $(432,324,324,216,216)$.

\subsubsection{Construction on twenty-seven groups (\texorpdfstring{$t=9$}{t = 9})}\label{sec:threepart-27}
Put $n=54$ and $d=6$. The 6 initial classes with six-point
holes are given in Table~\ref{tab:27partners} and the two additional blocks per class in Appendix~\ref{app:t9data}. Their holes are $B(0),B(1),B(2),C(0),C(1),C(2)$.
Here $r_t=3$ and $R_t=9$; develop each initial class by
all 9 powers of $\rho_{6}$, giving $6\cdot9=54$ classes.

For the large-hole classes, define
\[
 U_p(x)=U_{p,\alpha_p}(x),\qquad
 V_p(x)=V_{p,\beta_p}(x),
\]
with coordinates modulo \(54\) and parameters given by
\[
\begin{array}{c|rrrrrrrrr}
p&1&2&3&4&5&6&7&8&12\\\hline
\alpha_p&39&20&18&38&24&22&46&19&20\\
\beta_p&42&11&27&29&42&4&10&52&38
\end{array}
\]
For \(p=1,\ldots,8\), let \(g_p=1\) if \(3\nmid p\), and
\(g_p=\gcd(54,p)\) otherwise. For \(r=0,1,2\), set
\[
 S_{p,r}=\{x\in\{0,\ldots,53\}:\lfloor x/g_p\rfloor\equiv r\pmod3\}.
\]
The twenty-four augmenting classes are
\[
 \{U_p(x):x\in S_{p,r}\}\ \cup\
 \{V_p(x):x\in\alpha_p-S_{p,r}\},
 \qquad 1\le p\le8,\quad 0\le r<3.
\]
Here \(3g_p\mid54\), \(3\nmid p/g_p\), and
\(\beta_p-\alpha_p\equiv0\pmod{3g_p}\). Consequently
\(S_{p,r},S_{p,r}-p,S_{p,r}+p\) partition \(\Z_{54}\), and
translation by \(\beta_p-\alpha_p\) preserves \(S_{p,r}\).
Writing $S=S_{p,r}$, the $B$-coordinates are
$S-p,S+p,\beta_p-\alpha_p+S=S$, while the $C$-coordinates
are $\alpha_p-S,\alpha_p-S-p,\alpha_p-S+p$.
Each of these two lists partitions $\Z_{54}$, so the class
partitions $B\cup C$. The parameter \(p=12\) is reserved for the two
additional blocks in each initial holey class.

The pair and code checks of Section~\ref{sec:threepart-method}
use $J=\{2,4,6,8,10,12,14,16,24\}$. The resulting list has $3564$ blocks and
the distinct code counts are $(972,810,810,486,486)$.

\subsubsection{Construction on thirty-three groups (\texorpdfstring{$t=11$}{t = 11})}\label{sec:threepart-33}
Put $n=66$ and $d=6$. The 6 initial classes with six-point
holes are given in Table~\ref{tab:t11:partners} and the two additional blocks per class in Appendix~\ref{app:t11data}. Their holes are $B(0),B(0),B(0),C(0),C(0),C(0)$.
Here $r_t=11$ and $R_t=11$; develop each initial class by
all 11 powers of $\rho_{6}$, giving $6\cdot11=66$ classes.

Write $U_p(x)=U_{p,0}(x)$ and $V_p(x)=V_{p,3}(x)$,
also used for the two additional blocks of each initial class.
For the large hole take $W(p,0,3,r)$ for
\[
 (p,r)\in \{2,4\}\times\Z_3\ \cup\ \{8\}\times\{0,1\}.
\]
The two further initial partitions $Q_1,Q_2$ are given by the
centers of their $U_p(x)$ and $V_p(x)$ blocks in
Table~\ref{tab:t11:centers}. Their point lists each cover
$B\cup C$ exactly once. Use all 11 shifts of each $Q_i$ under
$\rho_6$, giving $8+2\cdot11=30$ large-hole classes.

The pair and code checks of Section~\ref{sec:threepart-method}
use $J=\{4,6,8,12,16,18,20,24,28,30,32\}$. The resulting list has $5412$ blocks and
the distinct code counts are $(1452,1254,1254,726,726)$.

\subsubsection{Construction on thirty-six groups (\texorpdfstring{$t=12$}{t = 12})}\label{sec:threepart-36}
Put $n=72$ and $d=8$. The 8 initial classes with six-point
holes are given in Tables~\ref{tab:even36a} and~\ref{tab:even36b} in Appendix~
ef{app:t12data}. Their holes are $B(g),C(g)\ (g=0,1,2,3)$.
Here $r_t=3$ and $R_t=9$; develop each initial class by
all 9 powers of $\rho_{8}$, giving $8\cdot9=72$ classes.

For the large hole use the eleven rows for $t=12$ of
Table~\ref{tab:evencenter} in Appendix~\ref{app:t6data}.
For each listed $(p,\alpha,\beta)$ take $W(p,\alpha,\beta,r)$,
$r\in\Z_3$, giving thirty-three classes.
The pair and code checks of Section~\ref{sec:threepart-method}
use $J=\{2,4,6,8,10,14,16,20,22,26,28,32\}$. The resulting list has $6480$ blocks and
the distinct code counts are $(1728,1512,1512,864,864)$.

\subsubsection{Construction on thirty-nine groups (\texorpdfstring{$t=13$}{t = 13})}\label{sec:threepart-39}
Put $n=78$ and $d=6$. The 6 initial classes with six-point
holes are given in Table~\ref{tab:t13:partners} and the two additional blocks per class in Appendix~\ref{app:t13data}. Their holes are $B(0),B(0),B(0),C(0),C(0),C(0)$.
Here $r_t=13$ and $R_t=13$; develop each initial class by
all 13 powers of $\rho_{6}$, giving $6\cdot13=78$ classes.

Write $U_p(x)=U_{p,0}(x)$ and $V_p(x)=V_{p,3}(x)$,
also used for the two additional blocks of each initial class.
For the large hole take $W(p,0,3,r)$ for
\[
 (p,r)\in \{2,4,8\}\times\Z_3\ \cup\ \{10\}\times\{0\}.
\]
The two further initial partitions $Q_1,Q_2$ are given by the
centers of their $U_p(x)$ and $V_p(x)$ blocks in
Table~\ref{tab:t13:centers}. Their point lists each cover
$B\cup C$ exactly once. Use all 13 shifts of each $Q_i$ under
$\rho_6$, giving $10+2\cdot13=36$ large-hole classes.

The pair and code checks of Section~\ref{sec:threepart-method}
use $J=\{4,6,8,12,16,18,20,24,28,30,32,36,38\}$. The resulting list has $7644$ blocks and
the distinct code counts are $(2028,1794,1794,1014,1014)$.

\subsection{Four parts}\label{sec:24}
Let $Q=\Z_6^2$ have groups $G_i=\{(i,u):u\in\Z_6\}$.
A one-factorization of the complete multipartite graph on these
groups is a resolvable GDD of type $6^6$ with block size two.
We adjoin a point to each one-factor in each of three copies of $Q$.
The resulting triples must admit a joint frame resolution with
the blocks of a $\mathrm{TD}(2,3,36)$ on the three copies.

\begin{lemma}\label{lem:24:resolution}
Let $Q=\Z_6\times\Z_6$, let $G_i=\{i\}\times\Z_6$ for $i\in\Z_6$,
and take three disjoint copies $Q_h=\{x_h:x\in Q\}$, $h\in\Z_3$.
Write $G_i^{(h)}=\{x_h:x\in G_i\}$. Let $L=\{0,1,\ldots,29\}$
be disjoint from the three copies, and put
\[
 X=L\mathbin{\dot\cup}Q_0\mathbin{\dot\cup}Q_1\mathbin{\dot\cup}Q_2,
 \qquad
 \mathcal G=\{L\}\cup\{G_i^{(h)}:i\in\Z_6,\ h\in\Z_3\}.
\]
For $l=0,\ldots,4$, let $M_l$ be the directed matching on $\Z_6$
obtained as follows, with addition modulo six:
\[
 M_l=\begin{cases}
 \{(0,1),(2,3),(4,5)\}+(l,l),& l=0,1,\\
 \{(0,3),(2,4),(1,5)\}+(l-2,l-2),& l=2,3,4.
 \end{cases}
\]
For $0\le l<5$ and $0\le d<6$, define
\[
 F_{6l+d}=\bigl\{\{(i,u),(j,u+d)\}:
                 (i,j)\in M_l,\ u\in\Z_6\bigr\}.
\]
For a fixed $\ell\in Q$, put
\begin{align*}
 \mathcal E&=\bigl\{\{a,x_h,y_h\}:\ a\in L,\ h\in\Z_3,
                                     \ \{x,y\}\in F_a\bigr\},\\
 \mathcal T_\ell&=\bigl\{\{x_0,y_1,z_2\}:\ x,y,z\in Q,
                                         \ x+y+z=\ell\bigr\}.
\end{align*}
Then $(X,\mathcal G,\mathcal E\cup\mathcal T_\ell)$ is a Kirkman
frame of type $30^1 6^{18}$, with fifteen holey parallel classes
missing $L$ and three holey parallel classes missing each $G_i^{(h)}$.
\end{lemma}

\begin{proof}
Sections~\ref{sec:24-factor}--\ref{sec:24-development}
establish the pair property and construct a resolution for
$\ell=(c,0)$, $c=0,1,2$, and then transport it to arbitrary
$\ell\in Q$.
\end{proof}

\subsubsection{The one-factorization and block set}\label{sec:24-factor}\label{app:fourcheck}
The undirected edges of the five matchings $M_l$ partition
$\binom{\Z_6}{2}$. Since $u\mapsto u+d$ is a permutation of $\Z_6$,
each $F_{6l+d}$ partitions $Q$ into eighteen pairs. Conversely, given
a pair of points from distinct groups, its two first coordinates
uniquely determine $l$; orienting the pair as in $M_l$, its second
coordinates $u,v$ uniquely determine $d=v-u$ in $\Z_6$. Hence
\[
 \biguplus_{a\in L}F_a
   =\bigl\{\{(i,u),(j,v)\}:i\ne j,\ i,j,u,v\in\Z_6\bigr\}.
\]
Thus the thirty factors form a one-factorization of the complete
six-partite graph on $Q$. Translation by $(b,s)\in Q$ induces a
permutation $\phi_b$ on $L$ satisfying
$F_a+(b,s)=F_{\phi_b(a)}$, where $\phi_b=\phi_1^b$ and
\[
 \phi_1(6l+d)=\begin{cases}
 6(1-l)+d,&l=0,1,\\
 6(l+1)+d,&l=2,3,\\
 12+[-d]_6,&l=4.
 \end{cases}
\]
Here $[s]_6$ denotes the least nonnegative residue of $s$ modulo six.
Indeed, adding one to the first coordinate interchanges $M_0,M_1$
and cyclically permutes $M_2,M_3,M_4$, reversing the orientations
only in the transition from $M_4$ to $M_2$.

A pair consisting of a label $a$ and a point $x_h$ is covered by the
unique edge of $F_a$ through $x$. A pair in distinct groups of the
same copy determines its unique factor, while a pair in different
copies determines the third coordinate by the sum $\ell$.
Consequently $(X,\mathcal G,\mathcal E\cup\mathcal T_\ell)$ is a
GDD of type $30^1 6^{18}$ with block size three, and
$|\mathcal E|=30\cdot3\cdot18=1620$ and
$|\mathcal T_\ell|=36^2=1296$.

\subsubsection{The fifteen classes missing the large group}\label{sec:24-parameters}
First let $\ell_c=(c,0)$, $c\in\{0,1,2\}$, and define the
endomorphism $\theta$ of $Q$ by
\[
 \theta(i,u)=(4i+3u,3i+u),\qquad
 \begin{pmatrix}4&3\\3&1\end{pmatrix}^{\!2}
 +\begin{pmatrix}4&3\\3&1\end{pmatrix}+I_2=0\pmod 6.
\]
It follows that $\theta^2+\theta+I=0$ and $\theta^3=I$.
Moreover, $\theta t=t$ and $3t=0$ for every $t\in 2Q$.
For $d\in Q$, set
\[
 \mathcal P_c(d)=\bigl\{\{x_0,(\theta x+d)_1,
                  (\ell_c+\theta^2x-d)_2\}:x\in Q\bigr\}.
\]
The coordinate sum of each triple is $\ell_c$. Since $\theta$ and
$\theta^2$ are permutations, $\mathcal P_c(d)$ partitions
$Q_0\cup Q_1\cup Q_2$. Every block $\{x_0,y_1,z_2\}$ of
$\mathcal T_{\ell_c}$ belongs to precisely one such class, namely
the class with $d=y-\theta x$, so
$\mathcal T_{\ell_c}=\biguplus_{d\in Q}\mathcal P_c(d)$.

Let $\rho$ fix $L$ pointwise and send $x_h$ to $x_{h+1}$.
Under $\rho$ the ordered coordinates $(x,y,z)$ become $(z,x,y)$;
thus the parameter of the image is
\[
 x-\theta z=x-\theta(\ell_c+\theta^2x-d)
             =\theta(d-\ell_c)=:\psi_c(d).
\]
We have $\psi_c^3=I$, since $I+\theta+\theta^2=0$.
For $t\in2Q$, simultaneous translation by $t$ in all three copies
fixes the parameter, as $(y+t)-\theta(x+t)=y-\theta x$, and preserves
the sum $\ell_c$.

The fixed points of $\psi_0=\theta$ are precisely $2Q$:
modulo two the matrix of $\theta-I$ is nonsingular, and modulo
three $\theta=I$. For $c=1,2$, reduction modulo three gives
$\psi_c(d)\equiv d-(c,0)$, so there are no fixed points.
Consequently the parameter orbit lengths are $1^9 3^9$ for $c=0$
and $3^{12}$ for $c=1,2$.
Write $\operatorname{code}(i,u)=6[i]_6+[u]_6$, and let $O_c(r)$
denote the $\psi_c$-orbit of the element with code $r$.
Choose the parameter sets
\begin{align*}
 S_0&=2Q\cup O_0(3)\cup O_0(5),\\
 S_1&=\bigcup_{r\in\{1,2,7,12,14\}}O_1(r),\\
 S_2&=\bigcup_{r\in\{1,3,5,18,22\}}O_2(r).
\end{align*}
The selected and remaining long orbits have the following representatives;
the representatives of the remaining orbits are the least codes.
\[
 \begin{array}{c|l|l}
 c&\text{selected long orbits}&\text{remaining long orbits}\\ \hline
 0&3,5&1,6,7,8,13,15,17\\
 1&1,2,7,12,14&0,3,4,5,9,11,16\\
 2&1,3,5,18,22&0,2,4,6,8,10,20
 \end{array}
\]
For example, the codes in $O_0(3)$ and $O_0(5)$ are
$\{3,18,21\}$ and $\{5,20,23\}$, respectively.
In each case $|S_c|=15$ and $Q\setminus S_c$ consists of seven
orbits of length three. Retain $\mathcal P_c(d)$ for $d\in S_c$
as fifteen holey parallel classes with hole $L$. The remaining blocks are
\[
 \mathcal B_c=\mathcal E\cup
       \biguplus_{d\in Q\setminus S_c}\mathcal P_c(d).
\]
The specific choices of $S_c$ are certified by the initial classes below.

\subsubsection{Development group and initial classes}\label{sec:24-orbits}
For $t=(b,s)\in2Q$, define $\sigma_t$ on $X$ by
$\sigma_t(a)=\phi_b(a)$ for $a\in L$ and
$\sigma_t(x_h)=(x+t)_h$. The group
\[
 \Gamma=\{\rho^j\sigma_t:j\in\Z_3,\ t\in2Q\}
          \cong\Z_3^3
\]
has order $27$, since $\rho$ commutes with every $\sigma_t$.
It preserves $\mathcal E$ by the factor translation rule, and preserves
$\mathcal B_c$ because $Q\setminus S_c$ is $\psi_c$-invariant.
Its action on $\mathcal B_c$ is free. Indeed, if $\rho^j\sigma_t$
fixes a block of $\mathcal E$, its unique copy containing the two
outer points forces $j=0$. A nonzero translation in $2Q$ has order
three and cannot stabilize a two-element set. Hence $t=0$.
If $\rho^j\sigma_t$ fixes a remaining transversal block of parameter
$d$, then $\psi_c^j(d)=d$. Since $d$ lies in a long orbit, $j=0$,
and fixing a point of each copy then implies $t=0$.
It follows that $\mathcal B_c$ has exactly
$1620/27=60$ edge-block orbits and $21\cdot36/27=28$
transversal-block orbits.

\emph{The two initial holey parallel classes.}
For each $c$, we require two classes $C_{c,0},C_{c,1}\subseteq\mathcal B_c$
such that
\begin{align}
 \biguplus_{B\in C_{c,e}}B
   &=X\setminus G_e^{(0)},\qquad e=0,1,\label{eq:24:initpoints}\\
 \sum_{e=0}^1|C_{c,e}\cap O|&=1
 \qquad\text{for every $\Gamma$-orbit $O$ on $\mathcal B_c$}.
 \label{eq:24:initorbits}
\end{align}
Each class in \eqref{eq:24:initpoints} has $132/3=44$ blocks.
It contains thirty edge blocks, one for each label in $L$, and
fourteen transversal blocks. Hence the two classes together have
$60+28=88$ blocks, exactly the number of remaining orbits.

Tables~\ref{tab:24:mixed} and~\ref{tab:24:outer} give these classes
for the three values of $c$. Identify $a\in L$ with its label and
encode $(i,u)_h$ by $30+36h+6[i]_6+[u]_6$.
If the entry in row $a$ of Table~\ref{tab:24:mixed} decodes to $x_h$,
let $y$ be the unique partner of $x$ in $F_a$ and take
$\{a,x_h,y_h\}$. An entry $(r,s)$ of
Table~\ref{tab:24:outer} gives the block
$\{x_0,y_1,(\ell_c-x-y)_2\}$, where
$\operatorname{code}(x)=r$ and $\operatorname{code}(y)=s$.
For instance, for $(c,e)=(0,0)$ the first entries $127$ and $(6,23)$
give the blocks $\{0,127,133\}$ and $\{36,89,115\}$, respectively,
in the point encoding. Marking the thirty labels once and each coordinate code in $Q_1,Q_2$ once,
and in $Q_0$ all but $6e,\ldots,6e+5$, gives
\eqref{eq:24:initpoints} for all six columns.

To verify \eqref{eq:24:initorbits}, put
$p(i,u)=2(i\bmod2)+(u\bmod2)$. The code of an edge block
$\{a,v_h,w_h\}$ is the lexicographically smaller of
\[
 (\operatorname{code}(w-v),p(v)),\qquad
 (\operatorname{code}(v-w),p(w)).
\]
It uniquely determines the block orbit: matching the ordered
difference and initial parity determines the endpoints up to a
translation in $2Q$, the factor fixes the label, and $\rho$
accounts for the copy. The possible canonical difference codes
are $6,\ldots,21$: the first coordinate is $1,2$ or $3$,
with all six second coordinates allowed for $1,2$ and only
$0,1,2,3$ for $3$. Each admits four parities, except for the
self-inverse differences of codes $18,21$, for which exchanging the
endpoints leaves the difference unchanged and identifies parities
$0$ with $2$ and $1$ with $3$. Thus there are $14\cdot4+2\cdot2=60$
edge-block codes.

For a remaining transversal block, apply the unique power of $\rho$
that sends its parameter to the least code $r$ of its long orbit.
If the resulting first coordinate is $x$, use $(r,p(x))$ as its orbit
code. Equal codes imply that the first coordinates differ by $t\in2Q$;
since $\theta t=t=\theta^2t$, the other coordinates differ by the
same $t$. Conversely, the normalized parameter and parity are
invariant under simultaneous translation. Hence the seven remaining
parameter representatives yield $7\cdot4=28$ distinct codes.
The check values below are computed from the two data tables.
For each difference or parameter, the digit is the sum of \(2^i\)
over the distinct parities \(i\) in the column, written in
hexadecimal. Read the differences in increasing order and the seven
remaining parameter representatives in the order displayed in the
table above.
\[
\begin{array}{cc|l|l}
c&e&\text{edges}&\text{triples on three copies}\\ \hline
0&0&\mathtt{6a995a68a4592793}&\mathtt{c69129f}\\
0&1&\mathtt{9566a5975ba61860}&\mathtt{396ed60}\\
1&0&\mathtt{65aa5952e68b2552}&\mathtt{bbc6518}\\
1&1&\mathtt{9a55a6ad19741aa1}&\mathtt{4439ae7}\\
2&0&\mathtt{a9566a4653753621}&\mathtt{2768cdc}\\
2&1&\mathtt{56a995b9ac8a09d2}&\mathtt{d897323}
\end{array}
\]
The hexadecimal orbit checks show that,
for each $c$, the codes in the two columns exhaust the $60+28$
possible codes, with each appearing exactly once. In particular,
\eqref{eq:24:initorbits} holds.

\subsubsection{Resolution and transport to arbitrary sums}\label{sec:24-development}
Develop the two classes by taking
\[
 \mathcal R_c=\bigl\{\gamma(C_{c,e}):\gamma\in\Gamma,\ e=0,1\bigr\}.
\]
By \eqref{eq:24:initorbits} and freeness on the blocks, every block
of $\mathcal B_c$ occurs in precisely one developed class. In
particular the $2\cdot27=54$ developed classes are distinct.
The hole of $\rho^j\sigma_{(b,s)}(C_{c,e})$ is $G_{e+b}^{(j)}$.
Since $b,s\in\{0,2,4\}$, the hole orbit of $G_e^{(0)}$ is
\[
 \bigl\{G_{e+b}^{(j)}:b\in\{0,2,4\},\ j\in\Z_3\bigr\}.
\]
Each of its nine holes occurs three times, corresponding to the
three choices of $s$. The two hole orbits are disjoint and cover
all eighteen groups of size six. Consequently
$\mathcal R_c\cup\{\mathcal P_c(d):d\in S_c\}$ is a resolution of
$\mathcal E\cup\mathcal T_{\ell_c}$ into $54+15=69$ holey parallel
classes, containing $54\cdot44+15\cdot36=2916$ blocks.

\emph{An arbitrary value of $\ell$.}
Write $\ell=(e,j)$ with $0\le e,j<6$, take $c\in\{0,1,2\}$
congruent to $e$ modulo three, and put $b=(e-c)/3$.
Define a group-preserving bijection $\tau$ of $X$ by
\[
 \begin{aligned}
 \tau(a)&=\phi_b(a),&
 \tau(x_0)&=(x+(b,0))_0,\\
 \tau(x_1)&=(x+(b,0))_1,&
 \tau(x_2)&=(x+(b,j))_2.
 \end{aligned}
\]
The factor translation rule yields $\tau(\mathcal E)=\mathcal E$,
and the coordinate sum increases by $(3b,j)$, so
$\tau(\mathcal T_{\ell_c})=\mathcal T_\ell$.
Applying $\tau$ to the above resolution proves Lemma~\ref{lem:24:resolution}.

\begin{proposition}\label{prop:24}
On $X=I_4\times Q$, $Q=\Z_6^2$, with groups
$\{h\}\times G_i$ ($h\in I_4$, $i\in\Z_6$), the frames required
by Lemma~\ref{lem:fill} exist for the four parts $\{h\}\times Q$.
Their type is $30^1 6^{18}$.
\end{proposition}
\begin{proof}
Take four copies of $Q=\Z_6^2$, with six groups in each as in
Lemma~\ref{lem:24:resolution}. For each of the four copies $X$ and each
point $p=(e,j)\in X$, label the thirty retained points of $X\setminus G_e$
by sending $(i,u)$, $i\ne e$, to

\[
  6\bigl([i-e]_6-1\bigr)+[u-j]_6,
\]
where \([s]_6\) is the least nonnegative residue of \(s\).
For each part $X$, fix an order of the other three parts and use them for the copies of $Q$ in Lemma~\ref{lem:24:resolution} and take \(\ell=(e,j)\).

Writing $\lambda_p$ for this labelling, the local block set
is transported by $a\mapsto\lambda_p^{-1}(a)$ on $L$ and the
specified identifications on the other copies. By Lemma~\ref{lem:24:resolution}
the resulting design is a $\KF(30^1 6^{18})$ on the full set
with the group of $p$ omitted; it has fifteen classes with
the large hole and fifty-four classes with six-point holes.

For a triple with two points in one part, take the singleton part as
$X$. Its pair determines the factor. For a fixed singleton $(i,u)$, the map
$(e,j)\mapsto 6([i-e]_6-1)+[u-j]_6$ from
$(\Z_6\setminus\{i\})\times\Z_6$ to $L$ is bijective.
Thus the factor label recovers $(e,j)$ uniquely. For
a triple on three parts the fourth part gives $X$ and the sum gives
$(e,j)$. Thus all triples meeting at least two parts occur once.
\end{proof}
\subsection{Seven parts}\label{sec:35-fano}
\begin{proposition}\label{prop:35-fano}
Let $X=\Z_7\times\Z_{30}$, with parts
$X_y=\{y\}\times\Z_{30}$, $y\in\Z_7$, and groups
\[
 G_{y,g}=\{(y,u):u\equiv g\pmod5\},
 \qquad y\in\Z_7,\quad g\in\Z_5.
\]
Put $\mathcal G=\{G_{y,g}:y\in\Z_7,\ g\in\Z_5\}$.
For each $(x,h)\in X$, there exists a Kirkman frame on
$X\setminus G_{x,[h]_5}$ with group set
\[
 \{X_x\setminus G_{x,[h]_5}\}
 \cup\{G_{y,g}:y\in\Z_7\setminus\{x\},\ g\in\Z_5\},
\]
where $[h]_5$ is the least nonnegative residue of $h$ modulo five.
The block sets of these $210$ frames partition the transversal triples
of $(X,\mathcal G)$ meeting at least two parts. Thus the frames
required in Lemma~\ref{lem:fill} exist on seven parts of five
groups each.
\end{proposition}

\begin{proof}
Construct the standard frame in Sections~\ref{sec:35-standard}
and~\ref{sec:35-resolution}. Section~\ref{sec:35-development}
transports it to all $(x,h)$ and verifies the required partition.
\end{proof}

\subsubsection{The master design and standard block set}\label{sec:35-standard}\label{app:sevencheck}
Take the seven lines of the Fano plane on $\Z_7$ in the cyclic
orders $(a,a+1,a+3)$, $a\in\Z_7$, and their complements (four-point
caps). Every pair belongs to one line, and every noncollinear triple
belongs to one cap. Indeed, the caps contain no line, any two
distinct caps intersect in two points, and
$7\binom43=\binom73-7$.

We first construct the frame indexed by $(0,0)$. Put
$L=X_0\setminus G_{0,0}$ and
$V=X\setminus G_{0,0}$, so that $|L|=24$ and $|V|=204$.
The three lines through zero, cyclically ordered starting at zero,
are $(0,P_i,N_i)$ for $i=0,1,2$, where
\[
 (P_0,P_1,P_2)=(1,2,4),\qquad
 (N_0,N_1,N_2)=(3,6,5).
\]
Here $i$ is the position of zero in the original ordered line,
with positions numbered $0,1,2$.

On the parts $(X_0,X_{P_i},X_{N_i})$ use the construction of
Proposition~\ref{thm:threepart} with $t=5$, identifying its parts
$A,B,C$ with these three parts, respectively. In particular, the
ten columns of Table~\ref{tab:15:classes}, developed by $\rho_{10}$
of Section~\ref{sec:threepart-15}, give thirty holey parallel
classes with six-point holes on each line. Denote their block set
by $\mathcal L_i$, so $|\mathcal L_i|=30\cdot26=780$.

Write the twelve classes missing $L$ on line $i$ as
$\mathcal U^{(i)}_{p,r}$, where
$p\in\{2,4,8,14\}$ and $r\in\Z_3$. These are exactly the twelve partitions for $t=5$ in the
construction in Section~\ref{sec:threepart-15}.
Each class partitions $B\cup C$ into twenty triples. Since the
three pairs of outer parts are disjoint, the classes
\[
 \mathcal U_{p,r}=\bigcup_{i=0}^{2}\mathcal U^{(i)}_{p,r}
 \qquad(p\in\{2,4,8,14\},\ r\in\Z_3)
\]
partition $X\setminus X_0$ individually into sixty triples.
They supply the twelve classes missing $L$ in the required frame.

\emph{The cap blocks.}
The four caps through zero each have one remaining point in
every pair $\{P_i,N_i\}$. More precisely, let
\[
 \mathcal J=\bigl\{\{0\},\{1\},\{2\},\{0,1,2\}\bigr\},\qquad
 y_i(J)=\begin{cases}N_i,&i\in J,\\ P_i,&i\notin J.\end{cases}
\]
Then these caps are $\{0,y_0(J),y_1(J),y_2(J)\}$ for
$J\in\mathcal J$. Put $\epsilon(P_i)=1$, $\epsilon(N_i)=-1$
and $c_1=0$, $c_3=1$.
For each $J\in\mathcal J$, take
\[
 \mathcal T_J=
 \left\{
 \{(y_i(J),u_i):0\leq i<3\}:
 u_i\in\Z_{30},\
 \sum_{i=0}^{2}\epsilon(y_i(J))u_i=c_{|J|}
 \right\}.
\]
All coordinate equations are in $\Z_{30}$. Any two coordinates
uniquely determine the third, so $\mathcal T_J$ is a
$\mathrm{TD}(2,3,30)$ with $900$ blocks. For clarity, the
four equations on the outer parts are
\[
 \begin{array}{c|l}
 J & \text{equation}\\ \hline
 \{0\}&-u_3+u_2+u_4=0\\
 \{1\}&u_1-u_6+u_4=0\\
 \{2\}&u_1+u_2-u_5=0\\
 \{0,1,2\}&-u_3-u_6-u_5=1
 \end{array}
\]
where in this array $u_y$ denotes the coordinate in part $X_y$.

The remaining blocks to be resolved into classes with six-point
holes form the set
\[
 \mathcal D=
 \left(\bigcup_{i=0}^{2}\mathcal L_i\right)
 \cup\left(\bigcup_{J\in\mathcal J}\mathcal T_J\right).
\]
The three line block sets and the four cap block sets are
pairwise disjoint by their supports. Consequently
$|\mathcal D|=3\cdot780+4\cdot900=5940$, and the standard
frame has block set
\[
 \mathcal E_{0,0}=\mathcal D\cup
 \bigcup_{p\in\{2,4,8,14\},\ r\in\Z_3}\mathcal U_{p,r},
 \qquad |\mathcal E_{0,0}|=6660.
\]

\subsubsection{Initial classes and resolution}\label{sec:35-resolution}
Define two permutations $\rho,\sigma$ of $V$, both fixing $L$
pointwise, by
\begin{align*}
 \rho(y,u)&=(y,u+10\epsilon(y)) &&(y\ne0),\\
 \sigma(P_i,u)&=(P_{i+1},u),&
 \sigma(N_i,u)&=(N_{i+1},u),
\end{align*}
where the subscripts are taken modulo three. These commute and
generate the group
$\Gamma=\{\rho^j\sigma^k:j,k\in\Z_3\}\cong\Z_3^2$
of order nine. On a line, $\rho$ induces $\rho_{10}$ and $\sigma$
cycles the three lines. On a cap, $\rho$ increases the signed
coordinate sum by $3\cdot10=0$, while $\sigma$ permutes the
positions and preserves the signs. Hence $\Gamma$ preserves
$\mathcal D$.

Its action on $\mathcal D$ is free. If $\rho^j\sigma^k$
stabilizes a line block, the unique line containing its support
forces $k=0$. A nonzero power of $\rho$ cannot stabilize the one
or two points in an occupied outer part, since translation by
$10$ or $20$ has order three and no fixed point. For a block in a
cap with one negative index, the position of that index again
forces $k=0$, hence $j=0$.

For the cap with three negative indices, write a block as
$\{(N_i,u_i):i\in\Z_3\}$, with $-\sum_i u_i=1$.
If it is fixed by $\rho^j\sigma^k$, then
$u_{i+k}=u_i-10j$ for all $i\in\Z_3$.
For $k\ne0$, this implies
$\sum_i u_i\equiv 3u_0-30j\equiv0\pmod3$, a contradiction.
If $k=0$, fixing a point implies $j=0$.
Thus every orbit has length nine, and $\mathcal D/\Gamma$
consists of $5940/9=660$ orbits: $260$ from the lines,
$300$ from the caps with one negative index, and $100$ from
the cap with three negative indices.

\emph{Determination of ten initial classes.}
A holey parallel class missing a six-point group in $V$
must contain $(204-6)/3=66$ blocks.
The hole orbits under $\Gamma$ are
\[
 \{G_{P_i,g}:i\in\Z_3\},\qquad
 \{G_{N_i,g}:i\in\Z_3\}\qquad(g\in\Z_5).
\]
Choose one representative from each of these ten orbits, namely
\[
 \mathcal H=\{G_{1,g},G_{3,g}:g\in\Z_5\}.
\]
For each $H\in\mathcal H$ we determine an initial class
$C_H\subseteq\mathcal D$ such that
\begin{align}
 \biguplus_{T\in C_H}T
   &=V\setminus H &&(H\in\mathcal H),
     \label{eq:35:initial-points}\\
 \sum_{H\in\mathcal H}|C_H\cap O|
   &=1 &&(O\in\mathcal D/\Gamma).
     \label{eq:35:initial-orbits}
\end{align}
The first condition makes $C_H$ a holey parallel class; the
second requires exactly one representative from every block
orbit among all ten classes. The required number of blocks is
$10\cdot66=660$, which equals the number of orbits.

Equivalently, their determination is an exact-cover problem.
For each $H\in\mathcal H$ and $T\in\mathcal D$ disjoint from $H$,
introduce a binary variable $z_{H,T}$. The required equations are
\[
 \begin{aligned}
 \sum_{\substack{T\in\mathcal D:\
       T\cap H=\varnothing,\ v\in T}}z_{H,T}
    &=1 &&(H\in\mathcal H,\ v\in V\setminus H),\\
 \sum_{H\in\mathcal H}
       \sum_{\substack{T\in O:\ T\cap H=\varnothing}}z_{H,T}
    &=1 &&(O\in\mathcal D/\Gamma).
 \end{aligned}
\]
There are $5418$ eligible blocks for each of the ten holes,
so this system has $54180$ variables and $2640$ covering equations.
A solution gives $C_H=\{T\in\mathcal D:T\cap H=\varnothing,\ z_{H,T}=1\}$.
Tables~\ref{tab:35a} and~\ref{tab:35b} supply such a solution,
with each column specifying one $C_H$.

For the interpretation of the tables, encode $(y,u)$ by
$30y+u$, using least nonnegative residues. Sort the three
point codes of each block of $\mathcal D$, then list all
$5940$ resulting triples lexicographically as
$T_0,\ldots,T_{5939}$. A table entry $b$ denotes $T_b$,
not a point. For instance, for the hole $G_{1,0}$, the entries
$8$ and $2965$ denote respectively the blocks with point codes
$\{1,43,49\}$ and $\{42,137,209\}$.
The latter belongs to the cap $J=\{1\}$, since its coordinates
in parts $1,4,6$ satisfy $12+17-29=0$.

For the orbit check define
\[
 \kappa(T)=\min\{\operatorname{ind}(\rho^j\sigma^kT):
                  j,k\in\Z_3\},
 \qquad\operatorname{ind}(T_b)=b.
\]
For example, the nine image indices of $T_8$ are
$8,23,53,13,28,58,3,18,48$, so $\kappa(T_8)=3$.
Directly decoding the two tables gives, in each column,
$198$ distinct points with precisely the indicated hole and
$G_{0,0}$ avoided. The $660$ values of $\kappa$ from the ten
columns are pairwise distinct. Hence the tables satisfy
\eqref{eq:35:initial-points} and \eqref{eq:35:initial-orbits}.

\emph{Resolution of the standard frame.}
Develop each initial class by $\Gamma$, taking
\[
 \mathcal R=
 \{\rho^j\sigma^k(C_H):H\in\mathcal H,\ j,k\in\Z_3\}.
\]
By freeness on blocks and \eqref{eq:35:initial-orbits},
every block of $\mathcal D$ occurs in exactly one image class.
In particular, the $90$ image classes are distinct.
For $H=G_{P_0,g}$, the hole of
$\rho^j\sigma^k(C_H)$ is $G_{P_k,g}$, independently of $j$;
similarly, for $H=G_{N_0,g}$ the hole is $G_{N_k,g}$.
Hence every one of the thirty six-point groups is omitted
exactly three times. Together with the twelve classes
$\mathcal U_{p,r}$, we obtain a partition of $\mathcal E_{0,0}$
into $90+12=102$ holey parallel classes.

It remains to check the transversal pairs relative to the
group set $\{L\}\cup\{G_{y,g}:y\ne0,\ g\in\Z_5\}$.
Pairs within one outer part, between $L$ and an outer part,
or between two outer parts collinear with zero occur exactly
once in the corresponding three-part frame. For outer parts
$X_y,X_z$ with $0,y,z$ noncollinear, the unique cap through
$0,y,z$ supplies each pair between them exactly once, by
its signed coordinate equation. Thus the block set forms a
GDD of type $24^1 6^{30}$ with block size three, with
$24\cdot180+36\binom{30}{2}=3\cdot6660$ transversal pairs.
The above resolution makes it a Kirkman frame.

\subsubsection{Transport to all omitted groups and coverage}\label{sec:35-development}
For $(x,h)\in\Z_7\times\Z_{30}$, put
$r=[h]_3\in\{0,1,2\}$. Define the group-permuting bijection
$\tau_{x,h}$ of $X$ by
\[
 \begin{aligned}
 \tau_{x,h}(0,u)&=(x,u+h),\\
 \tau_{x,h}(P_i,u)&=(x+P_i,u+10r\delta_{i0}),\\
 \tau_{x,h}(N_i,u)&=(x+N_i,u+i-h-10r\delta_{i0}),
 \end{aligned}
\]
where $\delta_{i0}$ is the Kronecker delta, and first and second
coordinates are reduced modulo seven and thirty, respectively.
Put $\mathcal E_{x,h}=\tau_{x,h}(\mathcal E_{0,0})$.
Its omitted group is $G_{x,[h]_5}$ and its large group is
$X_x\setminus G_{x,[h]_5}$.

For the line-supported triples, the supplementary shifts
$\pm10r\delta_{i0}$ are powers of $\rho_{10}$ and preserve
the normalized three-part block set on line $i$: it preserves
the developed small-hole classes and permutes the large-hole
classes by $r'\mapsto r'+1$ in $\mathcal U^{(i)}_{p,r'}$.
Thus they do not change the image block set for any fixed $(x,h)$.
After removing these supplementary shifts, the coordinate shifts on the line
$(0,P_i,N_i)$ are $(h,0,i-h)$.
Since zero occupies position $i$ in the original ordered
line, the resulting maps as the omitted part and $h$ vary
are precisely those of Lemma~\ref{lem:threeparts} for $t=5$.
The five bijections of that lemma have been verified for
the construction in Proposition~\ref{thm:threepart}, with
the distance sets $J_{\rm d}=\{2,4,8,12,14\}$ and
$I_{\rm d}=\{1,\ldots,14\}\setminus(\{5,10\}\cup J_{\rm d})$.
Consequently, on each Fano line every transversal triple
meeting at least two of its parts has a unique normalized
block and a unique development parameter, including $h$.
In particular, the coordinate sum modulo three selects the
omitted position for a three-part triple, and the repeated-pair
distance selects the omitted position for a two-part triple.
The inverse formulas of Lemma~\ref{lem:threeparts} recover $h$
uniquely in either case. Once $h$ is known, the full inverse
$\tau_{x,h}^{-1}$ also recovers the unique source block before
the supplementary shifts. As two distinct Fano lines cannot contain the same pair
of indices, the line-supported triples are covered exactly
once by the transported frames.

\emph{Uniqueness of the development parameter for cap blocks.}
Let $T$ be a transversal triple meeting three noncollinear
parts. The unique cap containing its three part indices
determines the omitted part $X_x$ from the fourth index.
Subtract $x$ from the three part indices and write their
coordinates as $u_y$ in the resulting parts indexed by
$y\in\{y_i(J):0\leq i<3\}$, for a unique $J\in\mathcal J$.
Set $m=|J|$ and $S(T)=\sum_y\epsilon(y)u_y$.
For a block coming from $\mathcal T_J$ under $\tau_{x,h}$,
the change in its signed sum is
\[
 \sum_{i\notin J}10r\delta_{i0}
 +\sum_{i\in J}(h-i+10r\delta_{i0})
 =mh-\sum_{i\in J}i+10r.
\]
Hence $T$ belongs to $\tau_{x,h}(\mathcal T_J)$ if and
only if
\begin{equation}\label{eq:35:cap-parameter}
 \Phi_m(h)=S(T)-c_m+\sum_{i\in J}i,
 \qquad
 \Phi_m(h)=mh+10[h]_3\pmod{30}.
\end{equation}
Indeed, subtracting the prescribed shifts from its coordinates
recovers a block with signed sum $c_m$ exactly when this
equation holds.

To prove uniqueness and existence of $h$, let $q$ be the
right-hand side of \eqref{eq:35:cap-parameter}. Reduction
modulo three and ten yields
\[
 \begin{array}{c|cc}
 m& h\pmod3&h\pmod{10}\\ \hline
 1&2q&q\\
 3&q&7q
 \end{array}
\]
since $\Phi_1(h)\equiv2h\pmod3$,
$\Phi_3(h)\equiv h\pmod3$, and
$\Phi_m(h)\equiv mh\pmod{10}$.
The Chinese remainder theorem gives exactly one $h\in\Z_{30}$
for each $q\in\Z_{30}$. In particular, both $\Phi_1$ and
$\Phi_3$ are permutations of $\Z_{30}$.
For this unique $h$, the inverse map $\tau_{x,h}^{-1}$
gives the unique block in $\mathcal T_J$ producing $T$.

Thus all transversal triples meeting at least two parts,
whether line-supported or supported on three noncollinear
parts, occur exactly once:
\[
 \biguplus_{(x,h)\in X}\mathcal E_{x,h}
 =
 \Tr_3(\mathcal G)\setminus
 \bigcup_{y\in\Z_7}
 \Tr_3(\{G_{y,g}:g\in\Z_5\}).
\]
Every transported frame has the required holey parallel
classes, and the displayed partition is the condition of
Lemma~\ref{lem:fill}. This proves Proposition~\ref{prop:35-fano}.

\section{Direct constructions by development}\label{sec:direct}
\subsection{Generalized frames on groups of size two}
For $k\in\{7,13,19,31\}$ we first construct an $F(3,3,k\{2\})$
by developing a $\GDD(2,3,2(k-1))$ of type $2^{k-1}$.
The inflation in~\cite[Lemma~3.3]{XuJi2022} requires holey
parallel classes in a multiple of each constituent GDD.
Such a class would partition $2(k-2)$ points, which is
impossible for these four values of $k$. We instead use
Lemma~\ref{lem:ternary} on each block, and construct the holey
parallel classes on the inflated groups of size six. The next
observation permits independent permutations within the
groups of size three.

\begin{lemma}\label{lem:binary}
Let $Y$ be a set of size $k$ with  $k\ge5$. Let $X=Y\times\Z_2$ and
$\cG=\{G_x:x\in Y\}$, where $G_x=\{x\}\times\Z_2$.
Suppose that a group $A$ of order $2k$ acts on $X$, permutes the
groups in $\cG$ transitively, and has trivial stabilizers on
$\Tr_3(\cG)$.
Fix $r\in Y$, and put $X_0=X\setminus G_r$ and
$\cG_0=\cG\setminus\{G_r\}$.
Let $(X_0,\cG_0,\cC)$ be a $\GDD(2,3,2(k-1))$ of type $2^{k-1}$
such that $\cC$ contains exactly one representative from each
$A$-orbit on $\Tr_3(\cG)$.

Put $X'=X\times\Z_3$, $G'_x=G_x\times\Z_3$ for $x\in Y$,
and $\cG'=\{G'_x:x\in Y\}$. For $T\in\cC$ and $a\in\Z_3$, write
\[
 \cD_T(a)=
 \left\{\{(p,u_p):p\in T\}:u_p\in\Z_3,\
                    \sum_{p\in T}u_p=a\right\}.
\]
Fix functions $\tau,s\colon\cC\to\Z_3$. For each $j\in\Z_3$,
suppose that the block set
\[
 \cB_j=\bigcup_{T\in\cC}\cD_T(\tau(T)+js(T))
\]
admits a partition into holey parallel classes, and hence gives a
$\KF(6^{k-1})$ on $X_0\times\Z_3$ with group set
$\cG'\setminus\{G'_r\}$.
If there exists a function $f\colon X_0\to\Z_3$ satisfying
\[
 s(T)+\sum_{p\in T}f(p)\ne0
 \qquad\text{for every }T\in\cC,
\]
then an $\OLKF(6^k)$ exists.
\end{lemma}

\begin{proof}
We first consider the binary design $(X_0,\cG_0,\cC)$ of type
$2^{k-1}$. Since $\cC$ contains one representative from each
$A$-orbit on $\Tr_3(\cG)$ and the action on these triples is free,
each transversal triple $U$ of $(X,\cG)$ has a unique expression
$U=\gamma T$, where $T\in\cC$ and $\gamma\in A$.
Thus the $2k$ developed binary GDDs partition
$\Tr_3(\cG)$. Each of them has one omitted group.

Next give every point of $X$ weight three. By
Lemma~\ref{lem:ternary}, for each $T\in\cC$, all the transversal
triples on the three point fibres $\{p\}\times\Z_3$, $p\in T$,
are partitioned into the three disjoint resolvable transversal
designs with block sets $\cD_T(a)$, $a\in\Z_3$.
Each $\cD_T(a)$ has nine blocks. For a fixed $j\in\Z_3$, use the
local design with block set $\cD_T(\tau(T)+js(T))$ on each $T$.
Applying Lemma~\ref{lem:replacement} to the binary GDD, with
constant weight three, yields a $\GDD(2,3,6(k-1))$ of type
$6^{k-1}$ with block set $\cB_j$.
Indeed, two points from different inflated groups project to
a pair contained in a unique block $T$ of the binary GDD and
are covered exactly once by the local design on $T$.
By hypothesis, each of these three weighted GDDs admits a
frame resolution. We thus obtain three Kirkman frames, not
necessarily distinct, on the same $k-1$ groups of size six.
The frame resolutions are assumed at this weighted level;
no frame resolution of the binary GDD is required.

For each $j\in\Z_3$, define a permutation of $X_0\times\Z_3$ by
$\phi_j(p,u)=(p,u+jf(p))$.
This permutation fixes each inflated group setwise and therefore
maps a holey parallel class onto a holey parallel class with the
same hole. Consequently, the image block set
$\cB'_j=\{\phi_j(B):B\in\cB_j\}$ is again the block set of a
$\KF(6^{k-1})$.

For $T\in\cC$, a block of $\cD_T(\tau(T)+js(T))$ has ternary
coordinate sum $\tau(T)+js(T)$. Its image under $\phi_j$ has
coordinate sum
\[
 \tau(T)+j\left(s(T)+\sum_{p\in T}f(p)\right).
\]
Conversely, every triple over $T$ with this new sum has its
preimage in $\cD_T(\tau(T)+js(T))$, since $\phi_j$ is a bijection
on each point fibre. Hence, writing
$\Delta(T)=s(T)+\sum_{p\in T}f(p)$, we have
\[
 \cB'_j=\bigcup_{T\in\cC}\cD_T(\tau(T)+j\Delta(T)).
\]
Since $\Delta(T)\ne0$ in $\Z_3$, the three sums
$\tau(T)+j\Delta(T)$, $j\in\Z_3$, run through $\Z_3$.
It follows from Lemma~\ref{lem:ternary} that the three frame
block sets $\cB'_j$ partition all 27 triples over every
$T\in\cC$, and are therefore pairwise disjoint.

Finally, extend the action of $A$ to $X'$ by
$\gamma(p,u)=(\gamma p,u)$ for $\gamma\in A$ and define
$\cB_{\gamma,j}=\{\gamma B:B\in\cB'_j\}$.
With the developed frame resolutions, each $\cB_{\gamma,j}$
is a $\KF(6^{k-1})$ on $X'\setminus\gamma G'_r$.

To verify the partition property, take any transversal triple
$B$ on $(X',\cG')$ and let $U$ be its projection onto $X$.
There is a unique pair $(\gamma,T)\in A\times\cC$ with
$U=\gamma T$. The triple $\gamma^{-1}B$ lies over $T$ and,
by the preceding partition of the 27 triples over $T$,
belongs to exactly one $\cB'_j$. Thus $B$ belongs to exactly
one $\cB_{\gamma,j}$.

Since $A$ is transitive on the $k$ group indices and has order
$2k$, exactly two elements of $A$ send $G_r$ to any prescribed
group $G_x$. For each of these two elements there are three
choices of $j$. Hence the $3|A|=6k$ developed frames have
exactly six frames omitting each group $G'_x$, and their block
sets partition $\Tr_3(\cG')$. They form an $\OLKF(6^k)$.
\end{proof}
\subsection{The eight direct constructions}
\begin{proposition}\label{prop:direct}
There exists an $\OLKF(6^k)$ for
$k\in\{7,9,11,12,13,19,31,37\}$.
\end{proposition}
\begin{proof}
The following table identifies the constructions and their verification. For $k=11$, an $\OLKF(2^{11})$ is inflated by three using Lemma~\ref{lem:inflate}.
\begin{center}\small
\begin{tabular}{@{}lll@{}}\toprule
$k$ & Ingredient & Verification\\\midrule
$7,13,19,31$ & GDD of type $2^{k-1}$ with three resolutions after weighting & \ref{sec:binary-three-frame}\\
9 & Initial frames for three orbits of omitted groups & \ref{sec:9}\\
11 & $\OLKF(2^{11})$ and Lemma~\ref{lem:inflate} & \ref{sec:11}\\
12 & Three cyclically developed frames and their complements & \ref{sec:12}\\
37 & $\{3,7\}$-GDD of type $2^{36}$ with weight 3 & \ref{sec:thirtyseven}\\
\bottomrule\end{tabular}
\end{center}
For the first row use Proposition~\ref{prop:binary-four},
for $k=9$ use Proposition~\ref{prop:9}, and for $k=37$ use
Proposition~\ref{prop:thirtyseven}. The constructions for $k=11,12$
are verified in the indicated subsubsections.
\end{proof}

\subsubsection{Development and orbit lengths}\label{app:develop}\label{sec:incidence}
For a permutation group $A$ preserving the groups, the
\emph{development} of a block or class $D$ is its set of distinct
images $aD$. Its size is $|A|/|\operatorname{Stab}_A(D)|$.
A block orbit is specified by its lexicographically least sorted image.
Distinct least images certify distinct orbits, and their sizes can
be compared with the number of required blocks.
We will also use the following class-orbit count. If a group $\Gamma$
acts on the groups and on holey parallel classes, and an initial class
$C$ has a hole orbit of size $r$ and class stabilizer of size $s$,
then its developed class orbit contains $|\Gamma|/s$ classes. Each
hole in that group orbit therefore occurs exactly
\[
 \frac{|\Gamma|}{sr}
\]
times. Thus a resolution check reduces to determining the hole orbit
and class stabilizer, and verifying that the developed classes are
pairwise distinct. We check block coverage separately.
\subsubsection{Common construction for four group counts}\label{sec:binary-three-frame}

\begin{proposition}\label{prop:binary-four}
An $\OLKF(6^q)$ exists for $q\in\{7,13,19,31\}$.
\end{proposition}
\begin{proof}
Use the common method below and the separate constructions in
Sections~\ref{sec:binary-7}, \ref{sec:binary-13},
\ref{sec:binary-19} and~\ref{sec:binary-31}.
The binary orbit checks, weighted resolutions and nonzero shift
condition verify the hypotheses of Lemma~\ref{lem:binary}.
\end{proof}

In the notation of Lemma~\ref{lem:binary}, take
$Y=\F_q$, $X=Y\times\Z_2$, $G_x=\{x\}\times\Z_2$,
$X'=X\times\Z_3$ and $G'_x=G_x\times\Z_3$.
Write $x_b=(x,b)$ and use the group
\[
 A=\{x_b\mapsto(\epsilon^e x+a)_{b+e}:
                    a\in\F_q,\ e\in\Z_2\},
 \qquad \epsilon=1\ (q=13),\quad \epsilon=-1\ (q=7,19,31).
\]
The action of $A$ is regular on $X$: the unique map sending
$x_b$ to $y_c$ has $e=c-b$ and $a=y-\epsilon^e x$.
Take $r=0$ and $X_0=X\setminus G_0$.
The multiplier group $H\le\F_q^\times$ acts by
$x_b\mapsto(mx)_b$ and fixes the omitted group.
It is specified for each $q$ below.

\emph{Binary GDD and orbit representatives.}
Let $\mathcal C$ be all distinct $H$-images of the listed initial
binary triples. Encode $x_b$ by $2x+b$. Use the least sorted
pair of codes under $H$ to check a pair orbit. A row with trivial stabilizer gives three pair codes;
a stabilizer of order three cycles the three points and hence
gives one pair code. The codes obtained from all rows, counting
one per orbit of pairs within each row, are distinct in each
data set. Since $H$ has odd order and acts freely on
nonzero indices, each pair orbit has length $|H|$.
The counts below account for all $4\binom{q-1}{2}$ pairs outside
group zero, so $\mathcal C$ is a $\GDD(2,3,2(q-1))$ of type
$2^{q-1}$.

For each $T\in\mathcal C$, send each of its three points to
$0_0$ by the unique element of $A$ and take the least of the
three sorted images. The resulting $|\mathcal C|$ codes are
distinct for each data set. A triple stabilizer acts freely on
its three points, so its order divides both $3$ and $2q$.
Since $q\equiv1\pmod3$, the action is free, and
$|\mathcal C|=8\binom q3/(2q)$ exhausts its orbits.

\emph{Weighted resolutions.}
For each binary block $T\in\cC$ use the local block set
$\cD_T(a)$ of Lemma~\ref{lem:binary}, with nine blocks for each sum.
For $j\in\Z_3$ take the tabulated sums $\tau(T)+js(T)$,
constant on $H$-orbits. Lemmas~\ref{lem:replacement}
and~\ref{lem:ternary} give a $\GDD(2,3,6(q-1))$
of type $6^{q-1}$ for each $j$. No resolution of the binary GDD
is needed.

For each initial class $C_{h,j}$ below, the decoded point
multiset contains exactly one copy of each point of
\[
 (X_0\times\Z_3)\setminus G'_h
 =\{(x,b,u):x\in\F_q^\times\setminus\{h\},
                      b\in\Z_2,\ u\in\Z_3\}.
\]
The listed holes give one representative of each $H$-orbit
on $\F_q^\times$. Every decoded block projects to some
$T\in\cC$ and its labels sum to $\tau(T)+js(T)$.
These properties persist under development.
Let $\Gamma=H\times\Z_3$ act by $(x,b,u)\mapsto(mx,b,u+r)$.
Comparison with the images gives trivial class stabilizers.
Hence each initial class develops into $3|H|$ distinct classes,
with three classes at each hole in its $H$-orbit.
For each $j$ and $T\in\mathcal C$, order the points of $T$ by
their binary codes, and record the first two ternary labels of
every developed block occurrence above $T$. The multiset of
recorded pairs is exactly $\Z_3^2$, each pair occurring once,
with the third coordinate fixed by $\tau(T)+js(T)$.
This checks the partition of the $9|\cC|$ weighted blocks.

\emph{Pointwise shifts and final development.}
For the functions $f$ specified below, substituting the
distinct $H$-images of the binary triples gives
$\Delta(T)=s(T)+\sum_{p\in T}f(p)\in\{1,2\}$.
Lemma~\ref{lem:binary} then gives $6q$ frames by pointwise
shifts and the final development under $A$.

\subsubsection{Construction on seven groups}\label{sec:binary-7}
Take $H=\{1\}$ with hole representatives $1,2,3,4,5,6$.
Table~\ref{tab:7:data} gives 20 initial binary triples with trivial
stabilizer and 0 with stabilizer of order three. Their distinct
$H$-images give $|\mathcal C|=20$ and 60 pair orbit codes,
as required by the common binary checks.

Here $s=0$, so use the same weighted resolution for
$j=0,1,2$. In the six hole columns of Table~\ref{tab:7:data},
a three-digit entry gives the labels in the displayed order of
the points of $T$; a dash means no block. The last two columns
give $\tau(T)$ and $\Delta(T)=\sum_{p\in T}f(p)$, respectively.
The 6 initial classes per frame have 10 blocks each;
each develops into 3 classes. The resulting 18 holey parallel
classes partition the 180 weighted blocks by the point and
ternary-label checks above.

For $q=7$ the values of $f$ at $1_0,1_1,\ldots,6_0,6_1$ are
\[
  (0,0,\ 0,1,\ 0,1,\ 2,1,\ 2,1,\ 1,0).
\]
For example, the first row of Table~\ref{tab:7:data}
has $\tau(T)=2$, $s(T)=0$ and $\Delta(T)=2$; the three translated
sums are $2,1,0$.
\subsubsection{Construction on thirteen groups}\label{sec:binary-13}
Take $H=\langle3\rangle$ with hole representatives $1,2,4,7$.
Table~\ref{tab:13:coarse} gives 28 initial binary triples with trivial
stabilizer and 4 with stabilizer of order three. Their distinct
$H$-images give $|\mathcal C|=88$ and 88 pair orbit codes,
as required by the common binary checks.

For $q=13$, Table~\ref{tab:13:classcoords} is a compressed description
of the initial classes. Put $(h_1,h_2,h_3,h_4)=(1,2,4,7)$. For fixed
$j\in\Z_3$ and $i\in\{1,2,3,4\}$, collect all entries in the three columns
$(j,d)$, $d=0,1,2$, whose first digit is $i$. Read the triples $T$ in Table~\ref{tab:13:coarse} down the left
column and then down the right. If $3T\ne T$, an entry
$imu$ specifies the support $3^mT$ and the labels
\[
 (u,\ u+d,\ \tau(T)+j s(T)-2u-d).
\]
Use the displayed point order of $T$, preserved under
multiplication by $3^m$ when attaching these labels.
For $3T=T$ (rows $13,25,30,32$) we have $s(T)=0$.
An entry $iuv$ then specifies the support
$T$ and the labels
\[
 (u,\ v,\ \tau(T)-u-v).
\]
A dash contributes no block. For each $(i,j)$ these entries
give one class of $22$ triples with
hole $h_i$. The 4 initial classes per frame have 22 blocks each;
each develops into 9 classes. The resulting 36 holey parallel
classes partition the 792 weighted blocks by the point and
ternary-label checks above.

The pointwise shifts are
\[\begin{array}{c|*{12}{c}}
x & 1 & 2 & 3 & 4 & 5 & 6 & 7 & 8 & 9 & 10 & 11 & 12\\\hline
f(x,0) & 0 & 0 & 0 & 2 & 0 & 0 & 2 & 1 & 2 & 1 & 2 & 1\\
f(x,1) & 2 & 0 & 0 & 2 & 2 & 0 & 2 & 1 & 0 & 1 & 0 & 0\\
\end{array}\]

\subsubsection{Construction on nineteen groups}\label{sec:binary-19}
Take $H=\langle7\rangle$ with hole representatives $1,2,4,5,8,10$.
Table~\ref{tab:19:binary} gives 66 initial binary triples with trivial
stabilizer and 6 with stabilizer of order three. Their distinct
$H$-images give $|\mathcal C|=204$ and 204 pair orbit codes,
as required by the common binary checks.

In the binary and class tables for $q=19,31$, a six-digit
word concatenates the three two-digit point codes $2x+b$ in
increasing order; retain leading zeros. A three-digit word in
column $j$ of a class table attaches the three ternary labels
in that order. The coefficient word for a representative $T$
lists $\Delta(mT)$ in successive multiplier powers, stopping
at the first repeated support. For $q=19$ the multiplier order
is $1,7,11$.

Use the $j$-columns for the listed holes in
Tables~\ref{tab:19:class1}, \ref{tab:19:class2},
\ref{tab:19:class4}, \ref{tab:19:class5},
\ref{tab:19:class8} and~\ref{tab:19:class10}.
The 6 initial classes per frame have 34 blocks each;
each develops into 9 classes. The resulting 54 holey parallel
classes partition the 1836 weighted blocks by the point and
ternary-label checks above.

Use the point shifts in Table~\ref{tab:19:shift}.
The coefficient words in Table~\ref{tab:19:binary} give the
nonzero values of $\Delta$ on the distinct $H$-images in the
prescribed multiplier order.

\subsubsection{Construction on thirty-one groups}\label{sec:binary-31}
Take $H=\langle9\rangle$ with hole representatives $1,3$.
Table~\ref{tab:31:binary} gives 38 initial binary triples with trivial
stabilizer and 2 with stabilizer of order three. Their distinct
$H$-images give $|\mathcal C|=580$ and 116 pair orbit codes,
as required by the common binary checks.

Use the same decoding as in Section~\ref{sec:binary-19}, now
with multiplier order $1,9,9^2,\ldots,9^{14}$ modulo 31,
stopping at the orbit length given in Table~\ref{tab:31:binary}.
Use the $j$-columns of Tables~\ref{tab:31:class1}
and~\ref{tab:31:class3}.
The 2 initial classes per frame have 58 blocks each;
each develops into 45 classes. The resulting 90 holey parallel
classes partition the 5220 weighted blocks by the point and
ternary-label checks above.

Use the point shifts in Table~\ref{tab:31:shift}.
The coefficient words in Table~\ref{tab:31:binary} give the
nonzero values of $\Delta$ on the distinct $H$-images in the
prescribed multiplier order.

\subsubsection{Construction on nine groups}\label{sec:9}

Let \(X=\{0,\ldots,8\}\times\Z_6\), with groups
\(G_g=\{g\}\times\Z_6\). In the tables encode \((g,x)\) by
\(6g+x\). Define two commuting permutations by
\[
 \sigma(g,x)=(\pi(g),x),\qquad \tau(g,x)=(g,x+1),\qquad
 \pi=(1\ 2\ 4\ 3\ 6\ 7\ 5),
\]
where \(\pi\) fixes \(0\) and \(8\). Thus
\(\Gamma=\langle\sigma,\tau\rangle\) has order \(42\).
For a list \(A\) of triples put
\[
 P(A)=\{B,\tau^3(B):B\in A\},\qquad
 Q(B)=\{\sigma^i\tau^{3e}(B):0\le i<7,\ e\in\{0,1\}\}.
\]
The class formulas below use both permutations. The family of frames in
Proposition~\ref{prop:9} uses the seven powers of $\sigma$ on the
frames omitting $G_1$.

Table~\ref{tab:9fixed} gives a triple \(B_{g,a}\) and a list
\(A_{g,a}\) of seven triples for each \(g\in\{0,8\}\) and
\(a\in\Z_6\). Let $F_{g,a}$ denote the proposed frame on
$X\setminus G_g$, with group set $\cG\setminus\{G_g\}$,
whose block set is the union of the following indexed classes:
\[
 \tau^j Q(B_{g,a})\quad(0\le j<3),\qquad
 \sigma^i\tau^j P(A_{g,a})\quad(0\le i<7,\ 0\le j<3).
\]
The respective holes are \(G_{8-g}\) and \(G_{\pi^i(1)}\).
The omitted group of the frame is \(G_g\).
Tables~\ref{tab:9moving0} and~\ref{tab:9moving1} give lists
\(A_{a,h}\) of seven triples, for \(a\in\Z_6\) and
\(h\in\{0,2,3,4,5,6,7,8\}\). Define $F_{1,a}$ analogously, with
classes \(\tau^j P(A_{a,h})\), \(0\le j<3\), with hole \(G_h\).
It omits \(G_1\).

\begin{proposition}\label{prop:9}
An $\OLKF(6^9)$ exists. More precisely, the indexed
family of proposed resolved frames defined above,
\[
 (F_{g,a})_{g\in\{0,8\},\,a\in\Z_6}
 \quad\text{and}\quad
 (\sigma^i F_{1,a})_{0\le i<7,\,a\in\Z_6},
\]
has the required partition property on $(X,\cG)$.
\end{proposition}

\begin{proof}
The following table gives the point sets of the initial classes.
Each listed point occurs once.
\[
\begin{array}{c|c}
\text{class}&\text{point set}\\ \hline
Q(B_{g,a})&X\setminus(G_g\cup G_{8-g})\\
P(A_{g,a})&X\setminus(G_g\cup G_1)\\
P(A_{a,h})&X\setminus(G_1\cup G_h).
\end{array}
\]
Every class has fourteen transversal triples. These equalities
are checked by taking both $B$ and $\tau^3(B)$ for each listed
triple of a $P$-class, and the fourteen images of the single
listed triple for a $Q$-class.
They prove the required point coverage for all developed classes.

For each of the eighteen frames $F_{g,a}$ ($g=0,1,8$), list the three
unordered pairs in every developed triple. The $336$ triples give
$1008=36\binom82$ distinct pairs. Thus each frame covers every
transversal pair outside its omitted group once.
Lemma~\ref{lem:frame-counts} now verifies each representative frame.

For global coverage take the least sorted triple among the $42$
$\Gamma$-images of each initial entry. The $12(1+7)+6\cdot8\cdot7=432$
entries give distinct minima. If $\sigma^i\tau^j$ fixes a triple, its
three indices are invariant under $\pi^i$. For $i\ne0$ only the two
fixed indices can belong to such a set, so $i=0$. At each index the
point then forces $j=0$. The $432$ free orbits exhaust
$216\binom93$ triples. The class formulas realize every image once, with
six frames for each omitted group.
\end{proof}

\subsubsection{Construction on eleven groups}\label{sec:11}
Put $X=\Z_{11}\times\Z_2$, $G_x=\{x_0,x_1\}$,
and $\cG=\{G_x:x\in\Z_{11}\}$.
Let $M=\langle3\rangle$ act by multiplication on the first
coordinate. The two classes of Table~\ref{tab:11:base} omit
$G_0,G_h$ with $h=1,2$, respectively. Since $M$ and $2M$
partition $\Z_{11}^*$, their ten images miss each nonzero
group once. The $36$ pairs in the two classes have distinct
least images under $M$. Each orbit has length five, accounting
for $4\binom{10}2=180$ pairs and giving a $\KF(2^{10})$.

Develop this frame by $(x,b)\mapsto(x+a,b+e)$,
$a\in\Z_{11}$, $e\in\Z_2$. Together with $M$ these maps
generate a group of order $110$ acting freely on transversal
triples. Indeed a nonidentity affine map on indices has order
five or eleven and fixes at most one index. The remaining
involution interchanges the points of every group.
Sending each point in turn to $0_0$ and trying the five
multipliers gives twelve distinct least images of the listed
triples. They account for $12\cdot110=8\binom{11}3$ triples.
Thus the $22$ frames give an $\OLKF(2^{11})$. Apply
Lemma~\ref{lem:inflate} with $m=3$.

\subsubsection{Cyclic development on twelve groups}\label{sec:12}

Let \(D=\{1,3,4,5,9\}\) be the set of nonzero squares in \(\F_{11}\)
and let \(s(1)=-1\) and \(s(d)=1\) for \(d\in D\setminus\{1\}\).
For \(c\in\{0,1\}\), define a triple system on
\(\F_{11}\times\Z_2\times\Z_3\), with groups indexed by the first
coordinate. Its blocks are
\begin{equation}
 \bigl\{(x-d,b_-,u-c-s(d)),\ (x,b_0,u),\
                 (x+d,b_+,u+c-s(d))\bigr\},
 \label{eq:12:blocks}
\end{equation}
where \(d\in D\), \(x\in\F_{11}\), \(u\in\Z_3\), and
\(b_-+b_0+b_+=0\) in \(\Z_2\).

To verify pair coverage, order the first coordinates of a
transversal pair as \(y,y+d\) with \(d\in D\). The three possible
midpoints of an arithmetic progression containing them are
\(y\), \(y+d\), and \(y+d/2\). For the first two midpoints the
differences between the last coordinates at \(y+d\) and \(y\) are
\(c-s(d)\) and \(c+s(d)\), respectively. For the third midpoint the
step in \(D\) is \(-d/2\), since \(2\) and \(-1\) are nonsquares
in \(\F_{11}\). The difference is \(-2c=c\) in \(\Z_3\).
The three differences give all of \(\Z_3\).
The two specified binary coordinates determine the third, and
one specified last coordinate determines \(u\).

For each \(c\), Table~\ref{tab:12:classes} specifies one block
of~\eqref{eq:12:blocks} for each \(d\) and each even-weight binary
word, by giving its \((x,u)\). The twenty blocks partition the
sixty points with nonzero first coordinate. Translating this
class by \(h\) in the first coordinate and by \(v\) in the last,
for all \((h,v)\in\F_{11}\times\Z_3\), gives a resolution.
Indeed, the classes omit the groups indexed by \(h\), and for
each \(d\) and each binary word the translations take the
specified \((x,u)\) to all possible pairs. Denote the resulting
Kirkman frames by \(\mathcal F_0\) and \(\mathcal F_1\).

For the overlarge set, take the groups \(G_i\), \(0\le i<12\),
on \(\Z_{12}\times\Z_2\times\Z_3\). Identify their indices with
\(\F_{11}\cup\{\infty\}\) in the order
\[
 (P_0,\ldots,P_{11})=(\infty,0,6,7,5,8,10,1,4,2,3,9).
\]
This order follows the projectivity \(x\mapsto 1/(x+2)\).
For \(j=1,2,3\), obtain a frame \(\mathcal A_j\) by mapping
\((x,b,u)\) in \(\mathcal F_{c_j}\) to \((i,b,u+f_j(i))\),
where \(P_i=a_jx\). The parameters are
\[
\begin{array}{c|cc|c}
 j & a_j & c_j & (f_j(1),\ldots,f_j(11))\\ \hline
 1&5&1&(0,0,2,1,0,2,2,0,2,2,2)\\
 2&5&0&(0,1,2,2,0,0,2,1,2,0,2)\\
 3&6&1&(0,2,2,0,0,1,2,2,2,1,2)
\end{array}
\]
The maps preserve the frames and their resolutions, and each
\(\mathcal A_j\) omits \(G_0\).

Encode the first and last coordinates \((i,u)\) by \(i+12u\)
in \(\Z_{36}\), using \(0\le i<12\). Addition of \(1\)
advances the group index cyclically. Addition of \(12\)
adds \(1\) to all last coordinates and preserves each
\(\mathcal A_j\). The action by translation on transversal
triples of first and last coordinates is free. In fact a
nontrivial stabilizer of a three-subset would have order \(3\),
and the subgroup of order \(3\) has its point orbits within
single groups.

To verify the transversal triple orbits, temporarily omit the
binary coordinates. On each progression of first coordinates
in \(\mathcal A_j\), the projected blocks form one orbit under
addition of \(12\). There are \(55\) such orbits in each
\(\mathcal A_j\). To compare them under translation in
\(\Z_{36}\), translate
the three group indices to their lexicographically least
increasing triple, using shifts \(0\le t<12\). Under a shift by
\(t\), each point \((i,u)\) is sent to
\[
 \left(i+t\bmod 12,\ u+\left\lfloor(i+t)/12\right\rfloor\bmod3\right).
\]
If the last coordinates in the resulting group order are
\(u_1,u_2,u_3\), record \(3[u_2-u_1]_3+[u_3-u_1]_3\), where
\([z]_3\) is the least nonnegative residue. Take the least code
if several shifts give the same group triple.

There are \(19\) translation orbits on triples of group indices.
For each of the \(18\) representatives with trivial stabilizer
the possible digits are \(0,\ldots,8\). The unique representative with nontrivial
stabilizer is \((0,4,8)\). For that triple, translation by \(4\)
acts on the normalized last-coordinate pair \((v,w)\) by
\((v,w)\mapsto(-w-1,v-w-1)\), with orbit minima \(0,1,3\) in
the digit code. Computing the digits for the three frames gives each possible
digit once for each representative. For \((0,4,8)\) the three
frames give \(1,0,3\), respectively. Thus each
transversal triple orbit under addition in \(\Z_{36}\)
is represented once among the three frames modulo addition of
\(12\).

Finally, use each of the three frames and its image under
binary complementation. Every projected block in an original
frame has all four even-weight binary words and the image
has all four odd-weight words. Developing these six frames
by addition of \(t\), for \(0\le t<12\), therefore partitions
all transversal triples and gives six frames omitting each
\(G_t\). This proves the existence of an \(\OLKF(6^{12})\).
\subsubsection{Development of a single Kirkman frame on thirty-seven groups}\label{sec:thirtyseven}
\begin{proposition}\label{prop:thirtyseven}
There exists an $\OLKF(6^{37})$.
\end{proposition}
\begin{proof}
We first construct one Kirkman frame on the thirty-six groups other
than the omitted group. Its resolution is assembled from local designs
on blocks of a master GDD by Lemma~\ref{lem:replacement}. We then
develop this single frame under a group of order $222$ and verify that
its images cover every transversal triple exactly once.

Write $Y=\F_{37}\times\F_2$ for the binary point set and
$X=Y\times\F_3$ for the weighted point set. Put
$G_x^{(2)}=\{x\}\times\F_2$ and
$G_x=G_x^{(2)}\times\F_3$.
Encode $(x,b)$ by $p=2[x]_{37}+b$ and the full point by $3p+u$,
using least nonnegative integer representatives. We construct one frame omitting group zero.
The final development uses the following $222$ permutations.
\[
 (x,b,u)\longmapsto\bigl((-1)^e x+v,\ b+e,\ u+j\bigr),
 \qquad (v,e,j)\in\F_{37}\times\F_2\times\F_3.
\]
On the binary points the induced group $A$ of order $74$ acts
regularly. The stabilizer of a triple has order dividing both
$3$ and $74$, so there are $8\binom{37}{3}/74=840$ orbits.

\smallskip\noindent\emph{The binary master GDD.}
Let $H=\langle16\rangle\le\F_{37}^{\times}$, of order nine.
A multiplier acts only on $x$. The eleven initial binary
classes in Appendix~\ref{app:thirtyseven} each partition
$Y\setminus(G_0^{(2)}\cup G_h^{(2)})$ for their listed hole $h$.
Each of the eleven classes has nine distinct multiplier images
(the nonzero hole index moves through nine indices); the images from different
initial lists are distinct as well, giving $99$ binary holey parallel
classes.
After repeated occurrences are identified, the master blocks
consist of $588$ blocks of size three and $36$ blocks of size
seven, with pairwise disjoint pair sets. Since
\[
 588\binom32+36\binom72
 =2520=4\binom{36}{2},
\]
these blocks form a $\GDD(2,\{3,7\},72)$ of type $2^{36}$.

\smallskip\noindent\emph{Local resolutions and reserved classes.}
For a master block $B$, use the ordered points and ternary
permutations specified in Appendix~\ref{app:thirtyseven}. On a three-point block with ordered binary points
$(p_1,p_2,p_3)$ use the sum-zero design of Lemma~\ref{lem:ternary}
followed by negation of the third ternary coordinate.
In the next formula a coordinate word $(u_1,u_2,u_3)$ denotes
$\{(p_i,u_i):1\le i\le3\}$. Before the specified permutations,
its three parallel classes are
\[
 \bigl\{(u,u+i,2u+i):u\in\F_3\bigr\},
 \qquad i\in\F_3.
\]
On a seven-point block use the resolvable $\GDD(2,3,21)$ of
type $3^7$ in Table~\ref{tab:thirtyseven-local}. Apply the
specified ternary permutations to these nine parallel classes.
Each row partitions the 21 points, and the nine rows together
cover all $9\binom{7}{2}=189$ pairs from different positions once.
On each Fano line the nine triples have nine distinct pairs of
ternary differences after each of the prescribed permutations.
The local classes may therefore be used directly without any further
relabelling.

Write $\mathcal R_{B,j}$, $j\in J_B$, for the local parallel
classes after these permutations, where $J_B=I_3$ if $|B|=3$
and $J_B=\{1,\ldots,9\}$ if $|B|=7$.
For multiplier images of each ordered representative use the same
ternary permutations in the same point order. For other
three-point blocks use increasing binary codes and identity
ternary permutations, as specified in Appendix~\ref{app:thirtyseven}.
Let $n_B$ be the number of occurrences of $B$ in the $99$
classes. Choose the subsets $S_B\subseteq J_B$ of reserved
class indices as specified in the reservation table in
Appendix~\ref{app:thirtyseven}. Direct counting gives
$|S_B|=|J_B|-n_B$ for every $B$. The distribution of $|S_B|$ is
\[
\begin{array}{c|rrr}
 |B|\backslash |S_B|&0&1&2\\\hline
 3&480&90&18\\
 7&9&18&9
\end{array}
\]
Let $\mathcal U=\dunion_B\dunion_{j\in S_B}\mathcal R_{B,j}$.
The reservation is invariant under $H$ because the ordered
representatives, their local permutations and their reserved
indices are transported together. The reserved block count is
$3(90+2\cdot18)+7(18+2\cdot9)=630$.
Every block has three distinct nonzero group indices;
the orbit lengths on $\mathcal U$ are checked by taking the
least sorted image under $H$, giving $70$ orbits of length nine.

\smallskip\noindent\emph{The nine additional classes and completion of the resolution.}
To construct the nine additional holey parallel classes, it
suffices to select one representative from each of these orbits
so that the selected triples partition the $210$ points whose
first coordinates lie in $\F_{37}\setminus\{0,3\}$.
This is an exact-cover problem: use the triples of $\mathcal U$
avoiding group $3$ as candidates, and require each of the $210$
points and each of the $70$ orbits to be covered exactly once.
Table~\ref{tab:thirtyseven-extra-class} gives such a selection,
denoted by $\mathcal Q_0$. Decoding the $70$ entries by $3p+u$ and checking membership
in $\mathcal U$ gives
$\dunion_{T\in\mathcal Q_0}T=X\setminus(G_0\cup G_3)$
and $70$ distinct least images under $H$.
For $0\le i<9$, put
$\mathcal Q_i=\{\{(16^ix,b,u):(x,b,u)\in T\}:T\in\mathcal Q_0\}$
(with $\mathcal Q_0$ unchanged at $i=0$). The classes
$\mathcal Q_i$ partition $\mathcal U$ and have holes $G_{3\cdot16^i}$,
respectively. In particular, the triples of $\mathcal U$ above
each $B$ form exactly the reserved local classes indexed by $S_B$;
their triples need not all lie in the same $\mathcal Q_i$.

For each $B$, assign its unreserved classes bijectively to its
$n_B$ occurrences in the initial $99$ classes. By
Lemma~\ref{lem:assign}, the resulting $99+9=108$ classes form
a $\KF(6^{36})$. Indeed, the representative hole counts in the
order $1,2,3,5$ are $(3,3,2,3)$ for the initial classes and
$(0,0,1,0)$ for the additional class; these four labels represent
the four $H$-orbits on the nonzero group labels.

\smallskip\noindent\emph{The development.}
Let $\mathcal C$ consist of the $588$ blocks of size three in the
master GDD and, for each of its $36$ blocks of size seven, the seven
lines of the Fano plane on that block, using the point order specified
in Appendix~\ref{app:thirtyseven}. Thus
$|\mathcal C|=588+7\cdot36=840$. Each pair of points from distinct
groups belongs to exactly one member of $\mathcal C$: the pair lies
in a unique master block, and the Fano lines partition the pairs of
each seven-point block. Hence $\mathcal C$ is a
$\GDD(2,3,72)$ of type $2^{36}$.

For each support $T$, normalize at each $(a,c)\in T$ by applying
\[
 (x,b)\longmapsto\bigl((-1)^c(x-a),b+c\bigr)
\]
to its three points, and take the least of the three sorted images.
The $840$ codes are distinct, so each $A$-orbit occurs once.
On each support the nine local triples give all nine difference
pairs $(u_2-u_1,u_3-u_1)$ by the indicated ternary permutations.
For example, on $(2,16,34)$ they satisfy $u_1-u_2-u_3=1$.
The three common shifts therefore give all $27$ label triples.
Since $A$ acts freely on supports, the $222$ images partition
the transversal triples. Each group is omitted six times.
\end{proof}

\section{Proof of the main theorem}\label{sec:proof-main}
\begin{proof}[Proof of Theorem~\ref{thm:orders}]
Necessity was proved in Section~\ref{sec:introduction}. For sufficiency,
by Corollary~\ref{lem:lei-closure} it is enough to construct
$\OLKF(6^k)$ for all $k\in K_0$.

The known inputs and the direct constructions give the first two
rows of the table below. For $16,28,40$, identify $\Z_2\times\F_3$
with $\I_6$ and apply Lemma~\ref{lem:sqs} to Proposition~\ref{prop:weighted}.
For $38$, apply Lemma~\ref{lem:fdh6} to the explicit
$\FDH(38,2,4,3)$ of Proposition~\ref{prop:38}.

Lemma~\ref{lem:34:local} supplies both $\OLKF(6^{10})$ and
$\OLKF(12^5)$ with the required compatible extensions.
The fan of Proposition~\ref{prop:30} has $v=15$, $K_1=\{3\}$
and $K_T=\{5\}$; using $g=6$, the required inputs of
Lemma~\ref{lem:fan-double} are $\OLKF(6^6)$ and $\OLKF(12^5)$.
This yields $30$. For $34$, use Lemma~\ref{lem:sublines} with
$q=4$, $m=2$ to obtain an $S(3,5,17)$. Its derived design at
$\infty$ has a parallel class consisting of the four cosets
of $\F_4$ in $\F_{16}$. Point transitivity transports this
class to every derived design. Lemmas~\ref{prop:34} and
\ref{lem:34:local} therefore yield $34$.

Finally apply Lemma~\ref{lem:fill} to the external families
in Section~\ref{sec:outer}. The relation between each output
group count $k$ and its internal OLKF group count $t$ is
\[
 \begin{array}{c|rrrrrrrr}
 k&15&18&24&27&33&35&36&39\\\hline
 t&5&6&6&9&11&5&12&13
 \end{array}
\]
with $k=rt$, where $r=3,4$ or $7$ according to the
external family. The cases $t=5,6$ come from
Table~\ref{tab:inputs}, and $t=9,11,12,13$ from the
direct constructions. In every case $t<k$, and the
inputs have been established before filling.
The complete list is
\begin{center}\small
\begin{tabular}{@{}ll@{}}\toprule
Source & Group counts\\\midrule
Table~\ref{tab:inputs} & $5,6,8,14,20,23,29,32$\\
Proposition~\ref{prop:direct} & $7,9,11,12,13,19,31,37$\\
Proposition~\ref{prop:weighted} and Lemma~\ref{lem:sqs} & $16,28,40$\\
Proposition~\ref{prop:38} and Lemma~\ref{lem:fdh6} & $38$\\
Lemmas~\ref{lem:34:local}, \ref{lem:fan-double}, \ref{prop:34} & $10,30,34$\\
Proposition~\ref{thm:threepart} and Lemma~\ref{lem:fill} & $15,18,27,33,36,39$\\
Propositions~\ref{prop:24}, \ref{prop:35-fano} and Lemma~\ref{lem:fill} & $24,35$\\
\bottomrule\end{tabular}
\end{center}
The rows are pairwise disjoint, with cardinalities
$8,8,3,1,3,6,2$, respectively, and their union is $K_0$.
All dependencies have been specified before invoking
Corollary~\ref{lem:lei-closure}. In particular the $23$
new group counts in $K_0$ are established without invoking
the companion RPCS paper or Theorem~\ref{thm:orders} itself.
Apply Corollary~\ref{lem:lei-closure} to obtain every $v\ge5$.
\end{proof}

Combining Theorem~\ref{thm:orders} with Lemma~\ref{lem:inflate}
gives the following consequence for larger groups.
\begin{corollary}
For every $v\ge5$ and every positive integer $m\notin\{2,6\}$,
there exists an $\OLKF((6m)^v)$.
\end{corollary}

\section{Conclusion}\label{sec:conclusion}
Theorem~\ref{thm:orders} supplies every OLKF input indexed by
$K_0$. The companion paper~\cite[Theorem~1.2]{RPCScomp}
supplies the $\RPCS(6^{k-1}:3)$ for every $k\in K_0$,
including the $21$ new inputs indexed by
$K_0\setminus(K_{\rm known}\cup\{11,38\})$.
The two additional known RPCS inputs at $k=11,38$ come
from an $\operatorname{RDSQS}(22)$ and an LR-design,
respectively, as specified in~\cite[Lemma~1.4]{RPCScomp}.
Alternatively, our Proposition~\ref{prop:38} supplies the
case $k=38$ via~\cite[Lemma~1.3(2)]{RPCScomp}.
This alternative has no reverse dependence on an RPCS.
Thus no input in the finite reduction remains outstanding.

More precisely, for $n\ge4$ take an $S(3,K_0,n+1)$ and delete
a distinguished point $\infty$. Each master block of size
$k$ through $\infty$ uses an $\RPCS(6^{k-1}:3)$; each
master block of size $k$ avoiding $\infty$ uses an
$\OLKF(6^k)$. The two types of local designs satisfy the hypotheses of the
explicit assembly in \cite{RPCScomp}, 
 which constructs
an $\RPCS(6^{k-1}:3)$ for every $k\in K_0$.
For LKTS, the orders $3,9,15,21$ have been resolved before.
Consequently an $\operatorname{LKTS}(v)$ exists for every $v\ge3$
with $v\equiv3\pmod6$; the converse is necessary for a KTS.

\section{AI Usage Statement}
The authors conceived and developed the methodological framework and construction procedure presented in this paper. 
Generative AI was used extensively to assist in generating concrete construction examples. 
The authors take full responsibility for the final content, including its correctness, originality, and integrity.

\clearpage\appendix
\section{Construction data}\label{app:tables}

The tables are ordered by the number of groups. The constructions,
developments and verification criteria are in Sections~3--6.
Only the data and their decoding conventions are collected here.
For the binary constructions see Sections~\ref{sec:binary-7}--\ref{sec:binary-31};
for the three-part constructions see
Section~\ref{sec:threepart-method} and the corresponding
individual subsubsections.

\subsection{Data for \AppendixK{7}}\mbox{}\par\nobreak

\begin{table}[H]
\centering
\caption{Triples \(T\), last coordinates in the classes \(\mathcal P_h\),
and the sums in \(\Z_3\). A dash indicates that the triple is absent
from that class.}\label{tab:7:data}
\begin{tabular}{c@{\quad}*{6}{c}@{\quad}cc}
\toprule
\(T\) & \(h=1\) & \(h=2\) & \(h=3\) & \(h=4\) & \(h=5\) & \(h=6\) &
\(\tau_T\) & \(\sum_{p\in T}f(p)\) \\
\midrule
\(1_02_05_0\) & - & - & 002 & 020 & - & 011 & 2 & 2 \\
\(1_02_15_1\) & - & - & 100 & 202 & - & 220 & 1 & 2 \\
\(1_12_06_0\) & - & - & 120 & 111 & 021 & - & 0 & 1 \\
\(1_12_16_1\) & - & - & 012 & 222 & 102 & - & 0 & 1 \\
\(1_03_04_0\) & - & 021 & - & - & 201 & 111 & 0 & 2 \\
\(1_13_04_1\) & - & 011 & - & - & 212 & 002 & 2 & 1 \\
\(1_13_15_1\) & - & 221 & - & 011 & - & 101 & 2 & 2 \\
\(1_03_16_1\) & - & 200 & - & 101 & 110 & - & 2 & 1 \\
\(1_14_05_0\) & - & 102 & 201 & - & - & 222 & 0 & 1 \\
\(1_04_16_0\) & - & 102 & 201 & - & 000 & - & 0 & 2 \\
\(2_03_14_1\) & 011 & - & - & - & 101 & 221 & 2 & 2 \\
\(2_13_14_0\) & 020 & - & - & - & 122 & 110 & 2 & 1 \\
\(2_03_05_1\) & 112 & - & - & 010 & - & 022 & 1 & 1 \\
\(2_13_06_0\) & 201 & - & - & 102 & 222 & - & 0 & 2 \\
\(2_14_15_0\) & 120 & - & 210 & - & - & 000 & 0 & 1 \\
\(2_04_06_1\) & 211 & - & 121 & - & 001 & - & 1 & 2 \\
\(3_05_06_1\) & 222 & 012 & - & 210 & - & - & 0 & 2 \\
\(3_15_06_0\) & 010 & 100 & - & 220 & - & - & 1 & 1 \\
\(4_05_16_0\) & 212 & 221 & 122 & - & - & - & 2 & 1 \\
\(4_15_16_1\) & 000 & 201 & 210 & - & - & - & 0 & 2 \\
\bottomrule
\end{tabular}
\end{table}

\clearpage

\subsection{Initial classes for nine groups}\label{app:9data}
Use the permutations and notation of Section~\ref{sec:9}.
A six-digit entry encodes a triple as three consecutive two-digit
point numbers. Point \(6g+x\) is \((g,x)\).
In Table~\ref{tab:9fixed}, the last seven entries form \(A_{g,a}\).
In Tables~\ref{tab:9moving0} and~\ref{tab:9moving1}, each row lists
\(A_{a,h}\). All entries are literal point triples, so no search
or unspecified choice is needed to reconstruct the frames.
\begin{table}[H]\centering\scriptsize\setlength{\tabcolsep}{2.5pt}
\caption{Initial triples for the twelve frames omitting a fixed group.}\label{tab:9fixed}
\begin{tabular}{rr|r|rrrrrrr}\toprule
\(g\)&\(a\)&\(B_{g,a}\)&\multicolumn{7}{c}{\(A_{g,a}\)}\\\midrule
0 & 0 & 062343 & 122544 & 132037 & 142948 & 183238 & 194649 & 243353 & 313945 \\
0 & 1 & 061425 & 122343 & 131938 & 142444 & 183436 & 254050 & 263552 & 304551 \\
0 & 2 & 061620 & 121931 & 134650 & 142025 & 182435 & 264042 & 303948 & 384749 \\
0 & 3 & 061329 & 122636 & 133541 & 142542 & 183143 & 194050 & 204749 & 243351 \\
0 & 4 & 061947 & 122336 & 132444 & 142226 & 183440 & 254650 & 304548 & 324149 \\
0 & 5 & 061422 & 122225 & 133848 & 143540 & 182633 & 204352 & 243642 & 314450 \\
8 & 0 & 061719 & 003147 & 011341 & 022346 & 122228 & 143237 & 182933 & 243942 \\
8 & 1 & 061725 & 002338 & 011946 & 022730 & 122836 & 132642 & 143440 & 183547 \\
8 & 2 & 061722 & 003444 & 011338 & 022343 & 121925 & 143537 & 182630 & 243645 \\
8 & 3 & 061629 & 002831 & 013045 & 022938 & 121947 & 132743 & 142037 & 183236 \\
8 & 4 & 061419 & 003447 & 011638 & 022046 & 121928 & 143240 & 182930 & 243945 \\
8 & 5 & 061644 & 002033 & 011425 & 021231 & 134144 & 182442 & 193946 & 263540 \\
\bottomrule\end{tabular}\end{table}
\begin{table}[H]\centering\scriptsize\setlength{\tabcolsep}{3pt}
\caption{Initial triples for frames omitting \(G_1\) (part 1 of 2).}\label{tab:9moving0}
\begin{tabular}{rr|rrrrrrr}\toprule \(a\)&\(h\)&\multicolumn{7}{c}{\(A_{a,h}\)}\\\midrule
0 & 0 & 122127 & 133546 & 144050 & 193051 & 203845 & 254752 & 263436 \\
0 & 2 & 003352 & 012043 & 022841 & 183437 & 192450 & 263245 & 364451 \\
0 & 3 & 002734 & 014549 & 021736 & 122643 & 133248 & 254053 & 304144 \\
0 & 4 & 001750 & 012338 & 023247 & 123642 & 131830 & 194352 & 313748 \\
0 & 5 & 002453 & 011721 & 023843 & 122839 & 134551 & 192647 & 203749 \\
0 & 6 & 001435 & 012252 & 022545 & 122047 & 132650 & 182731 & 304648 \\
0 & 7 & 002332 & 011426 & 023751 & 121852 & 133141 & 192739 & 253050 \\
0 & 8 & 003138 & 011347 & 022024 & 122932 & 142137 & 193345 & 253943 \\
\addlinespace
1 & 0 & 123846 & 132949 & 142132 & 192844 & 204051 & 243339 & 314253 \\
1 & 2 & 003151 & 011840 & 022647 & 194553 & 202735 & 253852 & 303943 \\
1 & 3 & 002941 & 011650 & 023544 & 123436 & 142846 & 243048 & 374252 \\
1 & 4 & 002235 & 011437 & 024548 & 122053 & 133046 & 184147 & 313652 \\
1 & 5 & 001848 & 011526 & 023946 & 134052 & 142345 & 192438 & 254450 \\
1 & 6 & 001732 & 012047 & 022952 & 121824 & 134350 & 193148 & 253042 \\
1 & 7 & 002630 & 011722 & 023649 & 122737 & 133251 & 182850 & 203441 \\
1 & 8 & 002028 & 013539 & 021443 & 122240 & 132633 & 183442 & 244144 \\
\addlinespace
2 & 0 & 123942 & 133550 & 142224 & 184349 & 203140 & 254151 & 263344 \\
2 & 2 & 002035 & 013851 & 022944 & 183742 & 192552 & 243036 & 314350 \\
2 & 3 & 002631 & 011548 & 023842 & 132439 & 143543 & 254453 & 304052 \\
2 & 4 & 001333 & 012041 & 024353 & 122245 & 143748 & 183452 & 323947 \\
2 & 5 & 002549 & 012344 & 021741 & 122446 & 131848 & 192937 & 364250 \\
2 & 6 & 001629 & 011853 & 023447 & 124348 & 142033 & 192845 & 243249 \\
2 & 7 & 002441 & 011219 & 023050 & 132851 & 143136 & 182932 & 203752 \\
2 & 8 & 001244 & 012229 & 023240 & 132731 & 142339 & 183046 & 253845 \\
\addlinespace
\bottomrule\end{tabular}\end{table}
\begin{table}[H]\centering\scriptsize\setlength{\tabcolsep}{3pt}
\caption{Initial triples for frames omitting \(G_1\) (part 2 of 2).}\label{tab:9moving1}
\begin{tabular}{rr|rrrrrrr}\toprule \(a\)&\(h\)&\multicolumn{7}{c}{\(A_{a,h}\)}\\\midrule
3 & 0 & 123437 & 132350 & 142945 & 183339 & 192549 & 244143 & 324448 \\
3 & 2 & 002735 & 012140 & 023347 & 192941 & 203448 & 254550 & 364352 \\
3 & 3 & 001630 & 012744 & 024350 & 122538 & 143148 & 263649 & 324045 \\
3 & 4 & 001842 & 011336 & 022334 & 124648 & 143853 & 193544 & 303749 \\
3 & 5 & 002836 & 014147 & 021749 & 122653 & 131846 & 192442 & 203751 \\
3 & 6 & 002251 & 011224 & 022652 & 133142 & 142335 & 184450 & 253046 \\
3 & 7 & 001319 & 013950 & 023048 & 122029 & 142141 & 243152 & 253540 \\
3 & 8 & 003337 & 011545 & 021927 & 132932 & 143646 & 182531 & 203847 \\
\addlinespace
4 & 0 & 123342 & 132446 & 142239 & 182938 & 204450 & 253552 & 313751 \\
4 & 2 & 002739 & 014151 & 023453 & 182543 & 194045 & 203052 & 263547 \\
4 & 3 & 001249 & 014553 & 022531 & 134044 & 142930 & 243241 & 364348 \\
4 & 4 & 001330 & 012042 & 023947 & 121948 & 143438 & 184049 & 324650 \\
4 & 5 & 002336 & 012249 & 022842 & 123851 & 131847 & 142437 & 264350 \\
4 & 6 & 001528 & 013243 & 021830 & 134251 & 142649 & 192753 & 203147 \\
4 & 7 & 001420 & 012648 & 021240 & 133253 & 183136 & 192833 & 243849 \\
4 & 8 & 001824 & 013436 & 021345 & 122226 & 142332 & 254144 & 303743 \\
\addlinespace
5 & 0 & 122931 & 134353 & 143041 & 182445 & 192839 & 203252 & 374748 \\
5 & 2 & 002247 & 013345 & 022740 & 182553 & 203546 & 263851 & 313949 \\
5 & 3 & 004153 & 011327 & 022632 & 123043 & 143651 & 254449 & 314045 \\
5 & 4 & 001450 & 014352 & 021539 & 131834 & 193037 & 204144 & 324248 \\
5 & 5 & 001852 & 014046 & 022451 & 121950 & 132328 & 143947 & 264142 \\
5 & 6 & 002135 & 011220 & 022542 & 133348 & 142646 & 194749 & 243150 \\
5 & 7 & 003148 & 012137 & 021235 & 132636 & 142453 & 193852 & 202833 \\
5 & 8 & 001543 & 011828 & 023036 & 131942 & 142340 & 243438 & 263544 \\
\addlinespace
\bottomrule\end{tabular}\end{table}

\clearpage
\subsection{Data for \AppendixK{11}}\mbox{}\par\nobreak

\begin{table}[H]\centering\small
\caption{Initial holey parallel classes for the frame of type $2^{10}$.}\label{tab:11:base}
\begin{tabular}{clll}\toprule
$h$ & \multicolumn{3}{c}{Blocks outside $G_0\cup G_h$}\\\midrule
$1$ & $\{2_0,6_0,9_1\}$ & $\{2_1,3_0,5_0\}$ & $\{3_1,5_1,10_0\}$ \\
 & $\{4_0,7_1,8_0\}$ & $\{4_1,9_0,10_1\}$ & $\{6_1,7_0,8_1\}$ \\
$2$ & $\{1_0,3_1,7_0\}$ & $\{1_1,3_0,9_0\}$ & $\{4_0,8_1,10_0\}$ \\
 & $\{4_1,5_1,6_1\}$ & $\{5_0,6_0,8_0\}$ & $\{7_1,9_1,10_1\}$ \\
\bottomrule\end{tabular}\end{table}

\subsection{Data for \AppendixK{12}}\mbox{}\par\nobreak

\begin{table}[H]
\centering\small
\caption{Initial holey parallel classes for \(\mathcal F_0\) and \(\mathcal F_1\).}
\label{tab:12:classes}
\begin{tabular}{cc|cc}
\toprule
Step \(d\)&Binary word&\((x,u)\) for \(c=0\)&\((x,u)\) for \(c=1\)\\
\midrule
\(1\)&\(000\)&\((2,0)\)&\((4,2)\)\\
\(1\)&\(011\)&\((6,0)\)&\((3,2)\)\\
\(1\)&\(101\)&\((6,2)\)&\((7,0)\)\\
\(1\)&\(110\)&\((9,0)\)&\((8,1)\)\\
\(3\)&\(000\)&\((2,1)\)&\((10,0)\)\\
\(3\)&\(011\)&\((10,1)\)&\((1,0)\)\\
\(3\)&\(101\)&\((7,1)\)&\((10,1)\)\\
\(3\)&\(110\)&\((5,2)\)&\((6,2)\)\\
\(4\)&\(000\)&\((6,0)\)&\((1,2)\)\\
\(4\)&\(011\)&\((8,2)\)&\((1,1)\)\\
\(4\)&\(101\)&\((8,0)\)&\((2,1)\)\\
\(4\)&\(110\)&\((2,2)\)&\((2,2)\)\\
\(5\)&\(000\)&\((9,0)\)&\((1,1)\)\\
\(5\)&\(011\)&\((1,0)\)&\((8,0)\)\\
\(5\)&\(101\)&\((9,2)\)&\((10,2)\)\\
\(5\)&\(110\)&\((3,0)\)&\((10,1)\)\\
\(9\)&\(000\)&\((3,0)\)&\((6,0)\)\\
\(9\)&\(011\)&\((7,2)\)&\((1,2)\)\\
\(9\)&\(101\)&\((1,0)\)&\((1,0)\)\\
\(9\)&\(110\)&\((6,1)\)&\((7,0)\)\\
\bottomrule
\end{tabular}
\end{table}

\clearpage
\subsection{Data for \AppendixK{13}}\mbox{}\par\nobreak

Decode the entries as in Section~\ref{sec:binary-13}.
For example, $321$ in row 1 at $j=d=0$ puts labels $(1,1,1)$
on $9(1_0,2_0,8_0)$ in the class with hole 4.

\begin{table}[H]\centering
\caption{Multiplier orbit representatives of \(\mathcal C\), with their values of \(\tau\) and \(s\).}\label{tab:13:coarse}
\begin{tabular}{ccc@{\qquad}ccc}\toprule
\(T\)&\(\tau\)&\(s\)&\(T\)&\(\tau\)&\(s\)\\\midrule
\(1_{0}\ 2_{0}\ 8_{0}\) & 0 & 0 & \(1_{1}\ 6_{1}\ 10_{0}\) & 0 & 1 \\
\(1_{0}\ 2_{1}\ 4_{0}\) & 2 & 0 & \(1_{1}\ 7_{1}\ 12_{0}\) & 2 & 0 \\
\(1_{0}\ 3_{0}\ 10_{0}\) & 0 & 1 & \(1_{1}\ 10_{1}\ 11_{0}\) & 2 & 0 \\
\(1_{0}\ 3_{1}\ 11_{0}\) & 2 & 0 & \(2_{0}\ 4_{1}\ 6_{1}\) & 2 & 0 \\
\(1_{0}\ 4_{1}\ 12_{1}\) & 1 & 0 & \(2_{0}\ 5_{0}\ 12_{0}\) & 1 & 0 \\
\(1_{0}\ 5_{0}\ 6_{1}\) & 1 & 2 & \(2_{0}\ 7_{0}\ 12_{1}\) & 1 & 0 \\
\(1_{0}\ 5_{1}\ 7_{0}\) & 1 & 0 & \(2_{0}\ 8_{1}\ 10_{1}\) & 1 & 0 \\
\(1_{0}\ 6_{0}\ 7_{1}\) & 2 & 0 & \(2_{1}\ 4_{1}\ 7_{1}\) & 0 & 1 \\
\(1_{0}\ 8_{1}\ 11_{1}\) & 0 & 0 & \(2_{1}\ 5_{1}\ 6_{1}\) & 2 & 0 \\
\(1_{0}\ 9_{1}\ 10_{1}\) & 0 & 0 & \(2_{1}\ 7_{0}\ 10_{0}\) & 0 & 2 \\
\(1_{1}\ 2_{0}\ 4_{0}\) & 2 & 0 & \(2_{1}\ 8_{1}\ 11_{0}\) & 0 & 2 \\
\(1_{1}\ 2_{1}\ 12_{1}\) & 2 & 0 & \(4_{0}\ 7_{0}\ 8_{1}\) & 2 & 2 \\
\(1_{1}\ 3_{1}\ 9_{1}\) & 2 & 0 & \(4_{0}\ 7_{1}\ 10_{1}\) & 2 & 0 \\
\(1_{1}\ 5_{0}\ 11_{1}\) & 2 & 0 & \(4_{0}\ 10_{0}\ 12_{0}\) & 1 & 0 \\
\(1_{1}\ 5_{1}\ 8_{1}\) & 0 & 2 & \(4_{0}\ 11_{0}\ 12_{1}\) & 1 & 0 \\
\(1_{1}\ 6_{0}\ 7_{0}\) & 0 & 0 & \(7_{0}\ 8_{0}\ 11_{0}\) & 1 & 0 \\
\bottomrule\end{tabular}\end{table}

\begin{table}[H]\centering\small
\caption{Ternary coordinates for the resolutions on thirteen groups. Number the triples of Table~\ref{tab:13:coarse} down the left column first.}
\label{tab:13:classcoords}
\begin{tabular}{@{}rccc@{\quad}ccc@{\quad}ccc@{}}\toprule
&\multicolumn{3}{c}{\(j=0\)}&\multicolumn{3}{c}{\(j=1\)}&\multicolumn{3}{c}{\(j=2\)}\\
Row & \(d=0\) & \(d=1\) & \(d=2\) & \(d=0\) & \(d=1\) & \(d=2\) & \(d=0\) & \(d=1\) & \(d=2\) \\\midrule
1 & 321 & 222 & 302 & 321 & 300 & 222 & 300 & 322 & 221 \\
2 & 312 & 401 & 112 & 401 & 110 & 310 & 110 & 400 & 312 \\
3 & 411 & 200 & 420 & 411 & 200 & 420 & 410 & 421 & 201 \\
4 & 110 & 202 & 300 & 201 & 301 & 112 & 112 & 301 & 200 \\
5 & 220 & 201 & 210 & 212 & 220 & 202 & 220 & 202 & 212 \\
6 & 322 & 410 & 122 & 120 & 410 & 320 & 412 & 320 & 120 \\
\bottomrule
\end{tabular}
\end{table}

\clearpage

\subsection{Initial classes for fifteen groups}\label{app:t5data}
Use Section~\ref{sec:threepart-15} and the common decoding
of Section~\ref{sec:threepart-method}. For example, the first
entry under $B(0)$ denotes $\{A_1,C_{19},C_{25}\}$.

\begin{table}[H]
\centering\scriptsize\setlength{\tabcolsep}{3pt}
\caption{Initial holey parallel classes for fifteen groups.}\label{tab:15:classes}
\begin{tabular}{r@{\quad}rrrrr@{\quad}rrrrr}
\toprule
\(a\)&\(B(0)\)&\(B(1)\)&\(B(2)\)&\(B(3)\)&\(B(4)\)&
\(C(0)\)&\(C(1)\)&\(C(2)\)&\(C(3)\)&\(C(4)\)\\
\midrule
1 & 4955 & 2329 & 2026 & 5258 & 5056 & 0107 & 0405 & 3334 & 1218 & 5157 \\
2 & 1619 & 3841 & 3033 & 0407 & 3437 & 5659 & 1013 & 1215 & 5255 & 1821 \\
3 & 2448 & 1557 & 2349 & 2250 & 1755 & 1032 & 2943 & 0636 & 0834 & 1131 \\
4 & 2357 & 0842 & 0941 & 2555 & 0149 & 2654 & 2258 & 2753 & 0446 & 0050 \\
6 & 2754 & 0249 & 0546 & 1437 & 2031 & 0843 & 1635 & 0150 & 0942 & 1338 \\
7 & 0607 & 1213 & 3458 & 3357 & 3536 & 5152 & 3940 & 1819 & 1521 & 0410 \\
8 & 3336 & 3740 & 3259 & 3538 & 2326 & 3134 & 2124 & 2528 & 0027 & 1922 \\
\bottomrule
\end{tabular}
\end{table}
\subsection{Data for \AppendixK{16}}\mbox{}\par\nobreak

\begin{table}[H]
\small\centering
\caption{Orbit representatives in three holey parallel classes of \(\mathcal F_0\) on the fifteen nonzero elements of \(\F_{16}\). The notation \(x_{bu}\) denotes \((x,b,u)\).}\label{tab:16:G0}
\begin{tabular}{c@{\qquad}c@{\qquad}c}
\toprule
Hole \(1\) & Hole \(2\) & Hole \(4\) \\
\midrule
\(2_{00}\quad 5_{11}\quad 7_{12}\) & \(1_{01}\quad 8_{12}\quad 9_{11}\) & \(1_{00}\quad 6_{10}\quad 7_{10}\) \\
\(2_{01}\quad 4_{00}\quad 6_{00}\) & \(1_{10}\quad 8_{11}\quad 9_{00}\) & \(1_{01}\quad 10_{02}\quad 11_{01}\) \\
\(2_{10}\quad 4_{12}\quad 6_{02}\) & \(1_{11}\quad 6_{11}\quad 7_{01}\) & \(1_{02}\quad 2_{01}\quad 3_{00}\) \\
\(7_{01}\quad 14_{02}\quad 9_{01}\) & \(1_{12}\quad 8_{02}\quad 9_{10}\) & \(1_{10}\quad 6_{01}\quad 7_{12}\) \\
\(7_{02}\quad 4_{02}\quad 3_{02}\) & \(3_{01}\quad 6_{12}\quad 5_{11}\) & \(1_{12}\quad 10_{10}\quad 11_{02}\) \\
\(8_{00}\quad 3_{12}\quad 11_{11}\) & \(3_{12}\quad 14_{01}\quad 13_{10}\) & \(2_{12}\quad 5_{12}\quad 7_{02}\) \\
\(8_{01}\quad 15_{00}\quad 7_{00}\) & \(7_{02}\quad 4_{11}\quad 3_{10}\) & \(3_{10}\quad 14_{00}\quad 13_{10}\) \\
\bottomrule
\end{tabular}
\end{table}

\clearpage
\subsection{Initial classes for eighteen groups and common notation}\label{app:t6data}
The headers $B_g,C_g$ indicate holes $B(g),C(g)$.
Use Sections~\ref{sec:threepart-18} and~\ref{sec:threepart-36}
and the decoding in Section~\ref{sec:threepart-method}.
For example, \texttt{4663} in the first row of
Table~\ref{tab:even18} denotes $\{A_1,C_{10},C_{27}\}$.

\begin{table}[H]\centering
\caption{Parameters for the partitions of \(B\cup C\).}\label{tab:evencenter}
\begin{tabular}{ccc@{\qquad}ccc@{\qquad}ccc}\toprule
\multicolumn{3}{c}{\(t=6\)}&\multicolumn{6}{c}{\(t=12\)}\\
\(p\)&\(\alpha\)&\(\beta\)&\(p\)&\(\alpha\)&\(\beta\)&\(p\)&\(\alpha\)&\(\beta\)\\\midrule
1&15&18&1&13&64&10&6&33\\
2&27&24&2&1&22&11&56&59\\
4&1&4&4&9&60&13&21&66\\
5&29&26&5&22&34&14&18&36\\
7&35&11&7&42&33&16&26&17\\
&&&8&10&70&&&\\
\bottomrule\end{tabular}\end{table}

\begin{table}[H]\centering\scriptsize\setlength{\tabcolsep}{4pt}
\caption{Initial classes for eighteen groups.}\label{tab:even18}
\begin{tabular}{r@{\quad}rrrr}\toprule
\(a\)&\(B_{0}\)&\(B_{1}\)&\(C_{0}\)&\(C_{1}\)\\\midrule
1&4663&0423&1433&5269\\
2&3142&1855&0037&1360\\
3&2262&3252&2757&2163\\
4&3641&1621&3843&0611\\
5&5261&5867&0918&0431\\
7&2171&0353&0650&1640\\
8&0148&1570&0247&2065\\
9&2853&3447&0540&2358\\
10&4069&0029&1522&5966\\
11&3750&2033&0326&5164\\
13&3954&3657&2035&0122\\
14&2629&4043&4649&2427\\
15&0957&0264&1155&2838\\
16&1751&0860&2345&1454\\
17&1033&4861&0831&3962\\
19&3449&0542&3251&3548\\
20&1920&3738&6768&2930\\
21&4570&1122&3964&0025\\
22&6568&6366&2528&1518\\
23&5566&2435&4152&0934\\
25&0825&5069&4463&0726\\
26&6067&1017&1219&5057\\
27&1435&4162&0116&4768\\
28&0405&2627&5859&4445\\
29&2356&3049&1762&0871\\
31&1559&2846&2153&0236\\
32&0343&1468&1369&1270\\
33&1647&0954&0756&1053\\
34&2732&5156&2934&4146\\
35&0211&4471&6170&0532\\
\midrule
\(*\)&074464&064565&042471&031956\\
\(*\)&133858&123959&103065&173342\\
\bottomrule\end{tabular}\end{table}

\clearpage
\subsection{Data for \AppendixK{19}}\label{app:19}
Use the decoding and multiplier order specified in
Section~\ref{sec:binary-19}.

\begin{table}[H]\centering\small
\caption{Binary orbit representatives and ternary sums for $k=19$.
The coefficient words contain one entry for each distinct $H$-image.}
\label{tab:19:binary}
\begin{tabular}{r c r c c c@{\qquad}r c r c c c}\toprule
Row&$T$&Length&$\tau$&$s$&Coefficients&Row&$T$&Length&$\tau$&$s$&Coefficients\\\midrule
1 & 020407 & 3 & 2 & 2 & 222 & 37 & 041324 & 3 & 2 & 2 & 122 \\
2 & 020519 & 3 & 2 & 2 & 121 & 38 & 041834 & 3 & 2 & 2 & 122 \\
3 & 020624 & 3 & 1 & 0 & 211 & 39 & 041926 & 3 & 1 & 1 & 212 \\
4 & 020834 & 3 & 1 & 2 & 221 & 40 & 042025 & 3 & 2 & 2 & 222 \\
5 & 020931 & 3 & 2 & 0 & 121 & 41 & 043033 & 3 & 2 & 1 & 112 \\
6 & 021016 & 3 & 2 & 2 & 212 & 42 & 043137 & 3 & 2 & 0 & 212 \\
7 & 021120 & 3 & 1 & 0 & 211 & 43 & 043536 & 3 & 1 & 0 & 112 \\
\bottomrule\end{tabular}\end{table}

\begin{table}[H]\centering\small
\caption{The point function $f(x,b)$ for nineteen groups.}\label{tab:19:shift}
\begin{tabular}{crrrrrrrrrrrrrrrrrr}\toprule
$x$ & 1 & 2 & 3 & 4 & 5 & 6 & 7 & 8 & 9 & 10 & 11 & 12 & 13 & 14 & 15 & 16 & 17 & 18 \\
\midrule
$f(x,0)$ & 0 & 1 & 2 & 0 & 1 & 1 & 1 & 2 & 1 & 2 & 0 & 0 & 2 & 1 & 1 & 1 & 0 & 0 \\
$f(x,1)$ & 1 & 1 & 2 & 0 & 0 & 1 & 0 & 0 & 1 & 0 & 0 & 0 & 0 & 1 & 1 & 1 & 0 & 0 \\
\bottomrule\end{tabular}\end{table}
\begin{table}[H]\centering\small
\caption{Initial classes omitting group 1 for the three frames on nineteen groups.}\label{tab:19:class1}
\begin{tabular}{c c c c@{\qquad}c c c c}\toprule
$T$&$j=0$&$j=1$&$j=2$&$T$&$j=0$&$j=1$&$j=2$\\\midrule
041027 & 202 & 102 & 020 & 111434 & 110 & 011 & 212 \\
041324 & 011 & 001 & 201 & 111629 & 022 & 110 & 000 \\
043536 & 112 & 202 & 121 & 122933 & 010 & 120 & 122 \\
050815 & 122 & 200 & 110 & 132227 & 020 & 200 & 221 \\
051234 & 011 & 122 & 020 & 132830 & 220 & 101 & 120 \\
051631 & 211 & 022 & 211 & 141921 & 221 & 002 & 212 \\
060920 & 022 & 020 & 012 & 142737 & 010 & 212 & 021 \\
061126 & 122 & 120 & 211 & 151736 & 121 & 111 & 122 \\
062134 & 202 & 210 & 101 & 151831 & 022 & 211 & 202 \\
070922 & 200 & 112 & 120 & 171922 & 001 & 211 & 001 \\
071923 & 011 & 222 & 022 & 182033 & 112 & 011 & 210 \\
072530 & 122 & 010 & 201 & 202835 & 002 & 222 & 001 \\
081225 & 121 & 100 & 001 & 232437 & 202 & 021 & 002 \\
081718 & 010 & 202 & 211 & 242632 & 202 & 011 & 222 \\
091628 & 101 & 001 & 021 & 253335 & 010 & 221 & 210 \\
102137 & 221 & 200 & 110 & 263136 & 100 & 200 & 000 \\
102332 & 100 & 112 & 010 & 293032 & 011 & 120 & 121 \\
\bottomrule\end{tabular}\end{table}
\begin{table}[H]\centering\small
\caption{Initial classes omitting group 2 for the three frames on nineteen groups.}\label{tab:19:class2}
\begin{tabular}{c c c c@{\qquad}c c c c}\toprule
$T$&$j=0$&$j=1$&$j=2$&$T$&$j=0$&$j=1$&$j=2$\\\midrule
021120 & 121 & 220 & 202 & 113337 & 112 & 002 & 111 \\
021721 & 022 & 020 & 102 & 121527 & 010 & 022 & 202 \\
022526 & 200 & 110 & 020 & 122933 & 220 & 222 & 020 \\
030926 & 202 & 102 & 212 & 131429 & 101 & 211 & 021 \\
031030 & 121 & 222 & 002 & 132534 & 022 & 121 & 100 \\
032436 & 020 & 020 & 122 & 133133 & 202 & 011 & 222 \\
060832 & 200 & 211 & 111 & 142335 & 100 & 010 & 121 \\
061035 & 011 & 001 & 012 & 142737 & 220 & 200 & 000 \\
061727 & 101 & 101 & 221 & 151624 & 011 & 110 & 110 \\
071121 & 100 & 112 & 220 & 151930 & 220 & 000 & 200 \\
071832 & 212 & 212 & 002 & 161822 & 020 & 021 & 220 \\
071923 & 002 & 012 & 121 & 163034 & 220 & 212 & 012 \\
081225 & 211 & 010 & 211 & 172628 & 110 & 112 & 111 \\
082331 & 112 & 202 & 001 & 192934 & 101 & 200 & 101 \\
091824 & 200 & 101 & 011 & 202237 & 221 & 101 & 122 \\
092135 & 112 & 212 & 210 & 222836 & 112 & 211 & 100 \\
102036 & 001 & 122 & 201 & 283132 & 211 & 000 & 200 \\
\bottomrule\end{tabular}\end{table}
\begin{table}[H]\centering\small
\caption{Initial classes omitting group 4 for the three frames on nineteen groups.}\label{tab:19:class4}
\begin{tabular}{c c c c@{\qquad}c c c c}\toprule
$T$&$j=0$&$j=1$&$j=2$&$T$&$j=0$&$j=1$&$j=2$\\\midrule
020624 & 022 & 121 & 220 & 113337 & 202 & 200 & 120 \\
021016 & 221 & 001 & 000 & 121724 & 101 & 200 & 122 \\
021236 & 122 & 210 & 121 & 132126 & 002 & 102 & 001 \\
030429 & 100 & 021 & 110 & 132534 & 202 & 022 & 202 \\
030712 & 200 & 200 & 020 & 132830 & 100 & 221 & 111 \\
031935 & 001 & 100 & 202 & 151930 & 022 & 120 & 110 \\
041132 & 212 & 001 & 000 & 152226 & 220 & 010 & 202 \\
041723 & 112 & 112 & 202 & 153537 & 100 & 222 & 011 \\
050623 & 211 & 111 & 110 & 162132 & 220 & 012 & 212 \\
051428 & 002 & 001 & 222 & 172529 & 221 & 212 & 122 \\
052733 & 112 & 211 & 001 & 182536 & 011 & 002 & 110 \\
061633 & 001 & 022 & 010 & 182630 & 211 & 112 & 202 \\
072034 & 110 & 111 & 001 & 192031 & 122 & 102 & 211 \\
072427 & 202 & 220 & 112 & 202237 & 011 & 221 & 212 \\
101418 & 121 & 222 & 110 & 212731 & 101 & 221 & 212 \\
102332 & 001 & 100 & 211 & 222836 & 010 & 001 & 202 \\
111434 & 011 & 110 & 200 & 293135 & 202 & 001 & 100 \\
\bottomrule\end{tabular}\end{table}
\begin{table}[H]\centering\small
\caption{Initial classes omitting group 5 for the three frames on nineteen groups.}\label{tab:19:class5}
\begin{tabular}{c c c c@{\qquad}c c c c}\toprule
$T$&$j=0$&$j=1$&$j=2$&$T$&$j=0$&$j=1$&$j=2$\\\midrule
020407 & 011 & 220 & 021 & 081424 & 110 & 000 & 220 \\
021533 & 121 & 022 & 220 & 082133 & 202 & 220 & 001 \\
023235 & 200 & 122 & 101 & 091319 & 011 & 011 & 011 \\
031523 & 211 & 010 & 100 & 122030 & 202 & 211 & 022 \\
032436 & 110 & 122 & 020 & 131429 & 200 & 220 & 000 \\
032837 & 001 & 202 & 211 & 151831 & 001 & 001 & 100 \\
040912 & 020 & 020 & 122 & 162027 & 220 & 200 & 201 \\
041834 & 212 & 112 & 012 & 162132 & 121 & 111 & 011 \\
050932 & 212 & 110 & 212 & 171922 & 121 & 202 & 022 \\
052122 & 112 & 001 & 121 & 172529 & 011 & 011 & 221 \\
052537 & 002 & 200 & 002 & 173134 & 221 & 101 & 110 \\
061214 & 212 & 011 & 011 & 182735 & 211 & 211 & 202 \\
062229 & 002 & 202 & 102 & 192433 & 020 & 211 & 012 \\
063037 & 110 & 121 & 210 & 202835 & 122 & 210 & 100 \\
071626 & 202 & 102 & 011 & 232634 & 010 & 210 & 221 \\
072530 & 020 & 220 & 210 & 232728 & 221 & 122 & 122 \\
081336 & 002 & 101 & 122 & 263136 & 001 & 020 & 021 \\
\bottomrule\end{tabular}\end{table}
\begin{table}[H]\centering\small
\caption{Initial classes omitting group 8 for the three frames on nineteen groups.}\label{tab:19:class8}
\begin{tabular}{c c c c@{\qquad}c c c c}\toprule
$T$&$j=0$&$j=1$&$j=2$&$T$&$j=0$&$j=1$&$j=2$\\\midrule
021120 & 220 & 010 & 220 & 082026 & 010 & 010 & 220 \\
021422 & 112 & 112 & 100 & 092333 & 022 & 211 & 121 \\
021533 & 001 & 220 & 022 & 093437 & 200 & 100 & 012 \\
030429 & 121 & 201 & 212 & 101418 & 001 & 201 & 122 \\
030513 & 002 & 102 & 100 & 102431 & 121 & 021 & 011 \\
032837 & 202 & 001 & 010 & 111927 & 010 & 200 & 120 \\
042025 & 020 & 220 & 012 & 121527 & 211 & 001 & 211 \\
043137 & 101 & 122 & 221 & 122123 & 100 & 100 & 121 \\
050932 & 110 & 200 & 221 & 122635 & 022 & 212 & 012 \\
053036 & 202 & 102 & 110 & 132534 & 112 & 112 & 112 \\
061035 & 020 & 211 & 021 & 152226 & 211 & 112 & 022 \\
061318 & 200 & 002 & 221 & 192433 & 200 & 112 & 000 \\
061936 & 101 & 121 & 111 & 212528 & 221 & 122 & 002 \\
070835 & 121 & 120 & 110 & 212936 & 100 & 220 & 112 \\
071431 & 022 & 220 & 010 & 222434 & 011 & 001 & 120 \\
071832 & 221 & 002 & 200 & 232728 & 122 & 221 & 020 \\
081130 & 112 & 101 & 000 & 293032 & 212 & 021 & 022 \\
\bottomrule\end{tabular}\end{table}
\begin{table}[H]\centering\small
\caption{Initial classes omitting group 10 for the three frames on nineteen groups.}\label{tab:19:class10}
\begin{tabular}{c c c c@{\qquad}c c c c}\toprule
$T$&$j=0$&$j=1$&$j=2$&$T$&$j=0$&$j=1$&$j=2$\\\midrule
020931 & 101 & 011 & 122 & 101228 & 011 & 010 & 201 \\
021828 & 002 & 212 & 212 & 101418 & 211 & 210 & 020 \\
022729 & 202 & 112 & 001 & 101925 & 122 & 112 & 120 \\
030631 & 110 & 110 & 101 & 111315 & 112 & 100 & 022 \\
030712 & 002 & 002 & 002 & 111629 & 001 & 200 & 120 \\
033234 & 211 & 211 & 220 & 112325 & 220 & 021 & 221 \\
040628 & 220 & 121 & 010 & 131732 & 020 & 220 & 000 \\
040822 & 002 & 002 & 221 & 142633 & 211 & 211 & 100 \\
040912 & 110 & 200 & 101 & 143236 & 020 & 022 & 012 \\
050729 & 020 & 221 & 212 & 152226 & 010 & 100 & 001 \\
052435 & 121 & 020 & 012 & 153537 & 121 & 210 & 101 \\
053036 & 211 & 111 & 101 & 171922 & 100 & 001 & 202 \\
061633 & 022 & 010 & 211 & 173134 & 020 & 122 & 101 \\
072530 & 110 & 100 & 222 & 182735 & 220 & 202 & 211 \\
081336 & 122 & 110 & 110 & 192433 & 110 & 202 & 102 \\
081637 & 212 & 221 & 002 & 232437 & 100 & 012 & 020 \\
092730 & 212 & 222 & 121 & 232634 & 022 & 120 & 122 \\
\bottomrule\end{tabular}\end{table}

\clearpage
\subsection{Resolution data for twenty-four groups}
For Lemma~\ref{lem:24:resolution}, code a point with coordinates
\((i,u)\) in \(Q_h\) by \(30+36h+6i+u\).
In Table~\ref{tab:24:mixed}, the entry in row \(a\) gives one
endpoint of the edge of \(F_a\). Take its partner in the same copy
and adjoin label \(a\). For example, the entry \(127\) for
\((c,e,a)=(0,0,0)\) represents \(\{0,127,133\}\).
Each entry \(x,y\) in Table~\ref{tab:24:outer} gives the two
coordinate codes on \(Q_0,Q_1\). The coordinate in \(Q_2\) is
\((c,0)-x-y\) in \(Q\). The column index \(e\) is the hole in
\(Q_0\).

\begin{table}[H]
\centering\small
\caption{One endpoint for each of the thirty matching edges in each initial class}\label{tab:24:mixed}
\begin{tabular}{c@{\quad}rr@{\quad}rr@{\quad}rr}
\toprule
&\multicolumn{2}{c}{$c=0$}&\multicolumn{2}{c}{$c=1$}&\multicolumn{2}{c}{$c=2$}\\
\cmidrule(lr){2-3}\cmidrule(lr){4-5}\cmidrule(lr){6-7}
$a$&$e=0$&$e=1$&$e=0$&$e=1$&$e=0$&$e=1$\\
\midrule
0&127&92&43&82&107&54\\
1&93&58&44&127&46&131\\
2&116&59&67&130&68&103\\
3&70&57&131&68&59&126\\
4&44&103&68&79&55&116\\
5&79&126&56&81&43&78\\
6&88&121&70&109&123&76\\
7&51&71&52&51&85&67\\
8&49&30&107&108&72&51\\
9&104&107&113&50&108&109\\
\addlinespace[2pt]
10&74&31&74&31&66&53\\
11&37&105&66&69&51&31\\
12&105&73&105&45&112&115\\
13&76&118&117&80&45&74\\
14&81&35&81&35&118&32\\
15&109&46&83&102&106&107\\
16&71&106&109&105&74&66\\
17&114&117&46&76&114&83\\
18&120&104&102&85&110&49\\
19&110&77&71&124&84&87\\
\addlinespace[2pt]
20&66&67&108&103&105&75\\
21&113&69&50&87&67&124\\
22&108&66&85&106&77&85\\
23&38&84&41&84&120&34\\
24&67&44&112&118&83&106\\
25&46&68&77&47&81&46\\
26&40&75&118&110&40&71\\
27&119&111&115&71&69&77\\
28&77&110&76&34&104&113\\
29&39&76&47&42&47&114\\
\bottomrule
\end{tabular}
\end{table}

\begin{table}[H]
\centering\small
\caption{Coordinates in the first two copies for the remaining fourteen triples of each initial class}\label{tab:24:outer}
\begin{tabular}{c@{\quad}cc@{\quad}cc@{\quad}cc}
\toprule
&\multicolumn{2}{c}{$c=0$}&\multicolumn{2}{c}{$c=1$}&\multicolumn{2}{c}{$c=2$}\\
\cmidrule(lr){2-3}\cmidrule(lr){4-5}\cmidrule(lr){6-7}
Row&$e=0$&$e=1$&$e=0$&$e=1$&$e=0$&$e=1$\\
\midrule
1&$6,23$&$2,27$&$6,25$&$0,25$&$6,25$&$0,6$\\
2&$11,33$&$3,22$&$7,3$&$2,0$&$7,22$&$3,7$\\
3&$13,20$&$4,8$&$8,20$&$3,12$&$8,13$&$5,32$\\
4&$15,26$&$12,13$&$9,21$&$13,4$&$9,29$&$12,4$\\
5&$17,6$&$13,29$&$10,13$&$14,8$&$11,12$&$13,14$\\
6&$23,31$&$15,20$&$12,27$&$16,29$&$12,33$&$14,25$\\
7&$24,3$&$17,4$&$15,32$&$18,28$&$14,4$&$15,3$\\
8&$26,17$&$18,6$&$18,7$&$22,6$&$19,5$&$18,26$\\
9&$29,32$&$20,30$&$23,23$&$23,1$&$22,21$&$20,13$\\
10&$30,2$&$21,15$&$24,30$&$25,32$&$24,23$&$25,31$\\
11&$31,14$&$22,16$&$25,28$&$26,7$&$27,7$&$26,2$\\
12&$32,30$&$23,28$&$30,14$&$31,24$&$30,28$&$28,15$\\
13&$33,9$&$24,33$&$32,33$&$32,17$&$31,9$&$33,18$\\
14&$34,24$&$26,21$&$33,24$&$34,9$&$33,20$&$34,24$\\
\bottomrule
\end{tabular}
\end{table}

\subsection{Data for \AppendixK{27}}\label{app:t9data}
The columns $H_1,\ldots,H_6$ correspond, in order, to
holes $B(0),B(1),B(2),\allowbreak C(0),C(1),C(2)$.
Use Sections~\ref{sec:threepart-method} and~\ref{sec:threepart-27}.
\begin{table}[H]\centering\scriptsize\setlength{\tabcolsep}{2pt}
\caption{Partners of \(A_x\) in the six initial classes for twenty-seven groups.}\label{tab:27partners}
\begin{tabular}{r|rrrrrr@{\qquad}r|rrrrrr}\toprule
\(x\)&\(H_1\)&\(H_2\)&\(H_3\)&\(H_4\)&\(H_5\)&\(H_6\)&\(x\)&\(H_1\)&\(H_2\)&\(H_3\)&\(H_4\)&\(H_5\)&\(H_6\)\\\midrule
1 & 058059 & 033034 & 056057 & 029030 & 013014 & 096097 & 28 & 014075 & 048095 & 001088 & 028061 & 003086 & 041102 \\
2 & 053104 & 003100 & 028075 & 050107 & 049054 & 042061 & 29 & 069090 & 011044 & 079100 & 004025 & 018039 & 077098 \\
3 & 068100 & 087090 & 024027 & 013035 & 002034 & 059091 & 30 & 061098 & 018035 & 007044 & 070087 & 072089 & 010027 \\
4 & 025042 & 002039 & 085102 & 071088 & 062099 & 023040 & 31 & 033089 & 006062 & 049073 & 046076 & 038084 & 053069 \\
5 & 007028 & 020053 & 061094 & 084105 & 056077 & 015036 & 32 & 092107 & 088103 & 090105 & 032047 & 006021 & 034049 \\
6 & 039066 & 038067 & 016089 & 041064 & 037068 & 000105 & 33 & 043065 & 023085 & 048060 & 051057 & 032076 & 028080 \\
7 & 019055 & 024104 & 015059 & 022106 & 053075 & 008066 & 34 & 032081 & 017096 & 010103 & 015098 & 012101 & 001058 \\
\bottomrule\end{tabular}\end{table}
The two additional blocks of each class, encoded as three
three-digit point numbers in \(B\cup C\), are
\[\begin{array}{c|cc}
H_1&005029057&016046070\\
H_2&021059083&026054078\\
H_3&008032054&012036104\\
H_4&007073097&012068092\\
H_5&001025061&009033107\\
H_6&005075099&052082106\\
\end{array}\]

\subsection{Data for \AppendixK{28}}\mbox{}\par\nobreak

\begin{table}[H]
\footnotesize\centering
\caption{Orbit representatives in three holey parallel classes of \(\mathcal F_0\). The notation \(x_0x_1x_2{}_{bu}\) denotes \(((x_0,x_1,x_2),b,u)\).}\label{tab:28:F0}
\begin{tabular}{c@{\qquad}c@{\qquad}c}
\toprule
\(\lambda=0\) & \(\lambda=1\) & \(\lambda=2\) \\
\midrule
\(001_{00}\quad 011_{12}\quad 021_{10}\) & \(000_{00}\quad 122_{10}\quad 211_{11}\) & \(000_{00}\quad 121_{10}\quad 212_{11}\) \\
\(001_{01}\quad 121_{02}\quad 211_{02}\) & \(000_{01}\quad 101_{10}\quad 202_{12}\) & \(000_{01}\quad 121_{00}\quad 212_{00}\) \\
\(001_{02}\quad 011_{00}\quad 021_{00}\) & \(000_{02}\quad 012_{01}\quad 021_{02}\) & \(000_{02}\quad 122_{10}\quad 211_{12}\) \\
\(001_{10}\quad 100_{10}\quad 202_{00}\) & \(000_{10}\quad 122_{02}\quad 211_{12}\) & \(000_{10}\quad 122_{00}\quad 211_{11}\) \\
\(001_{11}\quad 122_{00}\quad 210_{10}\) & \(000_{11}\quad 010_{11}\quad 020_{00}\) & \(000_{11}\quad 012_{10}\quad 021_{01}\) \\
\(001_{12}\quad 102_{02}\quad 200_{12}\) & \(000_{12}\quad 001_{10}\quad 002_{02}\) & \(000_{12}\quad 111_{10}\quad 222_{01}\) \\
\(002_{00}\quad 111_{12}\quad 220_{12}\) & \(001_{00}\quad 012_{11}\quad 020_{11}\) & \(001_{00}\quad 101_{02}\quad 201_{01}\) \\
\bottomrule
\end{tabular}
\end{table}

\clearpage

\subsection{Data for \AppendixK{31}}\label{app:31}
Use the decoding and multiplier order specified in
Section~\ref{sec:binary-31}.

\begin{table}[H]\centering\small
\caption{Binary orbit representatives and ternary sums for $k=31$.
The last column lists the nonzero coefficients for the distinct
$H$-images.}\label{tab:31:binary}
\begin{tabular}{r c r c c c}\toprule
Row & $T$ & Orbit length & $\tau$ & $s$ & Coefficients\\\midrule
1 & 020422 & 15 & 2 & 0 & 221221221221221 \\
2 & 020516 & 15 & 1 & 1 & 112112112112112 \\
3 & 020612 & 15 & 1 & 0 & 211211211211211 \\
4 & 020756 & 15 & 2 & 0 & 122122122122122 \\
5 & 020936 & 15 & 1 & 0 & 211211211211211 \\
6 & 021050 & 5 & 2 & 0 & 22222 \\
7 & 021139 & 15 & 0 & 2 & 221221221221221 \\
8 & 021330 & 15 & 1 & 0 & 211211211211211 \\
9 & 021453 & 15 & 1 & 2 & 221221221221221 \\
10 & 021519 & 15 & 1 & 2 & 221221221221221 \\
11 & 022133 & 15 & 0 & 0 & 221221221221221 \\
12 & 022354 & 15 & 0 & 0 & 121121121121121 \\
13 & 022449 & 15 & 2 & 2 & 121121121121121 \\
14 & 022534 & 15 & 2 & 2 & 121121121121121 \\
15 & 022647 & 15 & 0 & 2 & 121121121121121 \\
16 & 022748 & 15 & 1 & 0 & 112112112112112 \\
17 & 022859 & 15 & 2 & 2 & 212212212212212 \\
18 & 023143 & 15 & 2 & 1 & 112112112112112 \\
19 & 023757 & 15 & 1 & 2 & 221221221221221 \\
20 & 024151 & 15 & 0 & 2 & 221221221221221 \\
21 & 024460 & 15 & 2 & 2 & 211211211211211 \\
22 & 024655 & 15 & 0 & 0 & 112112112112112 \\
23 & 025258 & 15 & 2 & 2 & 211211211211211 \\
24 & 030534 & 15 & 0 & 0 & 121121121121121 \\
25 & 030627 & 15 & 1 & 1 & 221221221221221 \\
26 & 030722 & 15 & 1 & 2 & 221221221221221 \\
27 & 030952 & 15 & 0 & 2 & 112112112112112 \\
28 & 031245 & 15 & 2 & 1 & 221221221221221 \\
29 & 031359 & 15 & 0 & 0 & 122122122122122 \\
30 & 032349 & 15 & 0 & 1 & 212212212212212 \\
31 & 032461 & 15 & 1 & 1 & 212212212212212 \\
32 & 032531 & 15 & 1 & 0 & 122122122122122 \\
33 & 032646 & 15 & 2 & 2 & 212212212212212 \\
34 & 033042 & 15 & 2 & 2 & 212212212212212 \\
35 & 033555 & 15 & 1 & 0 & 122122122122122 \\
36 & 034353 & 15 & 1 & 1 & 122122122122122 \\
37 & 034758 & 15 & 1 & 1 & 221221221221221 \\
38 & 035460 & 15 & 1 & 2 & 122122122122122 \\
39 & 062630 & 5 & 1 & 0 & 11111 \\
40 & 065561 & 15 & 1 & 0 & 111111111111111 \\
\bottomrule\end{tabular}\end{table}

\begin{table}[H]\centering\small
\caption{The pointwise ternary shift $f(x,b)$ for $k=31$.}\label{tab:31:shift}
\begin{tabular}{crrrrrrrrrrrrrrr}\toprule
$x$ & 1 & 2 & 3 & 4 & 5 & 6 & 7 & 8 & 9 & 10 & 11 & 12 & 13 & 14 & 15 \\
\midrule
$f(x,0)$ & 0 & 0 & 1 & 0 & 2 & 1 & 0 & 0 & 2 & 2 & 2 & 1 & 2 & 0 & 1 \\
$f(x,1)$ & 0 & 0 & 1 & 0 & 2 & 1 & 1 & 0 & 2 & 2 & 0 & 1 & 0 & 1 & 0 \\
\bottomrule\end{tabular}\par\smallskip
\begin{tabular}{crrrrrrrrrrrrrrr}\toprule
$x$ & 16 & 17 & 18 & 19 & 20 & 21 & 22 & 23 & 24 & 25 & 26 & 27 & 28 & 29 & 30 \\
\midrule
$f(x,0)$ & 0 & 1 & 2 & 0 & 2 & 2 & 2 & 1 & 1 & 0 & 2 & 1 & 0 & 1 & 1 \\
$f(x,1)$ & 0 & 1 & 2 & 1 & 2 & 0 & 0 & 0 & 1 & 1 & 0 & 0 & 1 & 0 & 0 \\
\bottomrule\end{tabular}\par\smallskip
\end{table}
\begin{table}[H]\centering\small
\caption{Initial classes omitting group 1 for the three frames on 31 groups.}\label{tab:31:class1}
\begin{tabular}{c c c c@{\qquad}c c c c}\toprule
$T$&$j=0$&$j=1$&$j=2$&$T$&$j=0$&$j=1$&$j=2$\\\midrule
041350 & 110 & 101 & 200 & 172837 & 222 & 101 & 001 \\
041457 & 001 & 022 & 022 & 183859 & 001 & 021 & 212 \\
041939 & 210 & 200 & 112 & 184253 & 102 & 102 & 120 \\
051344 & 022 & 111 & 011 & 192747 & 012 & 222 & 210 \\
051536 & 202 & 210 & 212 & 202332 & 002 & 112 & 012 \\
052260 & 110 & 001 & 111 & 202645 & 222 & 000 & 111 \\
060843 & 121 & 010 & 211 & 203055 & 110 & 220 & 222 \\
061316 & 200 & 121 & 120 & 213547 & 120 & 010 & 002 \\
065456 & 011 & 202 & 021 & 224854 & 202 & 112 & 211 \\
071553 & 121 & 100 & 202 & 232840 & 101 & 020 & 011 \\
072158 & 221 & 222 & 022 & 235155 & 222 & 211 & 221 \\
073860 & 012 & 002 & 100 & 242954 & 200 & 001 & 000 \\
081157 & 112 & 021 & 200 & 243439 & 022 & 222 & 110 \\
083160 & 021 & 210 & 012 & 243551 & 100 & 122 & 210 \\
091217 & 210 & 102 & 222 & 253552 & 112 & 001 & 220 \\
091419 & 012 & 011 & 010 & 254158 & 022 & 200 & 021 \\
094661 & 112 & 221 & 111 & 265052 & 121 & 220 & 211 \\
101821 & 220 & 221 & 201 & 273650 & 011 & 020 & 212 \\
103357 & 010 & 120 & 011 & 284548 & 112 & 112 & 202 \\
104156 & 112 & 010 & 100 & 293048 & 101 & 100 & 210 \\
112759 & 220 & 112 & 100 & 294651 & 201 & 200 & 121 \\
114955 & 021 & 022 & 200 & 313753 & 000 & 021 & 201 \\
122240 & 200 & 121 & 000 & 324049 & 121 & 120 & 122 \\
123133 & 010 & 221 & 102 & 324358 & 000 & 021 & 000 \\
142659 & 202 & 010 & 001 & 333639 & 201 & 011 & 001 \\
154449 & 100 & 221 & 201 & 343847 & 021 & 111 & 021 \\
163044 & 221 & 010 & 102 & 344142 & 101 & 022 & 210 \\
164246 & 122 & 211 & 210 & 374561 & 100 & 022 & 220 \\
172561 & 121 & 010 & 112 & 435256 & 200 & 121 & 222 \\
\bottomrule\end{tabular}\end{table}
\begin{table}[H]\centering\small
\caption{Initial classes omitting group 3 for the three frames on 31 groups.}\label{tab:31:class3}
\begin{tabular}{c c c c@{\qquad}c c c c}\toprule
$T$&$j=0$&$j=1$&$j=2$&$T$&$j=0$&$j=1$&$j=2$\\\midrule
021050 & 011 & 110 & 212 & 172561 & 112 & 022 & 202 \\
023242 & 212 & 221 & 011 & 172745 & 010 & 110 & 000 \\
025258 & 122 & 010 & 102 & 174150 & 220 & 222 & 101 \\
030441 & 210 & 021 & 111 & 182037 & 121 & 122 & 111 \\
031359 & 120 & 102 & 222 & 182634 & 020 & 211 & 222 \\
035460 & 010 & 201 & 020 & 184960 & 202 & 010 & 022 \\
041224 & 010 & 100 & 211 & 194248 & 002 & 202 & 021 \\
042843 & 202 & 000 & 002 & 194452 & 100 & 012 & 101 \\
050819 & 222 & 111 & 102 & 203440 & 020 & 002 & 200 \\
051253 & 100 & 020 & 000 & 212549 & 022 & 200 & 210 \\
052633 & 000 & 200 & 211 & 212836 & 220 & 112 & 022 \\
081235 & 122 & 010 & 120 & 222844 & 112 & 022 & 112 \\
082139 & 010 & 201 & 212 & 223845 & 212 & 202 & 201 \\
092345 & 121 & 221 & 012 & 233053 & 001 & 112 & 001 \\
092443 & 010 & 122 & 120 & 234146 & 112 & 002 & 222 \\
094661 & 211 & 011 & 201 & 243155 & 202 & 121 & 010 \\
101643 & 221 & 001 & 201 & 265557 & 110 & 201 & 022 \\
103357 & 022 & 222 & 020 & 275154 & 022 & 012 & 110 \\
111520 & 021 & 021 & 210 & 293958 & 021 & 221 & 010 \\
112759 & 121 & 121 & 121 & 294257 & 111 & 120 & 201 \\
113148 & 220 & 201 & 020 & 303451 & 110 & 220 & 210 \\
131458 & 000 & 212 & 001 & 303749 & 221 & 012 & 121 \\
134056 & 110 & 112 & 111 & 313644 & 121 & 100 & 001 \\
142547 & 101 & 210 & 121 & 323751 & 201 & 002 & 202 \\
143846 & 200 & 020 & 221 & 324753 & 002 & 111 & 022 \\
152952 & 021 & 000 & 012 & 333639 & 111 & 110 & 010 \\
153856 & 121 & 110 & 210 & 355661 & 020 & 210 & 220 \\
162259 & 102 & 110 & 100 & 404760 & 221 & 022 & 201 \\
163554 & 010 & 211 & 211 & 485055 & 120 & 012 & 201 \\
\bottomrule\end{tabular}\end{table}

\clearpage
\subsection{Data for \AppendixK{33}}\label{app:t11data}
Columns $H_1,H_2,H_3$ omit $B(0)$, and columns
$H_4,H_5,H_6$ omit $C(0)$.
Use Sections~\ref{sec:threepart-method} and~\ref{sec:threepart-33}.

\begin{table}[H]\centering\scriptsize\setlength{\tabcolsep}{2pt}
\caption{Partners of \(A_a\) in the six classes for \(t=11\).}\label{tab:t11:partners}
\begin{tabular}{r@{\ }rrrrrr@{\qquad}r@{\ }rrrrrr}\toprule
\(a\) & \(H_1\) & \(H_2\) & \(H_3\) & \(H_4\) & \(H_5\) & \(H_6\) & \(a\) & \(H_1\) & \(H_2\) & \(H_3\) & \(H_4\) & \(H_5\) & \(H_6\) \\
\midrule
1 & 082117 & 013048 & 008039 & 097128 & 004035 & 084119 & 34 & 002059 & 081090 & 025034 & 103112 & 021030 & 089098 \\
2 & 030070 & 058108 & 047119 & 032068 & 055111 & 051115 & 35 & 102105 & 001004 & 110113 & 047050 & 076079 & 000063 \\
3 & 017060 & 034057 & 082125 & 067090 & 069092 & 026049 & 36 & 020021 & 059061 & 070072 & 022024 & 083085 & 128129 \\
4 & 079119 & 014040 & 080087 & 078118 & 017057 & 030037 & 37 & 050123 & 042131 & 010097 & 021086 & 029078 & 025082 \\
5 & 091096 & 031045 & 048053 & 080094 & 014028 & 093107 & 38 & 065095 & 021073 & 054106 & 007087 & 058102 & 056104 \\
6 & 080127 & 078125 & 081100 & 033052 & 023042 & 019038 & 39 & 015036 & 094115 & 071116 & 019040 & 072093 & 023044 \\
7 & 078115 & 093122 & 030059 & 071100 & 002031 & 009046 & 40 & 035066 & 049118 & 060107 & 010091 & 003098 & 050117 \\
\bottomrule\end{tabular}\end{table}
The two blocks of each \(H_i\) disjoint from \(A\) are as follows.
\[\begin{array}{c@{\quad}cc@{\qquad}c@{\quad}cc}
H_1 & U_{6}(19) & U_{6}(57) & H_4 & U_{6}(8) & U_{6}(36) \\
H_2 & V_{6}(23) & V_{6}(52) & H_5 & V_{6}(2) & V_{6}(43) \\
H_3 & V_{6}(42) & V_{6}(51) & H_6 & U_{6}(16) & U_{6}(65) \\
\end{array}\]
\begin{table}[H]\centering\small\setlength{\tabcolsep}{6pt}
\caption{Centers of the two initial partitions of \(B\cup C\) for \(t=11\).}\label{tab:t11:centers}
\begin{tabular}{r@{\qquad}ll@{\qquad}ll}\toprule
&\multicolumn{2}{c}{\(Q_1\)}&\multicolumn{2}{c}{\(Q_2\)}\\
\(p\) & \(U_p\) & \(V_p\) & \(U_p\) & \(V_p\) \\
\midrule
8 & -- & 22,55 & 14,47 & -- \\
10 & 21,23,54,56 & 29,62 & 7,40 & 10,12,43,45 \\
12 & 20,30,53,63 & 20,53 & 16,49 & 3,13,36,46 \\
14 & 31,64 & 10,30,43,63 & 6,26,39,59 & 2,35 \\
16 & 8,12,41,45 & 17,50 & 19,52 & 21,25,54,58 \\
18 & 5,38 & 0,2,33,35 & 1,3,34,36 & 28,61 \\
24 & 6,39 & 14,31,47,64 & 5,22,38,55 & 27,60 \\
30 & 7,24,40,57 & 1,34 & 2,35 & 9,26,42,59 \\
\bottomrule\end{tabular}\end{table}
\clearpage
\subsection{Data for \AppendixK{34}}\label{app:34-data}

In Table~\ref{tab:34:binary}, field elements are given by the digits
\(0,1,2,3\), in the order \(0,1,\alpha,\alpha^2\). The label
coordinate \(z\) takes these values in that order. For example, the
first row with \(z=1\) gives labels \((1,1,3)\) on groups \((2,3,4)\).

\begin{table}[H]
\centering
\caption{The binary classes and the normalized labels of their triples.}
\label{tab:34:binary}
\begin{tabular}{c cccc c l}
\toprule
Hole \(h\) & \(\lambda\) & \(\mu\) & \(r\) & \(s\) & Normalized support & Label pairs \\
\midrule
1 & 1 & 3 & 0 & 0 & 012 & 00, 20, 03, 10 \\
1 & 1 & 3 & 1 & 1 & 012 & 01, 12, 31, 11 \\
2 & 2 & 1 & 0 & 3 & 013 & 03, 33, 13, 32 \\
2 & 2 & 1 & 2 & 0 & 013 & 20, 01, 30, 00 \\
3 & 2 & 1 & 0 & 2 & 013 & 22, 12, 23, 02 \\
3 & 2 & 1 & 3 & 1 & 013 & 21, 11, 31, 10 \\
4 & 2 & 2 & 1 & 3 & 012 & 21, 22, 02, 32 \\
4 & 2 & 2 & 2 & 1 & 012 & 23, 13, 33, 30 \\
\bottomrule
\end{tabular}
\end{table}

Encode \((i,e,b)\), \(i\ne0\), by \(p=4(i-1)+2e+b\), and encode
\((0,1,b)\) by \(p=16+b\). Encoding the last coordinate \(u\) gives
point code \(3p+u\). The group number of this point is
\(\lfloor p/2\rfloor\), and its label within that group is
\(3(p\bmod 2)+u\).

The two halves of Table~\ref{tab:34:ternary} are read downwards, left
half first. Among the 48 entries in the \(T\) columns, the 16 containing
point code 16 or 17 are the added triples. The other 32 form
\(\mathcal C\). Within each triple the point codes are in
increasing order. The entry \(hu\) in column \(t\) gives the hole
number \(h\) and the initial last coordinate \(u\) in
\eqref{eq:34:coordinates}. For example, the first row has
\(T=(0,2,16)\) and \(\tau(T)=0\). Its entry \texttt{42} at \(t=1\)
gives hole 4 and last coordinates \((2,0,1)\), so the resulting
point codes are \(2,6,49\).

\clearpage

\begin{table}[H]
\centering\small
\setlength{\tabcolsep}{5pt}
\caption{Last-coordinate sums and class assignments.}
\label{tab:34:ternary}
\begin{tabular}{@{}c c ccc@{\qquad\qquad}c c ccc@{}}
\toprule
 & & \multicolumn{3}{c}{\(t\)} & & & \multicolumn{3}{c}{\(t\)} \\
\cmidrule(lr){3-5}\cmidrule(l){8-10}
\(T\) & \(\tau(T)\) & 0 & 1 & 2 & \(T\) & \(\tau(T)\) & 0 & 1 & 2 \\
\midrule
\texttt{00 02 16} & 0 & \texttt{60} & \texttt{42} & \texttt{20} & \texttt{03 06 14} & 1 & \texttt{01} & \texttt{22} & \texttt{60} \\
\texttt{00 03 17} & 1 & \texttt{31} & \texttt{71} & \texttt{51} & \texttt{03 07 08} & 1 & \texttt{20} & \texttt{52} & \texttt{82} \\
\texttt{00 04 14} & 0 & \texttt{11} & \texttt{30} & \texttt{62} & \texttt{03 09 12} & 0 & \texttt{21} & \texttt{71} & \texttt{32} \\
\texttt{00 05 11} & 0 & \texttt{32} & \texttt{41} & \texttt{81} & \texttt{03 11 15} & 2 & \texttt{41} & \texttt{80} & \texttt{61} \\
\texttt{00 06 09} & 0 & \texttt{82} & \texttt{10} & \texttt{50} & \texttt{04 06 16} & 2 & \texttt{40} & \texttt{71} & \texttt{51} \\
\texttt{00 07 13} & 2 & \texttt{12} & \texttt{70} & \texttt{40} & \texttt{04 07 17} & 1 & \texttt{01} & \texttt{62} & \texttt{50} \\
\texttt{00 08 15} & 2 & \texttt{22} & \texttt{61} & \texttt{52} & \texttt{04 08 12} & 0 & \texttt{10} & \texttt{02} & \texttt{30} \\
\texttt{00 10 12} & 0 & \texttt{80} & \texttt{72} & \texttt{21} & \texttt{04 09 13} & 0 & \texttt{52} & \texttt{82} & \texttt{72} \\
\texttt{01 02 17} & 2 & \texttt{52} & \texttt{71} & \texttt{22} & \texttt{05 06 17} & 1 & \texttt{12} & \texttt{60} & \texttt{40} \\
\texttt{01 03 16} & 2 & \texttt{30} & \texttt{61} & \texttt{40} & \texttt{05 07 16} & 1 & \texttt{00} & \texttt{10} & \texttt{71} \\
\texttt{01 04 11} & 1 & \texttt{70} & \texttt{62} & \texttt{10} & \texttt{05 08 14} & 0 & \texttt{50} & \texttt{11} & \texttt{81} \\
\texttt{01 05 12} & 1 & \texttt{41} & \texttt{50} & \texttt{80} & \texttt{05 09 15} & 0 & \texttt{30} & \texttt{01} & \texttt{62} \\
\texttt{01 06 15} & 0 & \texttt{51} & \texttt{21} & \texttt{82} & \texttt{06 10 13} & 2 & \texttt{21} & \texttt{41} & \texttt{80} \\
\texttt{01 07 09} & 1 & \texttt{72} & \texttt{60} & \texttt{20} & \texttt{06 11 12} & 0 & \texttt{00} & \texttt{10} & \texttt{71} \\
\texttt{01 08 13} & 2 & \texttt{11} & \texttt{81} & \texttt{31} & \texttt{07 10 15} & 2 & \texttt{10} & \texttt{21} & \texttt{02} \\
\texttt{01 10 14} & 2 & \texttt{32} & \texttt{42} & \texttt{12} & \texttt{07 11 14} & 1 & \texttt{80} & \texttt{41} & \texttt{62} \\
\texttt{02 04 15} & 2 & \texttt{42} & \texttt{31} & \texttt{82} & \texttt{08 10 16} & 2 & \texttt{72} & \texttt{60} & \texttt{31} \\
\texttt{02 05 10} & 2 & \texttt{61} & \texttt{30} & \texttt{71} & \texttt{08 11 17} & 0 & \texttt{20} & \texttt{71} & \texttt{02} \\
\texttt{02 06 08} & 0 & \texttt{70} & \texttt{62} & \texttt{00} & \texttt{09 10 17} & 2 & \texttt{62} & \texttt{11} & \texttt{01} \\
\texttt{02 07 12} & 1 & \texttt{51} & \texttt{81} & \texttt{41} & \texttt{09 11 16} & 2 & \texttt{10} & \texttt{32} & \texttt{20} \\
\texttt{02 09 14} & 1 & \texttt{50} & \texttt{80} & \texttt{01} & \texttt{12 14 16} & 2 & \texttt{20} & \texttt{51} & \texttt{02} \\
\texttt{02 11 13} & 2 & \texttt{02} & \texttt{20} & \texttt{32} & \texttt{12 15 17} & 0 & \texttt{11} & \texttt{41} & \texttt{32} \\
\texttt{03 04 10} & 2 & \texttt{00} & \texttt{40} & \texttt{81} & \texttt{13 14 17} & 1 & \texttt{30} & \texttt{41} & \texttt{22} \\
\texttt{03 05 13} & 1 & \texttt{02} & \texttt{51} & \texttt{70} & \texttt{13 15 16} & 0 & \texttt{50} & \texttt{12} & \texttt{02} \\
\bottomrule
\end{tabular}
\end{table}

\clearpage

\subsection{Initial classes for thirty-five groups}\label{app:35-fano}
Represent a point \((y,u)\) of the standard frame from
Section~\ref{sec:35-fano} by \(30y+u\), using least nonnegative
residues. Let \(\mathcal D\) be the set of \(5940\) blocks specified
there. Write the points of each block in increasing order and
list the resulting triples lexicographically, beginning at index zero.
Each column in Tables~\ref{tab:35a} and~\ref{tab:35b}, read from
the first table into the second, lists the \(66\) block indices of
one initial class. A heading \((y,g)\) specifies the hole with first
coordinate \(y\) and second coordinate congruent to \(g\pmod 5\).
The omitted group of the frame has label \((0,0)\).
\begin{table}[H]\centering\scriptsize\setlength{\tabcolsep}{4pt}
\caption{Block indices in the ten initial classes for \(35\) groups (part 1 of 2).}\label{tab:35a}
\begin{tabular}{rrrrrrrrrr}\toprule
\((1,0)\) & \((1,1)\) & \((1,2)\) & \((1,3)\) & \((1,4)\) & \((3,0)\) & \((3,1)\) & \((3,2)\) & \((3,3)\) & \((3,4)\) \\\midrule
8 & 16 & 74 & 24 & 25 & 76 & 17 & 35 & 66 & 38 \\
169 & 173 & 136 & 105 & 162 & 92 & 131 & 155 & 144 & 138 \\
255 & 252 & 264 & 248 & 200 & 243 & 221 & 237 & 216 & 249 \\
300 & 341 & 316 & 359 & 342 & 297 & 338 & 325 & 294 & 273 \\
395 & 396 & 383 & 442 & 411 & 379 & 440 & 394 & 397 & 448 \\
520 & 495 & 514 & 486 & 508 & 474 & 510 & 464 & 518 & 497 \\
583 & 546 & 564 & 588 & 620 & 604 & 552 & 571 & 581 & 555 \\
693 & 654 & 662 & 631 & 719 & 638 & 635 & 700 & 632 & 711 \\
744 & 732 & 791 & 758 & 759 & 762 & 745 & 783 & 768 & 733 \\
843 & 868 & 866 & 892 & 834 & 837 & 875 & 811 & 870 & 886 \\
976 & 922 & 919 & 946 & 974 & 960 & 900 & 902 & 988 & 977 \\
1003 & 1079 & 1045 & 1047 & 1043 & 1060 & 1054 & 1067 & 1027 & 1001 \\
1101 & 1082 & 1139 & 1113 & 1156 & 1130 & 1168 & 1090 & 1154 & 1152 \\
1214 & 1246 & 1250 & 1199 & 1238 & 1241 & 1193 & 1192 & 1215 & 1196 \\
1338 & 1327 & 1302 & 1340 & 1329 & 1263 & 1291 & 1345 & 1316 & 1334 \\
1385 & 1363 & 1375 & 1355 & 1438 & 1436 & 1417 & 1404 & 1351 & 1412 \\
1491 & 1460 & 1508 & 1475 & 1456 & 1469 & 1473 & 1482 & 1487 & 1444 \\
1619 & 1596 & 1542 & 1582 & 1572 & 1577 & 1616 & 1614 & 1545 & 1588 \\
1702 & 1694 & 1676 & 1660 & 1657 & 1705 & 1631 & 1693 & 1698 & 1699 \\
1773 & 1740 & 1751 & 1747 & 1722 & 1796 & 1768 & 1794 & 1785 & 1759 \\
1889 & 1803 & 1804 & 1852 & 1841 & 1847 & 1808 & 1820 & 1855 & 1856 \\
1963 & 1966 & 1891 & 1975 & 1960 & 1932 & 1947 & 1904 & 1909 & 1938 \\
2028 & 2059 & 1983 & 2014 & 2061 & 2020 & 2057 & 2045 & 2026 & 2022 \\
2138 & 2089 & 2154 & 2104 & 2110 & 2115 & 2083 & 2094 & 2157 & 2078 \\
2263 & 2196 & 2165 & 2163 & 2197 & 2212 & 2331 & 2194 & 2183 & 2203 \\
2340 & 2470 & 2511 & 2423 & 2229 & 2230 & 2370 & 2335 & 2293 & 2285 \\
2379 & 2504 & 2560 & 2583 & 2315 & 2437 & 2418 & 2422 & 2512 & 2296 \\
2413 & 2618 & 2704 & 2650 & 2368 & 2544 & 2490 & 2508 & 2542 & 2501 \\
2595 & 2685 & 2736 & 2777 & 2475 & 2617 & 2580 & 2577 & 2627 & 2541 \\
2645 & 2815 & 2813 & 2846 & 2545 & 2684 & 2648 & 2654 & 2677 & 2620 \\
2688 & 3106 & 2891 & 2890 & 2651 & 2732 & 2973 & 2681 & 2771 & 2750 \\
2730 & 3267 & 3078 & 2928 & 2700 & 2801 & 3082 & 2787 & 2810 & 2821 \\
2887 & 3359 & 3143 & 3049 & 2830 & 2875 & 3158 & 2888 & 2913 & 2866 \\
\bottomrule\end{tabular}\end{table}
\begin{table}[H]\centering\scriptsize\setlength{\tabcolsep}{4pt}
\caption{Block indices in the ten initial classes for \(35\) groups (part 2 of 2).}\label{tab:35b}
\begin{tabular}{rrrrrrrrrr}\toprule
\((1,0)\) & \((1,1)\) & \((1,2)\) & \((1,3)\) & \((1,4)\) & \((3,0)\) & \((3,1)\) & \((3,2)\) & \((3,3)\) & \((3,4)\) \\\midrule
2965 & 3578 & 3222 & 3162 & 2883 & 2975 & 3194 & 2918 & 2958 & 2956 \\
3091 & 3652 & 3297 & 3196 & 2981 & 3024 & 3281 & 2998 & 2980 & 3085 \\
3223 & 3691 & 3355 & 3272 & 3140 & 3090 & 3335 & 3103 & 3084 & 3157 \\
3304 & 3928 & 3424 & 3381 & 3337 & 3270 & 3391 & 3188 & 3123 & 3185 \\
3482 & 3968 & 3493 & 3439 & 3487 & 3323 & 3436 & 3232 & 3221 & 3259 \\
3616 & 4107 & 3761 & 3494 & 3554 & 3469 & 3538 & 3347 & 3287 & 3325 \\
3695 & 4217 & 3824 & 3666 & 3596 & 3525 & 3626 & 3402 & 3442 & 3372 \\
3862 & 4392 & 3954 & 3740 & 3760 & 3558 & 3730 & 3638 & 3475 & 3484 \\
3938 & 4439 & 3959 & 3789 & 3823 & 3599 & 3861 & 3664 & 3546 & 3635 \\
3963 & 4453 & 4078 & 3855 & 3896 & 3686 & 3950 & 3726 & 3641 & 3661 \\
4088 & 4566 & 4109 & 3965 & 3912 & 3722 & 3996 & 3811 & 3724 & 3832 \\
4138 & 4673 & 4160 & 4100 & 4022 & 3806 & 4049 & 4108 & 3828 & 3934 \\
4280 & 4747 & 4315 & 4574 & 4071 & 3935 & 4196 & 4147 & 3876 & 3987 \\
4296 & 4820 & 4466 & 4583 & 4218 & 4044 & 4260 & 4238 & 3927 & 4110 \\
4323 & 4842 & 4580 & 4667 & 4295 & 4063 & 4354 & 4479 & 4004 & 4136 \\
4367 & 4883 & 4640 & 4695 & 4322 & 4099 & 4434 & 4548 & 4131 & 4182 \\
4468 & 4920 & 4818 & 4809 & 4421 & 4304 & 4592 & 4585 & 4307 & 4210 \\
4480 & 4977 & 4847 & 4863 & 4457 & 4404 & 4611 & 4629 & 4352 & 4226 \\
4524 & 4993 & 4897 & 4911 & 4541 & 4452 & 4678 & 4698 & 4423 & 4320 \\
4676 & 5030 & 4926 & 4982 & 4775 & 4643 & 4757 & 4707 & 4460 & 4379 \\
4822 & 5149 & 4988 & 5034 & 4799 & 4762 & 4782 & 4807 & 4537 & 4481 \\
4907 & 5174 & 5201 & 5043 & 4840 & 4824 & 4849 & 4881 & 4759 & 4558 \\
4956 & 5248 & 5331 & 5155 & 4950 & 4917 & 4983 & 4923 & 4778 & 4841 \\
5019 & 5257 & 5340 & 5297 & 5053 & 4932 & 5102 & 4979 & 4916 & 5048 \\
5245 & 5355 & 5387 & 5322 & 5193 & 4961 & 5291 & 5005 & 4922 & 5087 \\
5278 & 5380 & 5420 & 5381 & 5400 & 5177 & 5359 & 5280 & 5023 & 5148 \\
5366 & 5405 & 5442 & 5547 & 5509 & 5204 & 5383 & 5336 & 5064 & 5205 \\
5375 & 5461 & 5470 & 5568 & 5584 & 5254 & 5427 & 5407 & 5153 & 5225 \\
5413 & 5541 & 5539 & 5580 & 5626 & 5638 & 5529 & 5479 & 5276 & 5306 \\
5489 & 5592 & 5559 & 5636 & 5748 & 5773 & 5664 & 5714 & 5357 & 5591 \\
5621 & 5681 & 5758 & 5698 & 5766 & 5823 & 5834 & 5851 & 5505 & 5623 \\
5749 & 5724 & 5774 & 5776 & 5814 & 5857 & 5883 & 5912 & 5600 & 5750 \\
5880 & 5904 & 5792 & 5797 & 5896 & 5914 & 5901 & 5915 & 5732 & 5788 \\
\bottomrule\end{tabular}\end{table}

\clearpage
\subsection{Initial classes for thirty-six groups}\label{app:t12data}
The large-hole parameters are in Table~\ref{tab:evencenter}
in Appendix~\ref{app:t6data}. Use Section~\ref{sec:threepart-36}.
\begin{table}[H]\centering\scriptsize\setlength{\tabcolsep}{2.5pt}
\caption{Initial classes for thirty-six groups (part 1 of 2).}\label{tab:even36a}
\begin{tabular}{r@{\quad}rrrrrrrr}\toprule
\(a\)&\(B_{0}\)&\(B_{1}\)&\(B_{2}\)&\(B_{3}\)&\(C_{0}\)&\(C_{1}\)&\(C_{2}\)&\(C_{3}\)\\\midrule
1&081116&023060&022057&090127&029066&078115&019056&093128\\
2&052057&054059&072077&106111&086091&084089&008013&018023\\
3&054099&004077&053100&067086&000081&015138&009072&034119\\
4&075084&021030&023032&093102&121130&035044&079088&017026\\
5&016045&022051&099128&079108&105134&042071&025068&085114\\
6&015072&005082&016143&065094&030129&034125&004083&027132\\
7&004025&026047&097118&011062&117138&076127&032053&115136\\
8&033034&099100&059060&031032&111112&029030&113114&133134\\
9&014051&094129&075112&023058&092127&106141&024061&012049\\
10&097104&076141&047054&001008&043050&119126&131138&053060\\
11&110143&017050&028067&089128&106139&013046&031064&092125\\
13&083121&002036&076114&104142&095133&025063&029067&030064\\
14&118129&042053&003064&132143&082093&112123&028039&009070\\
15&038100&040098&017121&035103&015123&037101&012126&058080\\
16&068069&038039&082083&016017&026027&080081&102103&116117\\
17&093131&086124&096130&020054&018056&003041&097135&005039\\
18&053058&135140&115120&047052&011016&009014&085090&105110\\
19&013067&103121&030048&099117&104122&001055&018036&124142\\
20&043138&062119&008101&055126&009100&005104&010099&052129\\
21&071127&020106&069129&048078&049077&010116&014112&059139\\
22&126139&080093&074087&009068&042055&040053&030043&100113\\
23&029140&031138&058111&006091&028141&011086&033136&008089\\
25&114141&110137&009036&013040&080107&006051&015042&076103\\
26&021112&066139&006127&000133&068137&031102&017116&067138\\
27&079132&009028&098117&019038&013032&094113&104123&010063\\
28&028082&064118&018092&053129&067115&022088&049133&055127\\
29&009094&055120&070105&028075&061114&024079&058117&019084\\
30&050091&024117&019122&045096&070143&023118&001140&068073\\
31&001042&090131&005046&080121&079110&016047&084125&020051\\
32&098105&034041&124131&134141&128135&036043&048055&006013\\
33&041066&095142&024071&084109&035060&082107&096121&037062\\
34&064124&043073&037079&070118&031085&052136&041075&042074\\
35&007120&067132&065134&026101&037090&028099&054073&056143\\
\bottomrule\end{tabular}\end{table}
\begin{table}[H]\centering\scriptsize\setlength{\tabcolsep}{2.5pt}
\caption{Initial classes for thirty-six groups (part 2 of 2).}\label{tab:even36b}
\begin{tabular}{r@{\quad}rrrrrrrr}\toprule
\(a\)&\(B_{0}\)&\(B_{1}\)&\(B_{2}\)&\(B_{3}\)&\(C_{0}\)&\(C_{1}\)&\(C_{2}\)&\(C_{3}\)\\\midrule
37&020039&072125&119138&073092&014033&026045&016035&083102\\
38&027103&016114&049081&042088&052078&039091&006124&061141\\
39&059085&033111&040104&005139&047097&020124&002142&038106\\
40&006063&008065&093108&012069&087102&072129&011026&107122\\
41&073106&019058&094133&007046&012045&092131&095128&000033\\
42&035130&052113&029136&010083&039126&000093&046119&057108\\
43&065090&070085&066089&043112&024131&068087&023132&029126\\
44&049123&011089&056116&018082&054118&069103&007093&028072\\
45&108137&087130&015044&014057&099142&077120&021050&003032\\
46&070133&003128&025106&044087&007124&061142&040091&050081\\
47&019040&012063&088109&110131&002053&033054&108129&079130\\
49&030047&075092&125142&119136&034051&004021&089106&048065\\
50&061102&056107&068095&033130&023140&067096&062101&066097\\
51&087142&027044&090107&085140&005022&002057&120137&007024\\
52&125128&105108&031034&021024&059062&095098&057060&091094\\
53&003026&074097&080103&041064&021044&083132&047070&078101\\
54&086089&088091&052055&022025&098101&108111&034037&040043\\
55&117135&000018&007061&097115&003057&122140&020038&086104\\
56&002032&101143&021063&081123&006036&017059&076118&090120\\
57&078109&015046&010051&074105&075116&008049&080111&004045\\
58&005018&083096&078137&076135&004063&117130&000059&001014\\
59&008031&079102&020043&077100&113136&090139&022045&002025\\
61&037076&032081&011102&071114&025088&050135&044141&054131\\
62&044074&006112&027091&002116&065125&056134&063127&069121\\
63&017115&071133&000132&037095&038094&058074&051081&036096\\
64&046055&048057&004013&098107&010019&128137&078087&077140\\
65&062134&069127&001123&004120&048076&019105&066130&015109\\
66&077088&115126&073084&049060&008069&007018&082143&035046\\
67&023096&068123&033086&066125&046073&048143&027092&021098\\
68&092122&104134&012042&029059&041071&032062&077107&095137\\
69&111136&010035&085110&113138&017064&075100&005052&022047\\
70&080095&014029&126141&122137&001058&012027&100115&016031\\
71&011056&109136&113140&034061&074119&038065&094139&044071\\
\midrule
\(*\)&010113119&007116122&035041139&030036072&020103109&060066114&003069105&011112118\\
\(*\)&022101107&045078084&039045135&050056124&040083089&064070110&065071109&041082088\\
\bottomrule\end{tabular}\end{table}

\subsection{Data for the thirty-seven-group construction}\label{app:thirtyseven}
The two-digit codes encode binary points, and the three-digit codes
encode points including the ternary coordinate. Consecutive codes in
one word form a block or a triple. The frame omits group zero. In each
of the following eleven rows, $h$ is the additional hole of the class. Multiply
only the group coordinate by $16^i$ for $0\le i<9$.
{\footnotesize
\begin{verbatim}
 1. h=1  13272840475960 253757 245466 224665 075564 162130 053141 042058 061456
         081543 111826 293570 325053 173472 395273 091269 194567 333638 104251
         234861 446371 496268
\end{verbatim}
}

{\footnotesize
\begin{verbatim}
 2. h=1  11283942496471 316062 145255 041519 070816 305468 133861 102035 092337
         123345 062746 295173 052165 253244 566370 243458 535767 222659 366972
         404348 174150 184766
\end{verbatim}
}

{\footnotesize
\begin{verbatim}
 3. h=1  12193132465973 06091845545763 05071123566872 16274351536466 081433 202841
         043040 386267 153742 101765 254852 243458 394469 135071 263670 212261
         294755 354960
\end{verbatim}
}

{\footnotesize
\begin{verbatim}
 4. h=2  08173039475863 14274142546173 03092026293865 10152332404555 114451 124372
         212856 496268 073566 243148 021634 185964 535767 063660 135071 192533
         223769 465270
\end{verbatim}
}

{\footnotesize
\begin{verbatim}
 5. h=2  07192034476162 12161823252941 11142136434657 09223139505566 022733 355268
         030659 303772 446065 105671 325867 132649 084069 285163 155464 244553
         174873 384270
\end{verbatim}
}

{\footnotesize
\begin{verbatim}
 6. h=2  10152332404555 16274351536466 08173039475863 03092026293865 115967 185661
         354960 132141 144862 444672 192470 285773 071236 223769 024268 063133
         255054 345271
\end{verbatim}
}

{\footnotesize
\begin{verbatim}
 7. h=3  04414547487172 293442 033137 144963 233350 555759 365861 133251 162662
         152535 091130 176469 051027 183946 122838 022052 245466 085667 194365
         214068 224473 536070
\end{verbatim}
}

{\footnotesize
\begin{verbatim}
 8. h=3  12193132465973 08132342525765 02102637536163 04414547487172 164050 185860
         053970 142964 151724 204354 093567 213362 114451 032236 252768 283455
         303866 495669
\end{verbatim}
}

{\footnotesize
\begin{verbatim}
 9. h=5  17313536405471 073739 213473 131424 096264 162257 294755 193851 124372
         050828 046067 021541 334870 234458 204653 304250 185661 033249 062566
         264552 276369 596568
\end{verbatim}
}

{\footnotesize
\begin{verbatim}
10. h=5  16274351536466 23242630677173 07192034476162 06091845545763 124958 172125
         294044 031435 020822 055269 333759 043236 283168 133972 155060 384270
         414656 485565
\end{verbatim}
}

{\footnotesize
\begin{verbatim}
11. h=5  05132230354564 12161823252941 02064347495073 14313451656970 212755 083644
         156171 203257 173853 092468 404256 374662 031958 043339 262872 076367
         485966 525460
\end{verbatim}
}

\noindent For each of the following ordered lists, carry the order and
its permutations to all nine multiplier images. A word $abc$ means
$0\mapsto a$, $1\mapsto b$, $2\mapsto c$. On every three-point part outside the nine multiplier images of these lists,
take increasing binary order and the identity
permutations. Every seven-point part is represented.
{\footnotesize
\begin{verbatim}
ordered binary points   ternary permutations
021634                  201 021 120
021767                  021 201 210
022931                  012 021 021
023544                  012 201 120
024065                  201 021 201
025664                  201 210 102
030834                  012 012 012
032561                  201 102 102
032845                  021 201 021
033044                  021 102 021
04061117132962          120 210 012 012 210 201 210
040727                  120 102 201
043161                  021 120 201
49025043064773          210 201 012 012 102 021 102
63533761021026          012 120 012 120 012 201 012
70070209135825          012 012 012 012 012 012 012
\end{verbatim}
}

For completeness, Table~\ref{tab:thirtyseven-local} gives a
local resolvable $\GDD(2,3,21)$ of type $3^7$ compatible with
the reserved classes and the ternary permutations above
(cf. the local design used in \cite[Lemma~6.4, proof, p.~668]{CZ}).
It is specified directly in the required seven-position order.
Encode position $i$ and ternary coordinate $u$ by $3(i-1)+u$,
where $1\le i\le7$ and $u\in\Z_3$. Each six-digit word denotes
three two-digit point codes; each row is a parallel class.
The seven projected supports are the Fano lines
$123,145,167,246,257,347,356$.
\begin{table}[htbp]\centering
\caption{Nine local parallel classes on seven groups of size three.}
\label{tab:thirtyseven-local}
{\footnotesize\setlength{\tabcolsep}{4pt}
\begin{tabular}{r|lllllll}\toprule
Class & \multicolumn{7}{c}{Triples}\\\midrule
1 & \texttt{000306} & \texttt{010913} & \texttt{021619} & \texttt{041015} & \texttt{051418} & \texttt{071120} & \texttt{081217}\\
2 & \texttt{000407} & \texttt{011618} & \texttt{020914} & \texttt{031117} & \texttt{051219} & \texttt{061020} & \texttt{081315}\\
3 & \texttt{001620} & \texttt{011114} & \texttt{020308} & \texttt{041318} & \texttt{051017} & \texttt{061215} & \texttt{070919}\\
4 & \texttt{001113} & \texttt{011720} & \texttt{020406} & \texttt{031218} & \texttt{050916} & \texttt{071415} & \texttt{081019}\\
5 & \texttt{000508} & \texttt{011519} & \texttt{021112} & \texttt{031420} & \texttt{040917} & \texttt{061316} & \texttt{071018}\\
6 & \texttt{000912} & \texttt{010506} & \texttt{021520} & \texttt{031016} & \texttt{041419} & \texttt{071317} & \texttt{081118}\\
7 & \texttt{001014} & \texttt{010408} & \texttt{021718} & \texttt{030915} & \texttt{051320} & \texttt{061119} & \texttt{071216}\\
8 & \texttt{001518} & \texttt{011012} & \texttt{020507} & \texttt{031319} & \texttt{041116} & \texttt{061417} & \texttt{080920}\\
9 & \texttt{001719} & \texttt{010307} & \texttt{021013} & \texttt{041220} & \texttt{051115} & \texttt{060918} & \texttt{081416}\\
\bottomrule\end{tabular}}\end{table}

\paragraph*{Reserved local parallel classes.}
For an ordered master block $B$, let $S_B$ denote the set of
indices of the local parallel classes reserved for constructing
the nine additional holey parallel classes.
For a three-point block, the indices are $0,1,2$ in the order
of the three classes in the proof of Proposition~\ref{prop:thirtyseven}.
For a seven-point block, the indices are $1,\ldots,9$ as in
Table~\ref{tab:thirtyseven-local}. In both cases, the classes
are taken after the specified ternary permutations.
The following table lists the reservation sets on the ordered
representatives given above; the remaining column records the
number of unreserved classes.

\begin{center}\small
\begin{tabular}{@{}lcc@{}}
\toprule
Ordered binary points $B$ & $S_B$ & $|J_B\setminus S_B|$\\
\midrule
\texttt{021634} & $\{0\}$ & 2\\
\texttt{021767} & $\{1\}$ & 2\\
\texttt{022931} & $\{0\}$ & 2\\
\texttt{023544} & $\{0\}$ & 2\\
\texttt{024065} & $\{0\}$ & 2\\
\texttt{025664} & $\{0\}$ & 2\\
\texttt{030834} & $\{0,1\}$ & 1\\
\texttt{032561} & $\{0\}$ & 2\\
\texttt{032845} & $\{1\}$ & 2\\
\texttt{033044} & $\{0,2\}$ & 1\\
\texttt{040727} & $\{2\}$ & 2\\
\texttt{043161} & $\{0\}$ & 2\\
\midrule
\texttt{04061117132962} & $\{2\}$ & 8\\
\texttt{49025043064773} & $\{1,9\}$ & 7\\
\texttt{63533761021026} & $\{2\}$ & 8\\
\texttt{70070209135825} & $\varnothing$ & 9\\
\bottomrule
\end{tabular}
\end{center}

Carry these sets to all nine multiplier images of their ordered
representatives, i.e., $S_{16^iB}=S_B$ for $0\le i<9$,
where multiplication acts only on the group coordinate.
For every three-point master block outside these multiplier
images, set $S_B=\varnothing$.
The reserved triples are resolved by Table~\ref{tab:thirtyseven-extra-class}
as proved in Proposition~\ref{prop:thirtyseven}.

\begin{table}[htbp]\centering
\caption{The additional holey parallel class with hole 3. Each word contains three point codes.}\label{tab:thirtyseven-extra-class}
{\footnotesize\begin{tabular}{lllllll}\toprule
\texttt{006050102} & \texttt{007131141} & \texttt{008170193} & \texttt{009075185} & \texttt{011076184} & \texttt{010077183} & \texttt{012039051}\\
\texttt{014064212} & \texttt{013111157} & \texttt{016042176} & \texttt{017062178} & \texttt{015092194} & \texttt{026041128} & \texttt{025071156}\\
\texttt{024171196} & \texttt{027035090} & \texttt{028066165} & \texttt{029116195} & \texttt{032055211} & \texttt{031057217} & \texttt{030073117}\\
\texttt{033070204} & \texttt{034105144} & \texttt{038047187} & \texttt{036046186} & \texttt{037058219} & \texttt{040069197} & \texttt{044049114}\\
\texttt{043149190} & \texttt{045133198} & \texttt{048175207} & \texttt{053095106} & \texttt{052145221} & \texttt{054093147} & \texttt{056179192}\\
\texttt{059081091} & \texttt{060127146} & \texttt{061166182} & \texttt{063097107} & \texttt{065148177} & \texttt{067094200} & \texttt{068118151}\\
\texttt{072135160} & \texttt{074136161} & \texttt{080100163} & \texttt{078099162} & \texttt{079101164} & \texttt{083096115} & \texttt{082121181}\\
\texttt{084139203} & \texttt{085153189} & \texttt{086154191} & \texttt{089098180} & \texttt{087129215} & \texttt{088173174} & \texttt{103122159}\\
\texttt{104158214} & \texttt{109119168} & \texttt{108143201} & \texttt{110142202} & \texttt{113130206} & \texttt{112132210} & \texttt{120199216}\\
\texttt{123126220} & \texttt{125134205} & \texttt{124137218} & \texttt{140150209} & \texttt{138152208} & \texttt{155167169} & \texttt{172188213}\\
\bottomrule\end{tabular}}\end{table}
\clearpage
\subsection{Data for \AppendixK{39}}\label{app:t13data}
Use the column order of Appendix~\ref{app:t11data} and
Section~\ref{sec:threepart-39}.
\begin{table}[H]\centering\scriptsize\setlength{\tabcolsep}{2pt}
\caption{Partners of \(A_a\) in the six classes for \(t=13\).}\label{tab:t13:partners}
\begin{tabular}{r@{\ }rrrrrr@{\qquad}r@{\ }rrrrrr}\toprule
\(a\) & \(H_1\) & \(H_2\) & \(H_3\) & \(H_4\) & \(H_5\) & \(H_6\) & \(a\) & \(H_1\) & \(H_2\) & \(H_3\) & \(H_4\) & \(H_5\) & \(H_6\) \\
\midrule
1 & 074141 & 061154 & 069146 & 012125 & 041096 & 034103 & 40 & 077135 & 046088 & 075137 & 048086 & 074138 & 019115 \\
2 & 012109 & 073126 & 022099 & 077122 & 075124 & 026095 & 41 & 128138 & 024027 & 115118 & 034044 & 067077 & 119129 \\
3 & 021031 & 008011 & 082150 & 066076 & 095098 & 123133 & 42 & 091146 & 030053 & 124147 & 015070 & 002025 & 114137 \\
4 & 033042 & 035044 & 087096 & 131140 & 082151 & 013022 & 43 & 003071 & 028031 & 133143 & 026036 & 111114 & 106116 \\
5 & 049132 & 006097 & 017086 & 027154 & 058123 & 032149 & 44 & 102104 & 112113 & 048049 & 145147 & 008010 & 021023 \\
6 & 034059 & 106131 & 021074 & 081134 & 097150 & 012037 & 45 & 101134 & 102147 & 008041 & 022055 & 088133 & 030063 \\
7 & 060131 & 050141 & 010103 & 065126 & 013100 & 051140 & 46 & 029087 & 038078 & 019097 & 033083 & 052142 & 048146 \\
8 & 053143 & 003115 & 018100 & 043153 & 028090 & 044152 & 47 & 037150 & 010099 & 035152 & 038149 & 039148 & 000109 \\
9 & 016051 & 032067 & 098141 & 079114 & 094137 & 006041 & 48 & 006050 & 093137 & 001070 & 094103 & 102146 & 009053 \\
10 & 108119 & 036047 & 020031 & 052063 & 136147 & 086097 & 49 & 133140 & 042064 & 007029 & 014021 & 083105 & 102124 \\
11 & 058120 & 075103 & 059119 & 054124 & 001099 & 050128 & 50 & 095139 & 015049 & 102111 & 030064 & 110154 & 068077 \\
12 & 046067 & 089146 & 024045 & 008029 & 118139 & 093150 & 51 & 137151 & 100114 & 006011 & 002016 & 087092 & 055069 \\
14 & 079155 & 142144 & 046047 & 072074 & 055057 & 080081 & 53 & 114117 & 055058 & 033036 & 118121 & 023026 & 110113 \\
15 & 022069 & 105152 & 030077 & 096127 & 019050 & 107154 & 54 & 096123 & 023074 & 083134 & 042069 & 022049 & 085136 \\
16 & 057068 & 125136 & 055066 & 141152 & 115126 & 005016 & 55 & 122144 & 121143 & 016023 & 135142 & 038060 & 003025 \\
17 & 098103 & 096101 & 053058 & 045050 & 061066 & 142147 & 56 & 027100 & 019108 & 002125 & 047080 & 042085 & 028099 \\
18 & 009036 & 104155 & 005032 & 019046 & 081108 & 088139 & 57 & 085130 & 090123 & 027060 & 007040 & 020065 & 089134 \\
19 & 056147 & 009116 & 073130 & 028097 & 012113 & 029096 & 58 & 106121 & 007070 & 114129 & 005068 & 116131 & 042057 \\
20 & 110112 & 062063 & 108109 & 099101 & 070072 & 071073 & 59 & 004075 & 080087 & 078085 & 148155 & 029036 & 001008 \\
21 & 041115 & 021135 & 072084 & 020136 & 031125 & 064092 & 60 & 073086 & 002079 & 004155 & 075084 & 030129 & 011148 \\
22 & 038090 & 057149 & 012116 & 041087 & 007121 & 010118 & 61 & 063125 & 066122 & 034154 & 073115 & 053135 & 062126 \\
23 & 008116 & 069133 & 054148 & 013111 & 047155 & 058144 & 62 & 025081 & 060124 & 056128 & 004102 & 017089 & 039145 \\
24 & 045070 & 085110 & 037062 & 107132 & 006059 & 082135 & 63 & 019054 & 041076 & 095138 & 116151 & 106141 & 002045 \\
25 & 024083 & 056129 & 043142 & 057128 & 004103 & 065120 & 64 & 093094 & 127128 & 067068 & 119120 & 015016 & 035036 \\
27 & 105136 & 040071 & 003050 & 000031 & 080127 & 084131 & 66 & 005064 & 134153 & 094113 & 085144 & 003062 & 007066 \\
28 & 127142 & 001016 & 090153 & 095110 & 009024 & 059074 & 67 & 089153 & 034048 & 057071 & 062067 & 079084 & 098112 \\
29 & 048082 & 068140 & 063145 & 058150 & 037093 & 047083 & 68 & 015097 & 029083 & 064126 & 061129 & 068122 & 018094 \\
30 & 088145 & 020077 & 101122 & 003024 & 043064 & 111132 & 69 & 018055 & 014051 & 107144 & 098139 & 035076 & 100141 \\
31 & 020084 & 022082 & 051131 & 049133 & 018086 & 017087 & 70 & 028062 & 086095 & 088132 & 001035 & 109153 & 024033 \\
32 & 007126 & 072139 & 040093 & 051082 & 005128 & 056155 & 71 & 023072 & 091120 & 081110 & 088137 & 034063 & 038067 \\
33 & 092129 & 107148 & 079120 & 018059 & 032073 & 015052 & 72 & 047066 & 092151 & 117136 & 037056 & 101120 & 027046 \\
34 & 043154 & 059138 & 028091 & 006113 & 045152 & 014105 & 73 & 011111 & 004118 & 042080 & 032090 & 051149 & 043079 \\
35 & 113118 & 084098 & 121135 & 011025 & 000014 & 070075 & 74 & 107124 & 037054 & 123140 & 010071 & 027044 & 121138 \\
36 & 017040 & 109132 & 089112 & 123146 & 033056 & 031054 & 75 & 001030 & 081130 & 009038 & 089138 & 011040 & 122151 \\
37 & 078149 & 018025 & 105127 & 017039 & 112134 & 020076 & 76 & 032099 & 012119 & 025106 & 023108 & 069140 & 004127 \\
38 & 044061 & 094111 & 015076 & 092109 & 054071 & 108125 & 77 & 035080 & 043150 & 044149 & 009106 & 048145 & 040153 \\
\bottomrule\end{tabular}\end{table}
The two blocks of each \(H_i\) disjoint from \(A\) are as follows.
\[\begin{array}{c@{\quad}cc@{\qquad}c@{\quad}cc}
H_1 & U_{6}(4) & U_{6}(8) & H_4 & V_{6}(21) & V_{6}(28) \\
H_2 & U_{6}(11) & U_{6}(39) & H_5 & V_{6}(35) & V_{6}(60) \\
H_3 & V_{6}(20) & V_{6}(67) & H_6 & U_{6}(55) & U_{6}(66) \\
\end{array}\]
\begin{table}[H]\centering\small\setlength{\tabcolsep}{6pt}
\caption{Centers of the two initial partitions of \(B\cup C\) for \(t=13\).}\label{tab:t13:centers}
\begin{tabular}{r@{\qquad}ll@{\qquad}ll}\toprule
&\multicolumn{2}{c}{\(Q_1\)}&\multicolumn{2}{c}{\(Q_2\)}\\
\(p\) & \(U_p\) & \(V_p\) & \(U_p\) & \(V_p\) \\
\midrule
10 & 29,62 & 2,16,41,43 & 10,73 & -- \\
12 & 16,39,48 & 1,44,64 & 11,38,49 & 12,53,57 \\
14 & 0,7 & 5,34 & 21,46,59,68 & 37,50,60,75 \\
16 & 19,75 & 76 & 30,50,58,65 & 14,43,54,59,63 \\
18 & 13,15,40,68 & 25,36,39,40 & 12,47 & 17,26 \\
20 & 49,50,69 & 3,24,55 & 28,60,71 & 2,5,22 \\
24 & 1,42,44,70,77 & 18,49,69,71 & 63 & 28,38 \\
30 & 14,37,54 & 7,20 & 22,41,45 & 23,24,64,69 \\
36 & 12,51 & 4,38,47 & 5,20,52,61 & 13,45,48 \\
\bottomrule\end{tabular}\end{table}
\subsection{Data for \AppendixK{40}}\mbox{}\par\nobreak

\begin{table}[H]\centering
\caption{Triples for \(\mathcal F_0\). The label \(p_{bu}\) uses the index code \(p\) of Section~\ref{sec:40}.}
\label{tab:40:j0}
\begin{tabular}{c@{\qquad}c@{\qquad}c}\toprule
Hole \(0\)&Hole \(1\)&Hole \(38\)\\\midrule
\(1_{00}\quad 13_{01}\quad 20_{01}\) & \(0_{00}\quad 7_{12}\quad 35_{12}\) & \(0_{00}\quad 2_{01}\quad 16_{02}\) \\
\(1_{10}\quad 2_{02}\quad 17_{10}\) & \(0_{10}\quad 19_{02}\quad 31_{10}\) & \(0_{10}\quad 9_{12}\quad 27_{01}\) \\
\(2_{00}\quad 31_{12}\quad 35_{10}\) & \(2_{00}\quad 3_{00}\quad 38_{00}\) &  \\
\(2_{01}\quad 21_{11}\quad 33_{10}\) & \(2_{01}\quad 6_{00}\quad 12_{00}\) &  \\
\(2_{10}\quad 21_{12}\quad 33_{00}\) & \(2_{02}\quad 7_{00}\quad 13_{01}\) &  \\
\(2_{11}\quad 24_{00}\quad 26_{12}\) & \(2_{10}\quad 30_{00}\quad 34_{11}\) &  \\
\(2_{12}\quad 8_{10}\quad 36_{02}\) & \(2_{11}\quad 25_{10}\quad 27_{00}\) &  \\
\(3_{00}\quad 30_{11}\quad 35_{12}\) & \(2_{12}\quad 31_{12}\quad 35_{01}\) &  \\
\(3_{01}\quad 4_{02}\quad 19_{02}\) & \(3_{01}\quad 5_{10}\quad 18_{10}\) &  \\
\(3_{02}\quad 9_{11}\quad 36_{10}\) & \(3_{02}\quad 5_{02}\quad 18_{00}\) &  \\
\(3_{10}\quad 10_{11}\quad 29_{01}\) & \(3_{10}\quad 6_{11}\quad 13_{00}\) &  \\
\(3_{11}\quad 24_{12}\quad 27_{00}\) & \(3_{11}\quad 25_{02}\quad 26_{12}\) &  \\
\(3_{12}\quad 31_{02}\quad 34_{10}\) & \(3_{12}\quad 4_{00}\quad 19_{10}\) &  \\
\(4_{00}\quad 12_{12}\quad 30_{10}\) & \(4_{01}\quad 26_{11}\quad 28_{11}\) &  \\
\(4_{01}\quad 33_{02}\quad 37_{02}\) & \(4_{11}\quad 32_{11}\quad 36_{02}\) &  \\
\(4_{10}\quad 7_{12}\quad 21_{01}\) & \(5_{01}\quad 13_{11}\quad 30_{12}\) &  \\
\(4_{11}\quad 5_{12}\quad 38_{00}\) & \(5_{11}\quad 17_{11}\quad 24_{00}\) &  \\
\(4_{12}\quad 12_{11}\quad 30_{02}\) & \(8_{00}\quad 10_{11}\quad 24_{12}\) &  \\
\(5_{01}\quad 16_{11}\quad 25_{11}\) & \(8_{10}\quad 16_{10}\quad 34_{02}\) &  \\
\(5_{02}\quad 13_{02}\quad 30_{00}\) & \(8_{12}\quad 31_{01}\quad 33_{11}\) &  \\
\(5_{11}\quad 32_{12}\quad 37_{00}\) & \(9_{12}\quad 11_{10}\quad 24_{02}\) &  \\
\(8_{00}\quad 9_{12}\quad 38_{11}\) & \(10_{00}\quad 32_{02}\quad 34_{01}\) &  \\
\(8_{01}\quad 17_{00}\quad 35_{02}\) & \(10_{02}\quad 33_{02}\quad 35_{00}\) &  \\
\(8_{02}\quad 16_{01}\quad 34_{02}\) & \(16_{12}\quad 17_{00}\quad 38_{11}\) &  \\
\(9_{10}\quad 17_{11}\quad 34_{00}\) & \(17_{01}\quad 20_{01}\quad 27_{02}\) &  \\
\(10_{01}\quad 32_{01}\quad 34_{01}\) & \(17_{12}\quad 21_{11}\quad 26_{02}\) &  \\
\bottomrule\end{tabular}\end{table}

\clearpage

\begin{table}[H]\centering
\caption{Triples for \(\mathcal F_2\). The label \(p_{bu}\) uses the index code \(p\) of Section~\ref{sec:40}.}
\label{tab:40:j2}
\begin{tabular}{c@{\qquad}c@{\qquad}c}\toprule
Hole \(0\)&Hole \(1\)&Hole \(38\)\\\midrule
\(1_{00}\quad 13_{10}\quad 20_{11}\) & \(0_{00}\quad 14_{12}\quad 36_{12}\) & \(0_{00}\quad 8_{01}\quad 26_{02}\) \\
\(1_{10}\quad 23_{12}\quad 24_{01}\) & \(0_{10}\quad 23_{01}\quad 25_{11}\) & \(0_{10}\quad 5_{10}\quad 11_{01}\) \\
\(2_{00}\quad 14_{00}\quad 22_{00}\) & \(2_{00}\quad 14_{02}\quad 22_{01}\) &  \\
\(2_{01}\quad 21_{11}\quad 33_{12}\) & \(2_{01}\quad 30_{02}\quad 34_{02}\) &  \\
\(2_{02}\quad 9_{10}\quad 37_{10}\) & \(2_{02}\quad 7_{12}\quad 13_{10}\) &  \\
\(2_{10}\quad 20_{02}\quad 32_{11}\) & \(2_{11}\quad 6_{11}\quad 12_{00}\) &  \\
\(2_{11}\quad 4_{00}\quad 18_{10}\) & \(2_{12}\quad 20_{12}\quad 32_{02}\) &  \\
\(2_{12}\quad 9_{12}\quad 37_{01}\) & \(3_{00}\quad 5_{02}\quad 18_{00}\) &  \\
\(3_{00}\quad 9_{02}\quad 36_{02}\) & \(3_{02}\quad 11_{11}\quad 28_{10}\) &  \\
\(3_{01}\quad 20_{01}\quad 33_{01}\) & \(3_{10}\quad 7_{00}\quad 12_{10}\) &  \\
\(3_{02}\quad 5_{02}\quad 18_{01}\) & \(3_{11}\quad 10_{02}\quad 29_{11}\) &  \\
\(3_{11}\quad 21_{01}\quad 32_{10}\) & \(3_{12}\quad 8_{10}\quad 37_{01}\) &  \\
\(3_{12}\quad 8_{12}\quad 37_{02}\) & \(4_{00}\quad 6_{02}\quad 20_{02}\) &  \\
\(4_{01}\quad 13_{00}\quad 31_{01}\) & \(4_{02}\quad 33_{02}\quad 37_{02}\) &  \\
\(4_{02}\quad 5_{10}\quad 38_{10}\) & \(4_{12}\quad 13_{01}\quad 31_{12}\) &  \\
\(4_{10}\quad 27_{11}\quad 29_{01}\) & \(5_{01}\quad 16_{12}\quad 25_{12}\) &  \\
\(4_{11}\quad 27_{01}\quad 29_{10}\) & \(5_{10}\quad 13_{12}\quad 30_{01}\) &  \\
\(4_{12}\quad 17_{10}\quad 25_{01}\) & \(8_{00}\quad 31_{02}\quad 33_{00}\) &  \\
\(5_{01}\quad 33_{10}\quad 36_{11}\) & \(8_{11}\quad 31_{10}\quad 33_{01}\) &  \\
\(5_{11}\quad 32_{01}\quad 37_{12}\) & \(9_{00}\quad 31_{11}\quad 32_{12}\) &  \\
\(8_{00}\quad 31_{11}\quad 33_{11}\) & \(9_{02}\quad 10_{11}\quad 25_{10}\) &  \\
\(8_{02}\quad 30_{10}\quad 32_{12}\) & \(9_{11}\quad 11_{12}\quad 24_{02}\) &  \\
\(8_{11}\quad 16_{12}\quad 34_{00}\) & \(10_{12}\quad 11_{10}\quad 38_{00}\) &  \\
\(9_{00}\quad 16_{00}\quad 35_{01}\) & \(16_{00}\quad 21_{00}\quad 27_{01}\) &  \\
\(10_{02}\quad 11_{01}\quad 38_{02}\) & \(16_{02}\quad 20_{11}\quad 26_{12}\) &  \\
\(16_{10}\quad 20_{12}\quad 26_{00}\) & \(16_{11}\quad 17_{00}\quad 38_{11}\) &  \\
\bottomrule
\end{tabular}
\end{table}
\end{document}